\documentclass[12pt]{amsart}
\usepackage{mathtools, amssymb, amsmath}
\usepackage[colorlinks=true, linkcolor=blue, citecolor=blue]{hyperref}
\usepackage[hmargin=1 in, vmargin = 1 in]{geometry}
\usepackage{graphicx} 
\usepackage{ytableau}
\newenvironment{scaletab}[1]{\ytableausetup{boxsize=#1em}}{\ytableausetup{boxsize=normal}}
\usepackage[capitalise,noabbrev]{cleveref}
\usepackage{colonequals}
\usepackage{enumitem}
\usepackage{mathrsfs}
\usepackage{mathdots}

\makeatletter
\newcommand{\nameditem}[2]{
  \item[(#1)]
  \phantomsection
  \def\@currentlabel{#1}
  \label{#2}}
\makeatother

\definecolor{darkblue}{rgb}{0.0,0,0.7}

\renewcommand{\P}{\mathcal{P}}
\newcommand{\B}{\mathcal{B}}
\newcommand{\Z}{\mathbb{Z}}

\newcommand{\C}{\mathbb{C}}
\newcommand{\ee}{{\vec{e}} \nobreak\hspace{.16667em plus .08333em}'}

\newcommand{\PGL}{\mathrm{PGL}}
\newcommand{\bk}{\tilde{\mathsf{BK}}}
\newcommand{\moved}{\mathrm{moved}}
\newcommand{\few}{\mathrm{few}}
\newcommand{\wfew}{\mathrm{few}^\ast}
\newcommand{\ff}{\mathbb{F}}
\newcommand{\bb}{\mathsf{b}}

\newcommand{\smch}{\operatorname{sm-ch}}
\newcommand{\grass}{\mathrm{Gr}}
\newcommand{\blank}{\phantom{2}}

\newcommand{\SO}{\mathrm{SO}}

\newcommand{\kconj}[2][k]{{#2}^{\langle #1 \rangle}}

\newtheorem{thm}{Theorem}[section]
\newtheorem{theorem}[thm]{Theorem}
\makeatletter
\if@cref@capitalise
\crefname{thm}{Theorem}{Theorems}
\else 
\crefname{thm}{theorem}{theorems}
\fi
\makeatother
\newtheorem{lem}[thm]{Lemma}
\makeatletter
\if@cref@capitalise
\crefname{lem}{Lemma}{Lemmas}
\else 
\crefname{lem}{lemma}{lemmas}
\fi
\makeatother
\newtheorem{lemma}[thm]{Lemma}
\newtheorem{corollary}[thm]{Corollary}
\newtheorem{proposition}[thm]{Proposition}

\theoremstyle{remark}
\newtheorem{definition}[thm]{Definition}
\newtheorem{remark}[thm]{Remark}
\newtheorem{examplex}[thm]{Example}
\newenvironment{example}
  {\pushQED{\qed}\examplex}
  {\popQED\endexamplex}

\numberwithin{equation}{section}

\AtBeginDocument{%
   \def\MR#1{}
}

\newlength\cellsize 

\savebox6{%
\begin{picture}(15,15)
\put(0,0){\line(1,0){15}}
\put(0,0){\line(0,1){15}}
\put(15,0){\line(0,1){15}}
\put(0,15){\line(1,0){15}}
\end{picture}}

\newcommand\cellify[1]{\def\thearg{#1}\def\nothing{}%
\ifx\thearg\nothing\vrule width0pt height\cellsize depth0pt%
  \else\hbox to 0pt{\usebox6\hss}\fi%
  \vbox to 15\unitlength{\vss\hbox to 15\unitlength{\hss$#1$\hss}\vss}}

\newcommand\tableau[1]{\vtop{\let\\=\cr
\setlength\baselineskip{-10000pt}
\setlength\lineskiplimit{10000pt}
\setlength\lineskip{0pt}
\halign{&\cellify{##}\cr#1\crcr}}}

\newcommand\gsqr[1]{%
  \begin{tikzpicture}
  \filldraw[fill=green!30] (-.26,-.26) rectangle (.26,.26);
  \node at (0,0) {#1};
  \end{tikzpicture}
}

\newcommand\graysqr[1]{%
  \begin{tikzpicture}
  \filldraw[fill=black!20] (-.26,-.26) rectangle (.26,.26);
  \node at (0,0) {#1};
  \end{tikzpicture}
}

\newcommand\bwsqr[1]{%
  \begin{tikzpicture}
  \filldraw[fill=white, draw=red!40!white] (-.26,-.26) rectangle (.26,.26);
  \node at (0,0) {#1};
  \end{tikzpicture}
}

\newcommand{\zz}{\mathbb{Z}}
\newcommand{\pp}{\mathbb{P}}
\renewcommand{\O}{\mathcal{O}}
\newcommand{\W}{\mathcal{W}}
\newcommand{\M}{\mathcal{M}}
\renewcommand{\H}{\mathcal{H}}
\newcommand{\Sym}{\mathrm{Sym}}
\newcommand{\Pic}{\mathrm{Pic}}
\usepackage{tikz, tikz-cd}
\usetikzlibrary{decorations.pathreplacing,calc}
\usetikzlibrary{arrows.meta,positioning}
\renewcommand{\c}{\mathsf{Comb}}
\newcommand{\m}{\mathsf{Mon}}

\newcommand{\fc}{\mathfrak{c}}
\newcommand{\fp}{\mathfrak{p}}
\newcommand{\sC}{\mathsf{C}}
\newcommand{\sB}{\mathsf{B}}

\renewcommand{\tt}{\mathsf{T}}

\newcommand{\defi}[1]{\textsf{#1}}
\renewcommand{\tilde}{\widetilde}

\usepackage{graphicx} 
\usepackage{wrapfig} 

\title{Monodromy groups in Hurwitz--Brill--Noether theory}
\date{\today}

\author{Nicolle Gonz\'alez}
\address[NG]{\parbox{\linewidth}{Dept.\ of Mathematics, University of British Columbia, Vancouver, BC, Canada}}
\email{\parbox[t]{\linewidth}{nicolle@math.ubc.ca}}
\author{Hannah Larson}
\address[HL]{\parbox{\linewidth}{Dept.\ of Mathematics, University of California, Berkeley, CA, USA}}
\email{\parbox[t]{\linewidth}{hlarson@berkeley.edu}}
\author{Oliver Pechenik}
\address[OP]{\parbox{\linewidth}{Dept.\ of Combinatorics \& Optimization, University of Waterloo, Waterloo, ON, Canada}}
\email{\parbox[t]{\linewidth}{oliver.pechenik@uwaterloo.ca}}
\author{Isabel Vogt}
\address[IV]{\parbox{\linewidth}{Dept.\ of Mathematics, Brown University, Providence, RI, USA}}
\email{\parbox[t]{\linewidth}{isabel\_vogt@brown.edu}}

\begin{document}

\begin{abstract}
Given a degree $k$, genus $g$ cover $f \colon C \to \pp^1$, the line bundles $L$ on $C$ are stratified according to the splitting type $\vec{e} = (e_1, \ldots, e_k)$ of their push forwards $f_*L$. 
In the case when $\sum_{i,j} \max\{0, e_i - e_j - 1\} = g$, the Hurwitz--Brill--Noether theorem \cite{larson.larson.vogt} shows that the space of line bundles of splitting type $\vec{e}$ is a generically finite cover of the Hurwitz space of degree $k$, genus $g$ covers. 
In this paper, we prove that the monodromy group of this finite cover contains the alternating group outside of three exceptional cases, in which we explain geometric restrictions causing the monodromy group to be small.
A splitting type \(\vec{e}\) corresponds to a \(0\)-Grassmannian affine permutation \(w(\vec{e})\in\tilde{S}_k\), and \cite{larson.vogt} proves that the monodromy contains a natural subgroup of permutations on the set of reduced words for \(w(\vec{e})\). We show this subgroup is large via some novel combinatorics on these affine permutations and their associated $k$-core tableaux. 
Our results also extend to the $1$-pointed transmission loci on covers with a point of total ramification introduced in \cite{pflueger} and further studied in \cite{aggarwal}.
\end{abstract}

\maketitle

\section{Introduction}

Brill--Noether theory studies the maps of curves to projective spaces. Given a curve $C$, a degree $d$ map $C \to \pp^r$ is equivalent to the data of a degree $d$ line bundle $L$ on $C$ together with a choice of $r+1$ global sections having no common zeros. If the sections are linearly independent, then the map is nondegenerate (i.e. the image is not contained in any hyperplane). The \defi{universal Brill--Noether variety} 
$\W^r_d \to \M_g$ parameterizes isomorphism classes of pairs $(C, L)$ where $C$ is a smooth curve of genus $g$ and $L$ is a degree $d$ line bundle on $C$ with $h^0(C, L) \geq r+1$. When the \defi{Brill--Noether number} $\rho(g, r, d) \colonequals g - (r+1)(g - d + r)$ is nonnegative, the classical Brill--Noether theorem shows that $\W^r_d$ has a unique irreducible component dominating $\M_g$, whose generic fiber has dimension $\min(g,\rho(g, r, d))$. The case when $\rho(g, r, d) = 0$ is the most subtle and was established in \cite{eisenbud.harris}, which proved that the monodromy group of the union of components dominating $\M_g$ was transitive.

When $\rho(g, r, d) = 0$, the number of sheets $N \coloneqq N(g, r, d)$ in the cover $\W^r_d \to \M_g$ is the number of standard Young tableaux of rectangular shape $(r + 1) \times (g - d + r)$.
In fact, over an appropriate singular curve, the limit of the fiber of $\W^r_d$ is naturally labeled by these standard Young tableaux. When $r + 1 = g - d + r$, this rectangle is a square and so each filling has a natural partner given by its transpose. 
Building on work of Bercov and Proctor \cite{bercov.proctor},
Edidin \cite{edidin} proved that the monodromy group of $\W^r_d \to \M_g$ contains the alternating group $A_N$, unless $r + 1 = g - d + r$. In the special case $r + 1 = g - d + r$, the monodromy group is a subgroup of the hyperoctahedral group $S_{N/2}^\pm \colonequals S_{2} \wr S_{N/2} \hookrightarrow S_N$
and for good geometric reason: When $r + 1 = g - d + r$, the Serre dual of any line bundle in $\W^r_d$ is also in $\W^r_d$, and the monodromy group must respect this pairing.  In terms of tableaux,
the monodromy group must be contained in the subgroup of permutations of standard Young tableaux that preserve the pairing between a tableau and its transpose.
This result embodies a general philosophy about monodromy groups of covers of moduli spaces: If the monodromy is small, there should be a good geometric reason; otherwise, the monodromy group should be large, i.e., it should contain $A_N$.

In the present paper, we apply this philosophy to the monodromy groups arising in Hurwitz--Brill--Noether theory. Given a degree $k$ cover $f \colon C \to \pp^1$, the maps of $C$ to projective spaces have another invariant refining the classical degree $d$ and dimension $r$. A map to projective space is associated to a line bundle $L$ on $C$, and the push forward $f_*L$ yields a rank $k$ vector bundle on $\pp^1$. Vector bundles on $\pp^1$ all split as direct sums of line bundles, so $f_*L = \O(e_1) \oplus \cdots \oplus \O(e_k)$ for some integers $e_1 \leq \cdots \leq e_k$. We call the tuple $\vec{e} = (e_1, \ldots, e_k)$ a \defi{splitting type} and write $\O(\vec{e}) \coloneqq \O(e_1) \oplus \cdots \oplus \O(e_k)$ for the corresponding vector bundle on $\pp^1$.
There is a partial order on splitting types, sometimes called dominance order, which captures when $\ee$ arises as a specialization of $\vec{e}$. Precisely, we write $\ee \leq \vec{e}$ when $e_1' + \cdots + e_j' \leq e_1 + \cdots + e_j$ for all $j$ with equality when $j = k$.
The \defi{expected codimension} of $\vec{e}$ is defined as
\begin{equation} \label{eq:defu} u(\vec{e}) \coloneqq h^1(\pp^1, \mathrm{End}(\O(\vec{e}))) = \sum_{i,j} \max\{0, e_i - e_j - 1\}. 
\end{equation}
(Geometrically, $u(\vec{e})$ is the dimension of the space of first-order deformations of the vector bundle $\O(\vec{e})$; this number will arise again soon in a different way from combinatorics.)

 The \defi{universal Brill--Noether splitting locus} $\W^{\vec{e}} \to \H_{k,g}$ parameterizes isomorphism classes of pairs $(f \colon C \to \pp^1, L)$ where $f \colon C \to \pp^1$ is a degree $k$, genus $g$ cover and $L$ is a line bundle with $f_*L \cong \O(\ee)$ for $\ee \leq \vec{e}$. When $\rho'(g, \vec{e}) \coloneqq g - u(\vec{e})$ is nonnegative,
the Hurwitz--Brill--Noether theorem shows that in characteristic not dividing \(k\), $\W^{\vec{e}}$ has a unique irreducible component dominating $\H_{k,g}$ whose general fiber has dimension $\rho'(g, \vec{e})$. Again, the case $\rho'(g, \vec{e}) = 0$ is the most subtle. In this case, \cite{larson.larson.vogt} shows that the monodromy group of the union of components dominating $\H_{k,g}$ is transitive. However, the monodromy group of the cover was not determined. 

When $\rho'(g, \vec{e}) = 0$, the number of sheets $N(\vec{e})$ of $\W^{\vec{e}} \to \H_{k,g}$ is the number of reduced words for a certain element \(w_{\vec{e}}\in \widetilde{S}_k\),
the \defi{affine symmetric group}.  The group \(\tilde{S}_k\) is the infinite Coxeter group generated by transpositions \(s_0, \dots, s_{k-1}\) with relations \(s_j^2=1\) and
\begin{equation}\label{eq:Sktilde_rels}
    s_js_\ell = s_\ell s_j \text{ if }j-\ell \not\equiv \pm 1 \pmod{k}, \qquad s_js_{j+1}s_j = s_{j+1}s_j s_{j+1},
\end{equation}
where the subscripts are taken modulo \(k\).
A reduced word for \(w_{\vec{e}}\) is equivalent to a \defi{$k$-core tableau} on a certain \defi{$k$-core} \(\Gamma(\vec{e})\) (see Section~\ref{sec:kcores}). In fact, over an appropriate singular curve the limit of the fiber of $\W^{\vec{e}}$ is naturally labeled by these reduced words/\(k\)-core tableaux.

In \cite{larson.larson.vogt}, only certain $k$-cores appear as \(\Gamma(\vec{e})\) associated to a splitting type. However, it was recently shown \cite{aggarwal} that all $k$-cores arise naturally in the Brill--Noether theory of degree $k$ covers with a marked point of total ramification, by considering the ramification sequence of line bundles at the marked point.
This is analogous to how only rectangles arise in classical Brill--Noether theory but all partitions arise when one also considers linear series with prescribed ramification at a marked point \cite{hu}.

The results in this paper apply not just to splitting loci, but more generally to the loci of special line bundles associated with any $k$-core. We label these loci by their associated \defi{$(k-1)$-bounded partitions}, which are in natural bijection with $k$-cores (see Section \ref{sec:partitions}). Given a $(k-1)$-bounded partition $\lambda$, we write $\W^{\lambda} \to \H_{k,g,1}$ for the corresponding universal family of special line bundles associated to $\lambda$ over the moduli space $\H_{k,g,1}$ of degree $k$, genus $g$ covers with a marked point of total ramification (which is irreducible in characteristic \(0\) by \cite[Proposition 2.2]{mochizuki}). When $g = |\lambda|$, the universal family \(\W^\lambda\) is a generically finite cover of \(\H_{k, g, 1}\) with $N(\lambda)$ sheets, where $N(\lambda)$ denotes the number of $k$-core tableaux whose shape is the $k$-core for $\lambda$, equivalently the number of reduced words of the associated affine symmetric group element \cite{aggarwal}.
(See Section \ref{sec:preliminaries} for precise definitions.)

In general, if $\lambda$ is the $(k-1)$-bounded partition associated to a splitting type $\vec{e}$, then one has a fibered diagram
\begin{equation} \label{eq:fiber_W}
\begin{tikzcd}
\W^\lambda \arrow{d} \arrow{r}  & \W^{\vec{e}} \arrow{d} \\
\H_{k,g,1} \arrow{r} & \H_{k,g}
\end{tikzcd}
\end{equation}
where the bottom horizontal arrow is the map that forgets the marked point of total ramification.
Consequently, if $\lambda$ is the $(k-1)$-bounded partition associated to a splitting type $\vec{e}$, then the monodromy group $\m(\lambda)$ of $\W^\lambda \to \H_{k,g,1}$ is contained in the monodromy group $\m(\vec{e})$ of $\W^{\vec{e}} \to \H_{k,g}$, but may or may not be equal:
\begin{equation} \label{eq:containment} \m(\lambda) \subseteq \m(\vec{e}).
\end{equation}

\subsection{Statement of results}
We assume throughout that \(k \geq 3\) and that the characteristic of the ground field is \(0\).
In \cite{larson.vogt}, the second and fourth authors show that the arguments of \cite[\textsection 10]{larson.larson.vogt} 
and \cite[Section 6]{aggarwal} can be extended to 
show that the monodromy group $\m(\lambda)$ of $\W^{\lambda} \to \H_{k,g,1}$ contains a subgroup $\c(\lambda)$ with a nice combinatorial description.
To define this subgroup,
consider the \defi{reduced word graph} whose vertices are reduced words for the element of $\widetilde{S}_k$ corresponding to $\lambda$ and whose edges are given by commutation and braid relations \eqref{eq:Sktilde_rels}. Give all edges that braid the same position in the word the same color, and give all edges that commute the same position in the word across the same distance $\pm |j-\ell|$ mod $k$ the same color.
We define the \defi{combinatorial monodromy group} 
\[\c(\lambda) \subseteq \m(\lambda) \subseteq S_{N(\lambda)}\] to be the subgroup generated by the permutations encoded by these colored edges. (See \cref{sec:comb} for further explanation and examples.)
It is natural to wonder if $\c(\lambda)$ is in fact the entire monodromy group $\m(\lambda)$.

Our main theorem 
distinguishes three special families for which $\c(\lambda)$ and $\m(\lambda)$ are small, and shows that $\c(\lambda)$, and hence $\m(\lambda)$, contains the alternating group otherwise. 

\begin{definition} \label{def:special}
Let $\lambda$ be a $(k-1)$-bounded partition.
\begin{enumerate}
\item \label{it:binom} We say $\lambda$ is \emph{binomial} if $\lambda = ((k-1)^s, y+1, 1^r)$ for some $0 \leq s,r$ and $0 \leq y \leq k-2$, and \(y < k-2\) if \(r > 0\).
\item We say $\lambda$ is \emph{hypercube} if $k = 4$ and $\lambda = (2^a, 1^b)$ for some $0 \leq a$ and $0 \leq b \leq 2$.
\item We say $\lambda$ is \emph{self-dual} if $\lambda$ is equal to its $k$-conjugate (see \cref{sec:partitions}).
\end{enumerate}
\end{definition}

\begin{remark}
If $\vec{e} = (e_1, \ldots, e_k)$ is a splitting type with $e_1 \leq \cdots \leq e_k$ and $\lambda(\vec{e})$ is the associated $(k-1)$-bounded partition (see Section \ref{sec:special_line_bundles} for definitions), then
\begin{enumerate}
\item $\lambda(\vec{e})$ is binomial if and only if $e_{k-1} - e_2 \leq 1$, and $e_1 < e_2$ or $e_{k-1} < e_k$.
\item $\lambda(\vec{e})$ is hypercube if and only if $k = 4$ and $e_2 - e_1 \leq 1$ and $e_2 < e_3$ and $e_4 - e_3 \leq 1$.
\item $\lambda(\vec{e})$ is self-dual if and only if
there exists $m \in \zz$ such that $e_i = -e_{k+1-i} + m$.
\end{enumerate}
\end{remark}

Line bundles corresponding to self-dual partitions are those whose Serre duals, possibly twisted by a multiple of the marked point, are associated to the same partition. Hence, they are a natural generalization of the special case $r + 1= g - d + r$ corresponding to square tableaux in the classical story. 
In particular, the monodromy group must be contained in the subgroup that preserves the pairing between a line bundle and the appropriate twist of its Serre dual, see Section~\ref{sec:sd} for more details.
Below, we write $S^\pm_n$ for the group of \defi{signed permutations}, i.e., bijections $\sigma$ on $\{\pm 1,\ldots, \pm n\}$ satisfying $\sigma(-i) = -\sigma(i)$.
There is a natural map $S_n^{\pm} \to S_n$ defined by forgetting sign changes. In the self-dual case with \(n = N(\lambda)/2\), this records the action of the monodromy group on the set of pairs of Serre dual line bundles, which corresponds to the action of $\c(\lambda)$ on pairs of transposed tableaux.

Meanwhile, binomial and hypercube splitting types are genuinely new phenomena that appear for curves which are degree $k$ covers of $\pp^1$.
We discover that the monodromy of binomial partitions is related to the Weyl groups of type \(A\), while the monodromy of hypercube partitions is related to the Weyl groups of type \(B\) and \(D\).
Let $W(D_n) \subset S_n^{\pm}$ be the index $2$ subgroup of signed permutations with an even number of sign changes, i.e.,
\[W(D_n) \colonequals \{\sigma \in S_n^{\pm}: \#\{i \in [n] : \sigma(i) \text{ is negative} \} \text{ is even}\}.\]
Then, for \(n \geq 3\), $W(D_n)$ acts faithfully on strings of $0$'s and $1$'s of length $n$ whose sum has fixed parity by permuting the bits and flipping an even number of bits, giving rise to an embedding $W(D_n) \hookrightarrow S_{2^{n-1}}$; see Example~\ref{ex:WD4} for an example with \(n=4\). There is a subgroup $W(B_{n-1}) = S_{n-1}^\pm \subset W(D_n)$ defined by the condition that $\sigma(n) = \pm n$. The subgroup generated by flipping bits is a copy of $(\zz/2\zz)^{n-1} \subset S_{n-1}^{\pm} \subset W(D_n) \subset S_{2^{n-1}}$.

\begin{thm} \label{thm:main}
Let $\lambda$ be a $(k-1)$-bounded partition of size $g > 1$.
\begin{enumerate}
\item Suppose $\lambda = ((k-1)^s, y+1, 1^r)$ is binomial. Let
$n =  g - \left\lceil\frac{g}{k-1} \right\rceil$ and $d = (k-2)s + y$. 
Then $N(\lambda) = \binom{n}{d}$.
If $d \neq 0, n$, then   
\[\c(\lambda) = \m(\lambda) = S_n \hookrightarrow S_{N(\lambda)}\]
is the subgroup acting on the size $d$ subsets of $n$ objects. If $\lambda$ corresponds to a splitting type $\vec{e}$, then $\m(\vec{e}) = \m(\lambda)$. \label{thm:binom}
\item \label{thm:hyper} Suppose $\lambda$ is hypercube. Let $n = \lceil \frac{g}{2} \rceil$. Then $N(\lambda) = 2^{n-1}$. 
\begin{enumerate}
    \item If $n = 2$, then $\c(\lambda) = \m(\lambda) = \zz/2\zz$. 
    \item\label{it:geven} If $g$ is even, $n \geq 3$, then
\(\c(\lambda) = (\zz/2\zz)^{n-1} \subsetneq \m(\lambda) = W(D_n) \hookrightarrow S_{N(\lambda)}.\)
\item\label{it:godd} If \(g\) is odd, \(n \geq 3\), then 
\(\c(\lambda) = (\zz/2\zz)^{n-1} \subsetneq \m(\lambda) = S_{n-1}^{\pm} \hookrightarrow S_{N(\lambda)}.\)
\end{enumerate}
If \(g\) is even, then \(\lambda\) corresponds to a splitting type \(\vec{e}\) and \(\m(\vec{e}) = \m(\lambda)\).
\item Suppose $\lambda$ is self-dual, so \(N(\lambda)/2\) is the number of Serre dual pairs.
\begin{enumerate}
    \item\label{part:selfdual} We have $\c(\lambda) \subset \m(\lambda)\subset S_{N(\lambda)/2}^\pm \hookrightarrow S_{N(\lambda)}$.
    \item\label{part:selfdual2} If \(\lambda\) is not binomial and not hypercube, then under the natural quotient map $S_{N(\lambda)/2}^{\pm} \to S_{N(\lambda)/2}$, the image of \(\c(\lambda)\), and hence \(\m(\lambda)\), contains \(A_{N(\lambda)/2}\).
\end{enumerate}
If $\lambda$ corresponds to a splitting type $\vec{e}$, the same results hold for \(\m(\vec{e})\). 
\item Suppose that $\lambda$ is not binomial, not hypercube, and not self-dual. Then $\c(\lambda)$, and hence \(\m(\lambda)\), contains $A_{N(\lambda)}$. 
\end{enumerate}
\end{thm}

\begin{remark}
    In Theorem~\ref{thm:main}, the cases~\eqref{it:geven} and \eqref{it:godd} admit a uniform description, as we now explain.  For $n = \lceil \frac{g}{2} \rceil$, the Weyl group of \(\SO(g)\) satisfies
    \[W(\SO(g)) = \begin{cases}
        W(D_n) & : \ g \text{ even} \\
        W(B_{n-1}) = S_{n-1}^{\pm} & : \ g \text{ odd}.
    \end{cases}\]
    Hence in both cases~\eqref{it:geven} and \eqref{it:godd}, we have \(\m(\lambda) = W(\SO(g))\).
\end{remark}

\subsection{Techniques of the proof}
The proof for the first two parts
of the theorem --- showing monodromy groups are small --- involves very explicit combinatorics and geometry. Meanwhile the second two parts --- showing the monodromy groups are large (given the possible constraint of Serre duality) --- involves an intricate inductive argument.

\subsubsection{Small monodromy}
\cref{thm:main}\eqref{thm:binom} and \eqref{thm:hyper} are proved in \cref{sec:binom,sec:hyper} respectively.
Each of these sections consists of two parts: First, there is the combinatorial problem of computing $\c(\lambda)$; next, there is the geometric problem of showing that there is a geometric reason why $\m(\lambda)$ is small (and in case~\eqref{thm:binom} is contained in $\c(\lambda)$). 

The combinatorial arguments in these cases involve describing a well-chosen reduced word, from which one can recover the entire reduced word graph in a controlled fashion. For reasons we do not understand, in these combinatorially special cases, the reduced word graph can be identified with the \defi{Kashiwara crystal graph} for a certain Lie algebra $\mathfrak{g}$, with the edge-coloring by braid and commutation moves matching the edge-coloring of the crystal graph by simple roots of $\mathfrak{g}$. (See \cite{Bump-Schilling} for background on crystals.) In these cases, a good choice of reduced word turns out to be the word corresponding to the highest weight element of the associated crystal graph. Nonetheless, while we took inspiration from crystals in developing these constructions, our arguments do not rely on any of the theory of crystals and we describe our constructions in direct combinatorial fashion.

\begin{figure}[h!]
    \centering
    \[\includegraphics[width=1.7in]{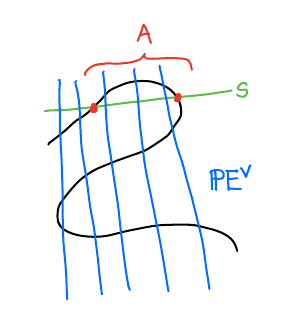}\]
    \caption{When $\lambda$ corresponds to a splitting type, the distinguished set of $n$ points on $C$ is the intersection of $C$ in its relative canonical embedding with a distinguished subscroll $S$.}
    \label{fig:scroll}
\end{figure}

Meanwhile the geometric arguments discover structure on the general fiber, as suggested by the combinatorics.
In the binomial case, the key geometric input is that if $C \to \pp^1$ is a general cover of genus $g$ with a point $p$ of total ramification, then $h^0(C, K - (2g - 2 - n)p) = 1$, where $n = g - \lceil \frac{g}{k-1} \rceil$. This associates to a general such cover an intrinsic set of $n$ points on $C$.
We then prove that $W^{\lambda}(C)$
is naturally described as the size $d$ subsets of this size $n$ set of points on $C$. In the case when $\lambda$ corresponds to a splitting type, this intrinsic set of $n$ points on $C$ has a nice geometric description, given in Remark \ref{rem:scroll} and Figure \ref{fig:scroll}.

\begin{figure}
    \centering
\includegraphics[width=2.4in]{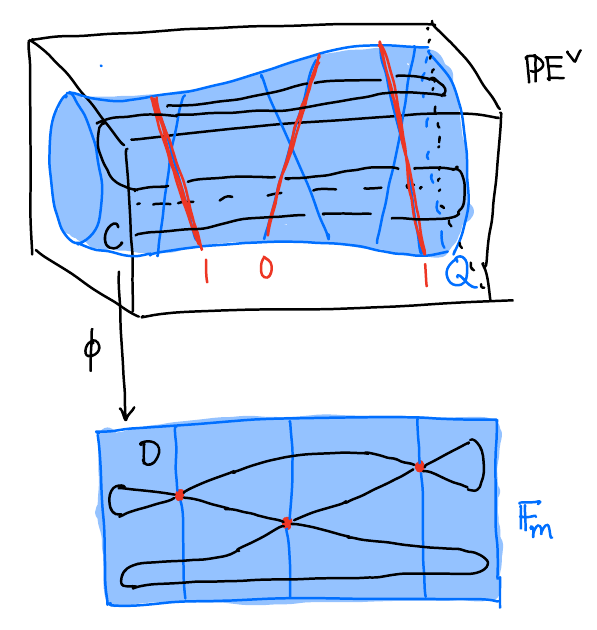}
    \caption{The map $\phi\colon C \to \ff_m$ induced by contracting lines in singular fibers of the distinguished quadric $Q$}
    \label{fig:phi}
\end{figure}

The hypercube case involves the special geometry of degree $4$ covers $C \to \pp^1$, which lie on conic bundles over $\pp^1$. If $\lambda$ is hypercube and corresponds to a splitting type $\vec{e}$, then $g = |\lambda|$ is even and $C$ lies on a distinguished conic bundle that has $n = \frac{g}{2}$ singular fibers.
Contracting a choice of line in each singular fiber defines a map of $C$ to a Hirzebruch surface $\ff_m$ for $m = 0, 1$, as in Figure \ref{fig:phi}. Moreover, we show that the pullbacks of $\O_{\ff_m}(1)$ along these different maps correspond precisely to the line bundles with hypercube splitting types.
Thus, the elements of $W^{\vec{e}}(C)$ are naturally labeled by strings of bits, as in Figure \ref{fig:bitscollide} (the sum of the string mod $2$ determines whether the corresponding contraction of the conic bundle yields $\ff_0$ or $\ff_1$). The hypercube cases not corresponding to splitting types are of a similar flavor, involving a more intricate study of the conic bundles containing $C$ and geometry near the point $p$ of total ramification (see Figure \ref{fig:elementary_transformation}).

\subsubsection{Large monodromy}
When $\lambda$ is not binomial or hypercube, the proof that $\c(\lambda)$ is large has two parts. First, we establish that $\c(\lambda)$ acts transitively on the set of nontranspose pairs of $k$-core tableaux. When $\lambda$ is not self-dual, this implies that $\c(\lambda)$ is $2$-transitive; when $\lambda$ is self-dual, this implies that the image of $\c(\lambda)$ in $S_{N(\lambda)/2}$ acting on transpose pairs is $2$-transitive.
This argument proceeds via induction on $g$, with an inductive step that involves removing the largest box from both tableaux. However, doing so may create tableaux of different shapes! Liao--Rybnikov \cite{liao.rybnikov} study a related group action on standard Young tableaux with an eye towards applications to monodromy problems in Schubert calculus; we describe connections of this work to Brill--Noether theory in \cref{rem:schubert,sec:BNconn}. Inspired by \cite{liao.rybnikov}, we study the action of our combinatorial monodromy elements on pairs of $k$-core tableaux of \emph{possibly different shapes}, and prove that this action is transitive on \defi{viable pairs}, defined as pairs of $k$-core tableaux that are not equal, not transposes, at most one is binomial, and at most one is hypercube. In terms of the geometry of universal Brill--Noether loci, this establishes the following geometric statement. Given $\lambda$ and $\mu$ with at most one binomial or hypercube, the fiber product $\W^\lambda \times_{\H_{k,g,1}} \W^\mu$ --- minus its diagonal if $\lambda = \mu$ and minus a component picked out by a Serre duality relationship if $\lambda = \kconj{\mu}$ --- has a unique irreducible component dominating $\H_{k,g,1}$. These transitivity arguments occupy \cref{sec:2transitivity}.

The second part of the proof follows \cite{edidin} in using a classification theorem for $2$-transitive subgroups of \(S_{N}\) due to Bochert \cite{Bochert}, which guarantees that the subgroup contains \(A_N\) if it contains a permutation moving a small nonzero proportion of the \(N\) elements. In \cref{sec:few}, we prove that such an element exists by using induction to reduce to cases when $g =|\lambda|$ is small. Additionally, when $k > g$, the $k$-core associated to $\lambda$ is $\lambda$ itself, and $k$-core tableaux are simply standard tableaux. Thus, we reduce to treating finitely many $k$ and $g$, where we use a computer to verify the existence of desired elements of $\c(\lambda)$. Our computer code for carrying out these finite verifications is available at \href{https://github.com/ivogt161/monodromy}{GitHub Repository}.

\begin{remark}\label{rem:schubert}
The monodromy problem in classical Brill--Noether theory for $\W^r_d \to \M_g$ is closely related to the monodromy of Schubert problems for $g$th powers of the divisor class on the Grassmannian $\grass(r+1, g - d + 2r +1)$ over $\M_{0,g}$, as studied in, e.g., \cite{Leykin.Sottile,sottile.white,speyer,vakil,purbhoo}.
In Section \ref{sec:BNconn}, we briefly explain the relationship between the monodromy groups for these two problems. 
\end{remark}

\subsection*{Acknowledgements}
This project was initiated through the \href{https://sites.google.com/view/comoc2024}{Combinatorics and Geometry of Moduli Spaces of Curves} (COMOC) conference held at Banff in July 2024.  We thank the COMOC organizers Jake Levinson, Vance Blankers, Maria Gillespie, Sean Griffin, and Diane Maclagan for connecting us.  We began this collaboration in May 2025 in Berkeley, CA and also met to work at ICERM in Providence, RI in October 2025.  We thank both institutions for providing an excellent working environment.

H.L.\ would like to thank Feiyang Lin for discussions about her work \cite{lin} on special line bundles on tetragonal curves, which inspired the authors to consider the line bundles coming from contractions of the distinguished quadric in \cref{hc-geo}.

N.G. \ was supported by the Natural Sciences and 
Engineering Research Council of Canada, RGPIN-2026-07206.
H.L.\ was partially supported by the Clay Research Fellowship and NSF grant DMS-2544727.
O.P.\ acknowledges partial support from Discovery Grant (RGPIN-2021-02391) and Launch Supplement (DGECR-2021-00010) from
the Natural Sciences and Engineering Research Council of Canada. I.V.\ was partially supported by NSF grant DMS-2338345.

\subsection*{AI Declaration}
The majority of the mathematics for this project was done between May 2025 and May 2026.  The initial draft was produced without any AI assistance.  Subsequently, the authors obtained preliminary referee reports from ChatGPT Astra 6.3 and Claude Fable 5.2 and Opus 5.5.  Besides typos, these reports flagged minor errors in some statements/proofs (Lemmas~\ref{lem:whensplit}, \ref{lem:phi_pullback}, \ref{lem:Wlam}, \ref{lem:mins_3_boxes}, \ref{lem:remove_viable}, \ref{lem:viable_almost_hyp}, \ref{lem:small_base_case}, \ref{lem:good_stay_good}, \ref{lem:special_magic_word}, and \ref{lem:special_commutation} and Theorem~\ref{thm:the_end}), suggested that we prove that \(\m(\lambda) \subset S^\pm_{N(\lambda)}\) when \(\lambda\) is self-dual (which prompted us to add Section~\ref{sec:sd}), and pointed out that the expository Section~\ref{sec:BNconn} (not used in the main results) required more care.  In particular, Astra 6.3 located the reference \cite{lieblich.osserman} and explained the geometry of the bijection between a standard tableau and its semistandard dual in Section~\ref{sec:BNconn}. The initial draft produced without AI and AI referee reports are available upon request.

\section{Preliminaries} \label{sec:preliminaries}

\subsection{The affine symmetric groups}\label{sec:affine_symmetric}

Every element of \(\tilde{S}_k\) is a word in the generators \(s_0, \dots, s_{k-1}\), and we call such a word \defi{reduced} if it has minimal length (i.e., applying relations~\eqref{eq:Sktilde_rels} never results in consecutive repeated generators).  

An element of \(\tilde{S}_k\) can be represented by a \(k\)-periodic, normalized permutation \(\tau \colon \zz \to \zz\), i.e., one that satisfies
\[\tau(x + k) = \tau(x) + k, \qquad \sum_{i=1}^k \tau(i) = k(k+1)/2.\]
In this language, the generator \(s_i\) corresponds to the permutation
\[ s_i(x) = \begin{cases} x +1, &  \text{if \(x \equiv i \pmod{k}\)}; \\ x -1, &  \text{if \(x \equiv i+1 \pmod{k}\)}; \\ x, &  \text{otherwise.}\end{cases}\]
The length of any reduced word for an affine permutation \(\tau\) is the number of modulo \(k\) residue classes of \defi{inversions} in \(\tau\), i.e., pairs of integers \(a < b\) such that \(\tau(a) > \tau(b)\).

Since an affine permutation \(\tau \in \tilde{S}_k\) is \(k\)-periodic, it is determined by its values on any length \(k\) sequence of consecutive integers.  We define the \defi{(standard) window} of \(\tau \in \tilde{S}_k\) to be the values
\([\tau(1), \tau(2), \dots, \tau(k)]\).
For $i > 0$, the window of the transposition \(s_i\) is \([1,\dots , i+1, i, \dots, k]\); this can be obtained from the identity window \([1, 2, \dots, k]\)  by swapping the \(i\)th and \((i+1)\)st entries.  The window of $s_0$ is 
$
[0,2,3,\dots,  k-1, k+1],
$
coming from swapping the first and last elements of the identity window with their neighbors outside the window.
More generally, the window of a word \(s_{i_r} s_{i_{r-1}} \cdots s_{i_1}\) can be obtained from the window of the word \(s_{i_{r}} \cdots s_{i_{2}}\) by swapping the \(i_1\)st and \((i_1 +1)\)st entries (suitably interpreted if $i_{1} = 0$).  In this way, one can recursively determine the window of an affine permutation given as a word in the generators.

\begin{example}\label{ex:hyp_window}
    Consider the word \(s_2s_1s_3s_2s_0s_3s_1s_0 \in \tilde{S}_4\).  The window of this word can be obtained from the identity window by the following sequences of swaps:
    \[[1, 2, 3, 4] \xrightarrow{s_2} [1, 3, 2, 4] \xrightarrow{s_1} [3, 1, 2, 4] \xrightarrow{s_3} [3, 1, 4, 2] \xrightarrow{s_2} [3, 4, 1, 2] \xrightarrow{s_0}  \]
    \[[-2, 4, 1, 7] \xrightarrow{s_3} [-2, 4, 7, 1] \xrightarrow{s_1} [4, -2, 7, 1] \xrightarrow{s_0} [-3, -2, 7, 8]. \]
    This permutation has the following eight modulo \(4\) representatives for inversions:
    \[(-1, 1), (-1,2), (-1, 5), (-1, 6), (0,1), (0,2), (0,5), (0,6). \qedhere\]
\end{example}

\subsection{\texorpdfstring{\(k\)-cores and \(k\)-core tableaux}{k-cores and k-tableaux}}\label{sec:kcores}

A \defi{partition} $\lambda = (\lambda_1 \geq \lambda_2 \geq \dots \geq \lambda_\ell > 0)$ is a finite weakly decreasing sequence of positive integers. We usually conflate a partition with its \defi{Young diagram} given by placing $\lambda_i$ left-justified boxes in row $i$, where row $1$ is the top row. 
The \defi{hook length} of a box $\bb$ is one more than the sum of the number of boxes strictly right of $\bb$ in its row and the number of boxes strictly below $\bb$ in its column.
For example, in our convention the Young diagram of the partition $(5,3,2)$ is 
\[
\ytableaushort{ \blank {*(gray) \bb} {*(gray) \blank} {*(gray) \blank} {*(gray) \blank}, \blank {*(gray) \blank} \blank,\blank {*(gray) \blank}},
\]
where the hook length of the box labeled $\bb$ is $6$, obtained by counting the shaded cells. The \defi{content} of a box $\bb$ in row $i$, column $j$ is the integer $j-i$, recording which diagonal it lies on.

A \defi{\(k\)-core} is a Young diagram in which no box has hook length \(k\).  
We say that the $k$-core $\Gamma$ has a \defi{removable} (resp.\ \defi{addable}) box in residue $i$ if the boundary of $\Gamma$ (reading from bottom to top) has a horizontal segment followed by a vertical segment (resp.\ vertical segment followed by a horizontal segment) bounding a box whose content is $i \pmod k$. In a $k$-core, no residue $i$ modulo $k$ can have both removable and addable boxes. In other words, every residue $i$ modulo \(k\) is either addable, removable, or neither.

The set of \(k\)-cores admits a left action by \(\tilde{S}_k\), where \(s_i\) either adds a box at every available position with content \(i \pmod{k}\), or removes a box at every available position with content \(i \pmod{k}\), or takes no action (if there are no addable or removable positions with the correct content modulo \(k\)).
With this left \(\tilde{S}_k\)-action, there is an equivariant bijection
\begin{equation}\label{eq:core_bijection}
\{\text{\(k\)-cores}\} \leftrightarrow \tilde{S}_k/S_k.
\end{equation}
(Here we are identifying the finite symmetric group $S_k$ with the subgroup of $\tilde{S}_k$ generated by $s_1, \dots, s_{k-1}$.)

\begin{example}\label{ex:hyp_tableau}
The reduced word \(s_2s_1s_3s_2s_0s_3s_1s_0 \in \tilde{S}_4\) from Example~\ref{ex:hyp_window} corresponds to the following sequence of $4$-cores, beginning with the empty core:
\begin{center}
\begin{tikzpicture}[scale=.25]
\draw (-4,-.5) node{$\emptyset$};
\draw (-2,0) node{\(\xrightarrow{s_0}\)};
\draw (0,0) -- (1,0) -- (1, -1) -- (0,-1) -- (0,0);
\draw (3,0) node{\(\xrightarrow{s_1}\)};
\draw (5,0) -- (5+1,0) -- (5+1, -1) -- (5,-1) -- (5,0);
\draw (6, 0) -- (7,0) -- (7,-1) -- (6, -1) -- (6,0);
\draw (9,0) node{\(\xrightarrow{s_3}\)};
\draw (6 + 5,0) -- (6+5+1,0) -- (6+5+1, -1) -- (6+5,-1) -- (6+5,0);
\draw (6+6, 0) -- (6+7,0) -- (6+7,-1) -- (6+6, -1) -- (6+6,0);
\draw (11,-1) -- (12,-1) -- (12, -2) -- (11, -2) -- (11, -1);
\draw (15,0) node{\(\xrightarrow{s_0}\)};
\draw (6 + 5 +6,0) -- (6+5+1+6,0) -- (6+5+1+6, -1) -- (6+5+6,-1) -- (6+5+6,0);
\draw (6+6+6, 0) -- (6+7+6,0) -- (6+7+6,-1) -- (6+6+6, -1) -- (6+6+6,0);
\draw (11+6,-1) -- (12+6,-1) -- (12+6, -2) -- (11+6, -2) -- (11+6, -1);
\draw (18, -1) -- (19, -1) -- (19, -2) -- (18, -2) -- (18, -1);
\draw (21,0) node{\(\xrightarrow{s_2}\)};
\draw (6 +6 + 5 +6,0) -- (6+6+5+1+6,0) -- (6+6+5+1+6, -1) -- (6+6+5+6,-1) -- (6+6+5+6,0);
\draw (6+6+6+6, 0) -- (6+6+7+6,0) -- (6+6+7+6,-1) -- (6+6+6+6, -1) -- (6+6+6+6,0);
\draw (6+11+6,-1) -- (6+12+6,-1) -- (6+12+6, -2) -- (6+11+6, -2) -- (6+11+6, -1);
\draw (6+18, -1) -- (6+19, -1) -- (6+19, -2) -- (6+18, -2) -- (6+18, -1);
\draw (23, -2) -- (24, -2) -- (24, -3) -- (23, -3) -- (23, -2);
\draw (25, 0) -- (26, 0) -- (26, -1) -- (25, -1);
\draw (28,0) node{\(\xrightarrow{s_3}\)};
\draw (7+6 +6 + 5 +6,0) -- (7+6+6+5+1+6,0) -- (7+6+6+5+1+6, -1) -- (7+6+6+5+6,-1) -- (7+6+6+5+6,0);
\draw (7+6+6+6+6, 0) -- (7+6+6+7+6,0) -- (7+6+6+7+6,-1) -- (7+6+6+6+6, -1) -- (7+6+6+6+6,0);
\draw (7+6+11+6,-1) -- (7+6+12+6,-1) -- (7+6+12+6, -2) -- (7+6+11+6, -2) -- (7+6+11+6, -1);
\draw (7+6+18, -1) -- (7+6+19, -1) -- (7+6+19, -2) -- (7+6+18, -2) -- (7+6+18, -1);
\draw (7+23, -2) -- (7+24, -2) -- (7+24, -3) -- (7+23, -3) -- (7+23, -2);
\draw (7+25, 0) -- (7+26, 0) -- (7+26, -1) -- (7+25, -1);
\draw (33, 0) -- (34, 0) -- (34, -1) -- (33, -1);
\draw (31, -2) -- (32, -2) -- (32, -3) -- (31, -3) -- (31, -2);
\draw (36,0) node{\(\xrightarrow{s_1}\)};
\draw (8+7+6 +6 + 5 +6,0) -- (8+7+6+6+5+1+6,0) -- (8+7+6+6+5+1+6, -1) -- (8+7+6+6+5+6,-1) -- (8+7+6+6+5+6,0);
\draw (8+7+6+6+6+6, 0) -- (8+7+6+6+7+6,0) -- (8+7+6+6+7+6,-1) -- (8+7+6+6+6+6, -1) -- (8+7+6+6+6+6,0);
\draw (8+7+6+11+6,-1) -- (8+7+6+12+6,-1) -- (8+7+6+12+6, -2) -- (8+7+6+11+6, -2) -- (8+7+6+11+6, -1);
\draw (8+7+6+18, -1) -- (8+7+6+19, -1) -- (8+7+6+19, -2) -- (8+7+6+18, -2) -- (8+7+6+18, -1);
\draw (8+7+23, -2) -- (8+7+24, -2) -- (8+7+24, -3) -- (8+7+23, -3) -- (8+7+23, -2);
\draw (8+7+25, 0) -- (8+7+26, 0) -- (8+7+26, -1) -- (8+7+25, -1);
\draw (8+33, 0) -- (8+34, 0) -- (8+34, -1) -- (8+33, -1);
\draw (8+31, -2) -- (8+32, -2) -- (8+32, -3) -- (8+31, -3) -- (8+31, -2);
\draw (38, -3) -- (39, -3) -- (39, -4) -- (38, -4) -- (38, -3);
\draw (40, -1) -- (41, -1) -- (41, -2) -- (40, -2) -- (40, -1);
\draw (44,0) node{\(\xrightarrow{s_2}\)};
\draw (8+8+7+6 +6 + 5 +6,0) -- (8+8+7+6+6+5+1+6,0) -- (8+8+7+6+6+5+1+6, -1) -- (8+8+7+6+6+5+6,-1) -- (8+8+7+6+6+5+6,0);
\draw (8+8+7+6+6+6+6, 0) -- (8+8+7+6+6+7+6,0) -- (8+8+7+6+6+7+6,-1) -- (8+8+7+6+6+6+6, -1) -- (8+8+7+6+6+6+6,0);
\draw (8+8+7+6+11+6,-1) -- (8+8+7+6+12+6,-1) -- (8+8+7+6+12+6, -2) -- (8+8+7+6+11+6, -2) -- (8+8+7+6+11+6, -1);
\draw (8+8+7+6+18, -1) -- (8+8+7+6+19, -1) -- (8+8+7+6+19, -2) -- (8+8+7+6+18, -2) -- (8+8+7+6+18, -1);
\draw (8+8+7+23, -2) -- (8+8+7+24, -2) -- (8+8+7+24, -3) -- (8+8+7+23, -3) -- (8+8+7+23, -2);
\draw (8+8+7+25, 0) -- (8+8+7+26, 0) -- (8+8+7+26, -1) -- (8+8+7+25, -1);
\draw (8+8+33, 0) -- (8+8+34, 0) -- (8+8+34, -1) -- (8+8+33, -1);
\draw (8+8+31, -2) -- (8+8+32, -2) -- (8+8+32, -3) -- (8+8+31, -3) -- (8+8+31, -2);
\draw (8+38, -3) -- (8+39, -3) -- (8+39, -4) -- (8+38, -4) -- (8+38, -3);
\draw (8+40, -1) -- (8+41, -1) -- (8+41, -2) -- (8+40, -2) -- (8+40, -1);
\draw (49, -1) -- (50, -1) -- (50, -2) -- (49, -2) -- (49, -1);
\draw (47, -3) -- (48, -3) -- (48, -4) -- (47, -4) -- (47, -3);
\end{tikzpicture}
\end{center}
The core \(\Gamma = (4^2, 2^2)\) therefore corresponds to the word \(s_2s_1s_3s_2s_0s_3s_1s_0\) under the bijection~\eqref{eq:core_bijection}.
\end{example}

We can furthermore identify elements of \(\tilde{S}_k/S_k\) with affine permutations $\tau$ such that the rightmost element of every reduced word for $\tau$ is \(s_0\); such affine permutations are called \defi{$0$-Grassmannian}, as they index the \defi{Schubert cells} of the \defi{affine Grassmannian} for the group $\mathrm{SL}_k(\C)$.  
The window of the affine permutation corresponding to a \(k\)-core \(\Gamma\) can be obtained by considering the boundary of \(\Gamma\).  If we imagine that the boundary continues below and to the right of the core, and we label the boundary edges beginning with \(1\) in the first horizontal box reading from the bottom left, then the entries of the window are the contents of the boxes above the first horizontal boundary segment in each residue class mod \(k\), sorted to be in increasing order.

\begin{example}\label{ex:hyp_window2}
    In Example~\ref{ex:hyp_window} we computed that the window of \(s_2s_1s_3s_2s_0s_3s_1s_0 \in \tilde{S}_4\) is \([-3, -2, 7, 8]\).  We can also see this from the corresponding \(4\)-core, where the first horizontal segment in each residue class is labeled:

\begin{center}

\begin{tikzpicture}[scale=.5]
{\scriptsize
\draw (0,0) -- (8,0) --(4,0) -- (4, -2) -- (0,-2);
\draw (5,0) -- (5, -.1);
\draw (6,0) -- (6, -.1);
\draw (7,0) -- (7, -.1);
\draw (0, -1) -- (4, -1);
\draw (0, -3) -- (2, -3);
\draw (0,0) -- (0, -5) -- (0, -4) -- (2, -4) -- (2,0);
\draw (1, 0) -- (1, -4);
\draw (3, 0) -- (3, -2);
\filldraw[color=white] (0.5, -4) circle (8pt);
\draw (0.5, -4) node{\(1\)};
\filldraw[color=white] (1.5, -4) circle (8pt);
\draw (1.5, -4) node{\(2\)};
\filldraw[color=white] (6.5, 0) circle (8pt);
\draw (6.5, 0) node{\(3\)};
\filldraw[color=white] (7.5, 0) circle (8pt);
\draw (7.5, 0) node{\(4\)};
}
\end{tikzpicture}
\end{center}
\vspace{-20pt}
\end{example}

Under the bijection between $0$-Grassmannian elements of $\tilde{S}_k$ and $k$-cores, a reduced word \(s_{i_g} \cdots s_{i_2}s_{0}\) for a given affine permutation corresponds to a filling of the corresponding \(k\)-core with the symbols \(1, \dots, g\), where the symbol \(n\) is added in all available positions with content \(i_n \pmod k\). 
Notice that in such a filling, a symbol is repeated in every available box that is lattice distance a multiple of \(k\) away.
We call such a filling of a \(k\)-core a \defi{\(k\)-core tableau}. (In \cite{larson.larson.vogt}, these were called \emph{efficiently filled $k$-core tableaux}, while in  \cite[Definition 27]{lapointe-morse}, these were called \emph{standard $(k-1)$-tableaux}.)
Thus, there is an explicit bijection between the reduced words of any $0$-Grassmannian affine permutation $\tau \in \tilde{S}_k$ and the $k$-core tableaux on the $k$-core corresponding to $\tau$. Given a $k$-core tableau $A$, we write 
\[A[n] \colonequals \text{content modulo \(k\) of the cell(s) containing value $n$ in $A$} \  \in \zz/k\zz.\]

\begin{example}\label{ex:hyp_tableau2}
The word in Example~\ref{ex:hyp_tableau} corresponds to the following \(4\)-core tableau:
\[
A = 
\tableau{
1&2&5& 6\\
3&4&7&8\\
5&6\\
7&8
} \]
In this example, $A[2] = 1$ and $A[3] = -1 = 3 \pmod 4$. The residue $A[8] = 2 \pmod 4$ is the only removable residue, while $0 \pmod 4$ is the only addable residue.
\end{example}

We will use the following easy fact.

\begin{lem} \label{lem:backfill}
Suppose $\Gamma$ is a $k$-core with residue $i \pmod k$ removable.  Let \(g\) denote the length of a reduced word for the corresponding affine permutation. Let $\Gamma' = s_i\Gamma$, i.e., the $k$-core obtained from $\Gamma$ by removing all removable boxes with content $i \pmod k$.
Any $k$-core tableau $A'$ on $\Gamma'$ extends to a $k$-core tableau $A$ on $\Gamma$ such that \[
A[n] = \begin{cases}
    A'[n], & \text{if $n < g$;} \\
    i, & \text{if $n = g$}.
\end{cases}
\]
\end{lem}

\subsection{\texorpdfstring{\((k-1)\)-bounded partitions}{k-1-bounded partitions}} \label{sec:partitions}

We will use one further class of important combinatorial objects in bijection with \(k\)-cores and \(0\)-Grassmannian affine permutations.  A partition \(\lambda = (\lambda_1, \cdots, \lambda_r)\) is called \defi{\((k-1)\)-bounded} if \(\lambda_i \leq k-1\) for all \(i\), that is, if its \defi{width} is at most $k-1$.  We write $\ell(\lambda) = r$ for the number of rows of $\lambda$.

The set of \((k-1)\)-bounded partitions is in canonical bijection with the set of \(k\)-cores via the mutually-inverse operations
\begin{center}
\begin{tikzcd}
\{\text{$k$-cores}\} \arrow[bend right = 20, swap]{r}{\mbox{\large $\fp$}} & \phantom{hi hi hi hi hi hi hi hi hi} \{\text{$(k-1)$-bounded partitions}\} \arrow[bend right = 20, swap]{l}{\mbox{\large $\fc$}},
\end{tikzcd}
\end{center}
 which we recall from \cite[Section 1.2 \& Proposition 1.3]{llmssz}.
Given a $k$-core $\Gamma$, the associated $(k-1)$-bounded partition $\fp(\Gamma) = \lambda$ is defined by 
\[\lambda_i = \#\{(i,j) \in \Gamma : \mathrm{hook}_\Gamma(i,j) \leq k-1\}.\]
Pictorially, $\fp(\Gamma)$ is obtained by deleting all cells in $\Gamma$ with hook length $\geq k$ (colored in grey below) and then sliding all remaining cells to the left. For example, in the $4$-core below, we have
\[
\Gamma = 
\tableau{
\graysqr{} & \graysqr{} &{}& {}\\
\graysqr{}&\graysqr{}&{}&{}\\
{}&{}\\
{}&{}
}
\quad \xlongrightarrow{\fp}
\quad \tableau{
{}& {}\\
{}&{}\\
{}&{}\\
{}&{}
} = \fp(\Gamma).
\]
The number \(|\fp(\Gamma)|\) of boxes in $\fp(\Gamma)$ is equal to the length of a reduced word for the associated $0$-Grassmannian affine permutation (cf., e.g., \cref{ex:hyp_tableau}).
If $A$ is a $k$-core tableau on $\Gamma$, then we will write $\fp(A) = \fp(\Gamma)$.

The inverse operation $\fc$ is defined as follows. Starting with the smallest row (at the bottom) of a $(k-1)$-bounded partition and working upwards, we slide rows to the right until the result is a $k$-core. More precisely, at each step we calculate the hook length of the leftmost box $\bb$ in a given row $n$. If $\bb$ has hook length $k$ or greater, then we slide row $n$ and all rows above it rightwards until the hook length of the translation of $\bb$ becomes strictly less than $k$. Then we move up to the next row and repeat. This procedure associates to each box $\bb \in \lambda$ a box $\fc(\bb) \in \fc(\lambda)$.
We will sometimes refer to the content of a box $\bb$ of $\lambda$ in the associated core, by which we mean the content of the translated box $\fc(\bb) \in \fc(\lambda)$.

We say that a box $\bb$ in a $(k-1)$-bounded partition $\lambda$ is \defi{removable} if $\lambda - \bb = \fp(s_i\fc(\lambda))$ for some $i$.
The box $\bb$ is removable if and only if $\fc(\bb) \in \fc(\lambda)$ is removable and
there is no box $\bb'$ in a strictly lower row of $\lambda$ such that \(\fc(\bb')\) is removable and $\fc(\bb)$ and $\fc(\bb')$ have the same content (modulo $k$) in the $k$-core $\fc(\lambda)$.
For example, if $k = 4$ and $\lambda = (3,2,1)$, the boxes $\bb'$ and $\bb''$ at the right ends of the second and third rows of $\lambda$, respectively, are removable; however, the box $\bb$ at the right end of the top row is \emph{not} removable because the content of $\fc(\bb)$ is $4$, while $\fc(\bb')$ has content $0 = 4 \pmod k$:
\begin{equation} \label{eq:c}
\begin{scaletab}{2.1}
\lambda = 
\ytableaushort{
\blank \blank \bb,
\blank {\bb'},
{\bb''}}
\qquad 
\xlongrightarrow{\fc}
\qquad
\ytableaushort{
{*(gray)\blank}  {*(gray)\blank}  \blank \blank  {\fc(\bb)},
\blank {\fc(\bb')},
{\fc(\bb'')}}
= \fc(\lambda).
\end{scaletab}
\end{equation}
Correspondingly, $\fc((2,2,1))$ is not obtained from $\fc((3,2,1))$ by removing a box.

For a $k$-core $\Gamma$, let $\Gamma^T$ denote its transpose, obtained by reflecting the Young diagram across the main diagonal. 
The corresponding operation on $(k-1)$-bounded partitions $\lambda$ is the \defi{$k$-conjugate}, 
\[\kconj{\lambda}\colonequals \fp(\fc(\lambda)^T).\]
For example, considering \eqref{eq:c}, reflecting $\fc((3,2,1))$ across the diagonal, and then removing the shaded boxes, one sees that
\[(3,2,1)^{\langle 4 \rangle} = (2,1,1,1,1).\]

For a $(k-1)$-bounded partition $\lambda$, we define
$\mathcal{T}^k(\lambda)$ to be the set of all $k$-core tableaux on $\fc(\lambda)$. The set 
$\mathcal{T}^k(\lambda)$ is in canonical bijection with the set of reduced words for the associated $0$-Grassmannian affine permutation.
We then set
\[N(\lambda) \colonequals \#\mathcal{T}^k(\lambda).\]
Note that $N(\lambda)$ depends implicitly on $k$; the value of $k$ should always be clear from context.

\medskip 
Some of our arguments will make use of a special $k$-core tableau, defined as follows. Let $\lambda$ be a $(k-1)$-bounded partition. Bijectively fill the boxes of $\lambda$ with the values $1, \ldots, |\lambda|$ in English reading order (by rows from top to bottom) to obtain the \defi{superstandard Young tableau} $T_\lambda$.

\begin{lem} \label{rowfill}
Let $\lambda$ be a $(k-1)$-bounded partition with $|\lambda| = g$ and consider the superstandard tableau $T_\lambda$.
Set $i_n \colonequals T_\lambda[n]$. Then \[s_{i_g} \cdots s_{i_2} s_{i_1}\]
is a reduced word for the corresponding $0$-Grassmannian element of $\widetilde{S}_k$, and hence
defines a $k$-core tableau $R_\lambda$ on $\fc(\lambda)$. Moreover, $T_\lambda[n] = R_\lambda[n]$ for all $n$.
\end{lem}
\begin{proof}
We argue by induction on $g$.
The box $\bb$ at the right end of the bottom row of $\lambda$ is always a removable box. Moreover, the content $i_g$ of  the box $\bb \in \lambda$ is the same as the content of this box in $\fc(\lambda)$. Let $\Gamma = \fc(\lambda)$ and let $\Gamma' = s_{i_g}\Gamma$.
By our inductive hypothesis, $s_{i_{g-1}} \cdots s_{i_2} s_{i_1}$ is a reduced word for the $0$-Grassmannian affine permutation corresponding to $\Gamma'$.
This yields a $k$-core tableau $R_{\lambda - \bb}$ on $\Gamma'$, which extends to a $k$-core tableau $R_\lambda$ on $\Gamma$, as in \cref{lem:backfill},  with $g$ in residue $i_g$. Equivalently,
$s_{i_g}s_{i_{g-1}} \cdots s_{i_2} s_{i_1}$ is a reduced word for the $0$-Grassmannian affine permutation corresponding to $\Gamma$. The equality $T_\lambda[n] = R_\lambda[n]$ holds for all $n$ by construction.
\end{proof}

We call the $k$-core tableau $R_\lambda$ constructed in \cref{rowfill} the \defi{row filling} of the $k$-core $\fc(\lambda)$.

\begin{example}\label{ex:hyp_word}
    Returning to the \(4\)-affine permutation with window \([-3, -2, 7, 8]\) of Example~\ref{ex:hyp_window}, the \(3\)-bounded partition is \(\lambda = (2,2,2,2)\).
    Under the bijections explained above, the row filling $R_\lambda$ corresponds to the reduced word
    \(s_2s_1s_3s_2s_0s_3s_1s_0 \in \tilde{S}_4\), whose $4$-core tableau is given in Example \ref{ex:hyp_tableau2}.
\end{example}

\subsection{\texorpdfstring{Special line bundles associated to $(k-1)$-bounded partitions}{Special line bundles associated to k-1-bounded partitions}} \label{sec:special_line_bundles}

Given a splitting type \(\vec{e}\) of length \(k\), we associate a Young diagram $\Gamma(\vec{e})$, obtained by overlaying, for all \(m \in \zz\), the rectangles of width \[
h^0(\O(\vec{e}(m))) = \sum_{i=1}^k \max(e_i + m + 1, 0)
\]
by height 
\[
h^1(\O(\vec{e}(m))) = \sum_{i=1}^k \max(-e_i - m - 1, 0),\]
aligned at their upper left corner. 
(There are only finitely many \(m\) for which both these dimensions are nonzero.)
By \cite[Proposition 5.6]{larson.larson.vogt}, $\Gamma(\vec{e})$ is a $k$-core with
\[|\fp(\Gamma(\vec{e}))| = u(\vec{e}),\]
where $u(\vec{e})$ is the expected codimension defined in \eqref{eq:defu}.
We shall write 
\[\lambda(\vec{e}) \colonequals \fp(\Gamma(\vec{e})).\]

\begin{example}\label{ex:hyp_core}
    The \(4\)-core of the splitting type \(\vec{e} = (-3, -3, 0, 0)\) is obtained by overlaying the following rectangles for \(m=0, 1\):
    \begin{center}
        \begin{tikzpicture}[scale=.3]
        {\small
            \draw (0,0) -- (2,0) -- (2, -4) -- (0, -4) -- (0,0);
            \draw (1,0) -- (1, -4);
            \draw (0, -1) -- (2, -1);
            \draw (0, -2) -- (2, -2);
            \draw (0, -3) -- (2, -3);
            \draw (1, -5) node{\(m=0\)};

            \draw (5, -1) node{\(+\)};

            \draw (8, 0) -- (12,0) -- (12, -2) -- (8, -2) -- (8,0);
            \draw (8, -1) -- (12, -1);
            \draw (9, 0) -- (9, -2);
            \draw (10, 0) -- (10, -2);
            \draw (11, 0) -- (11, -2);
            \draw (10, -3) node{\(m=1\)};

            \draw (15, -1) node{\(=\)};
            
            \draw (18,0) -- (22,0) -- (22, -2);
            \draw (18, -4) -- (18,0);
            \draw (20, -4) -- (20,0);
            \draw (19,0) -- (19, -4);
            \draw (21, 0) -- (21, -2);
            \draw (18, -1) -- (22, -1);
            \draw (18, -2) -- (22, -2);
            \draw (18, -3) -- (20, -3);
            \draw (18, -4) -- (20, -4);
            }
        \end{tikzpicture}
    \end{center}
    This \(4\)-core corresponds to the affine permutation with window \([-3, -2, 7, 8]\) and $3$-bounded partition $\lambda = (2,2,2,2)$ that we have seen in Examples~\ref{ex:hyp_window}, \ref{ex:hyp_tableau}, \ref{ex:hyp_window2}, \ref{ex:hyp_tableau2}, and \ref{ex:hyp_word}.
\end{example}

Only certain $k$-cores (and associated $(k-1)$-bounded partitions) arise from splitting types. Indeed, one can check that the $k$-cores associated with splitting types are precisely the $k$-cores with a unique removable residue mod $k$.
Nevertheless, in \cite{aggarwal}, the association between $k$-cores and special line bundles is extended to incorporate all $k$-cores. This extension requires a marked point $p \in C$ such that $p$ is a point of total ramification of the degree $k$ cover $f\colon C \to \pp^1$.
Given a line bundle $L$ on such a cover, we form the collection of lattice points 
\[\{(h^0(L(ap)), -h^1(L(ap))) : a \in \zz\}.\]
Because exactly one of $h^0$ or $-h^1$ increases by one when we twist up by $p$, these lattice points are the boundary of a Young diagram $\Gamma(L,p)$. In fact, $\Gamma(L,p)$ is a $k$-core by \cite[Remark 2.10]{aggarwal}.
Because $h^0(L) = h^1(\omega_C \otimes L^\vee)$ and $h^1(L) = h^0(\omega_C \otimes L^\vee)$, it follows that the diagram associated to the Serre dual of $L$ is the transpose of the diagram associated to $L$:
\begin{equation} \label{eq:Gamma^T}
\Gamma(\omega_C \otimes L^\vee, p) = \Gamma(L,p)^T.
\end{equation}
Notice that when $k \mid a$, we have 
\[h^i(C, L(ap)) = h^i(C, L\otimes f^*\O_{\pp^1}(\tfrac{a}{k})) = h^i(\pp^1, f_*L \otimes \O_{\pp^1}(\tfrac{a}{k})), \qquad i=0,1.\]
Thus, if $L$ has splitting type $\vec{e}$, then $\Gamma(L,p)$ contains $\Gamma(\vec{e})$.

\begin{remark}
    More generally, \cite{aggarwal} uses two marked points of total ramification to extend this association to all affine permutations, not just $0$-Grassmannian ones. Here, we restrict discussion to the association between line bundles and $k$-cores in the setting with a single marked point of total ramification. 
\end{remark}

For a given degree $d$, we define
\begin{equation}\label{eq:defWlam}
    W^\lambda(C) = W^\lambda(C, p) \colonequals \{L \in \Pic^d(C): \Gamma(L,p) \text{ contains } \fc(\lambda)\}.
\end{equation}
Let $\tau \in \widetilde{S}_k$ be the $0$-Grassmannian permutation associated with the $(k-1)$-bounded partition $\lambda$. Then, by \cite[Remark 2.10]{aggarwal}, we have that $W^\lambda(C) \subset \Pic^{g-1}(C)$ agrees with the $1$-pointed transmission locus $W^\tau(C, p)$.
Note that tensoring with $\O_C(p)$ defines an isomorphism $\Pic^d(C) \to \Pic^{d+1}(C)$ which carries $W^\lambda(C) \subset \Pic^d(C)$ to $W^\lambda(C) \subset \Pic^{d+1}(C)$. (In \cite{aggarwal}, the $W^\lambda(C)$ for different degrees $d$ are indexed by corresponding shifts of the affine permutation $\tau$; the unshifted permutation corresponds to Euler characteristic zero, i.e.\ degree $g - 1$.)
We will often find it convenient to work in the degree $d$ such that for general $L \in W^\lambda(C)$, we have
$h^0(L) = 1$ and $h^1(L) = \ell(\lambda)$ is the number of rows in $\lambda$. By Riemann--Roch, this is $d = g - \ell(\lambda)$. In this degree, the point $(h^0(L), -h^1(L)) = (1, -\ell(\lambda))$ on the boundary of $\fc(\lambda)$ is the right end of the first horizontal boundary segment.

The main theorem of \cite{aggarwal} describes the geometry of $W^\lambda(C)$ 
for general $f \colon C \to \pp^1$ totally ramified at $p$. Namely, $W^\lambda(C) \subset \Pic^d(C)$ has pure dimension $g - |\lambda|$, and 
in the case when $|\lambda| = g$, we have that $W^\lambda(C)$ consists of $N(\lambda)$ reduced points \cite[Theorem 1.1]{aggarwal}. The dimension statement implies that for general $L \in W^\lambda(C)$, one has $\Gamma(L,p) = \fc(\lambda)$, and in case $|\lambda| = g$, one has $\Gamma(L,p) = \fc(\lambda)$ for all $L \in W^\lambda(C)$.

\subsection{Limit line bundles and self-dual partitions}\label{sec:sd}

We first very briefly recall the degeneration that relates the Brill--Noether locus \(W^\lambda(C, p)\) to the combinatorics of \(k\)-core tableaux; see \cite{larson.larson.vogt, aggarwal} or \cite[Section 2]{larson.vogt} for more details.  Let \(\lambda\) be a \((k-1)\)-bounded partition with \(g  = |\lambda|\).  The spaces of \(\lambda\)-positive line bundles \(W^\lambda(C, p)\) fit together to a universal \(\W^\lambda(\mathcal{C}, \fp) \to \H_{k, g, 1}\).
 This extends over a partial compactification \(\overline{\H}_{k, g, 1}^{\smch}\) (where, roughly, the curve \(C\) is allowed to degenerate to a chain of smooth curves) to the space of \defi{\(\lambda\)-positive limit line bundles} \(W^\lambda(\mathcal{C}^{\smch}, \fp) \to \overline{\H}_{k, g, 1}^{\smch}.\)
A \defi{limit line bundle} of degree \(d\) on a chain curve is equivalent to the data of a line bundle of degree \(d\) on each component, called the \defi{aspects} of the limit line bundle.
 
In \cite{larson.larson.vogt, aggarwal}, the authors make use of the special point \([X, p^g]\in \overline{\H}^{\smch}_{k, g, 1}\) consisting of a chain of \(g\) elliptic curves \(E^1, \dots, E^g\)
\begin{center}
\begin{tikzpicture}
\draw (0, 0) .. controls (1, -1) and (2, -1) .. (3, 0);
\draw (2, 0) .. controls (3, -1) and (4, -1) .. (5, 0);
\draw (4, 0) .. controls (5, -1) and (6, -1) .. (7, 0);
\filldraw (7.8, -0.5) circle[radius=0.02];
\filldraw (7.5, -0.5) circle[radius=0.02];
\filldraw (7.2, -0.5) circle[radius=0.02];
\draw (8, 0) .. controls (9, -1) and (10, -1) .. (11, 0);
\draw (10, 0) .. controls (11, -1) and (12, -1) .. (13, 0);
\filldraw (0.5, -0.42) circle[radius=0.03];
\filldraw (2.5, -0.42) circle[radius=0.03];
\filldraw (4.5, -0.42) circle[radius=0.03];
\filldraw (10.5, -0.42) circle[radius=0.03];
\filldraw (12.5, -0.42) circle[radius=0.03];
\draw (0.5, -0.75) node{$p^0$};
\draw (2.5, -0.75) node{$p^1$};
\draw (4.5, -0.75) node{$p^2$};
\draw (10.5, -0.8) node{$p^{g - 1}$};
\draw (12.5, -0.8) node{$p^g$};
\draw (1.5, -0.95) node{$E^1$};
\draw (3.5, -0.95) node{$E^2$};
\draw (5.5, -0.95) node{$E^3$};
\draw (9.5, -0.95) node{$E^{g - 1}$};
\draw (11.5, -0.95) node{$E^g$};
\end{tikzpicture}
\end{center}
where the points \(p^{i-1}\) and \(p^i\) on \(E^i\) differ by torsion of exact order \(k\).

It is proved in \cite{larson.larson.vogt, aggarwal}
that the fiber \(W^\lambda(\mathcal{C}^{\smch}, \fp)|_{[X, p^g]} = W^\lambda(X, p^g)\) is:
\begin{enumerate}
    \item\label{it:flat} The flat limit of \(W^\lambda(C, p)\) for a smoothing \((C, p)\) of \((X, p^g)\) (\cite[Corollary 7.6]{larson.larson.vogt}, \cite[Corollary 4.7]{aggarwal}), and
    \item\label{it:Tk} A set of reduced points naturally in bijection with \(\mathcal{T}^k(\lambda)\) (\cite[Section 4]{larson.larson.vogt}, \cite[Section 3.2]{aggarwal}.)
\end{enumerate}
The bijection in \eqref{it:Tk} is as follows: Given a \(k\)-core tableau \(A \in \mathcal{T}^k(\lambda)\), the associated \(\lambda\)-positive limit line bundle \(L_A\) of degree \(d\) on \(X\) has aspects
\begin{equation}\label{eq:aspects}
    L_A^i \colonequals L_A^{E^i} = \O_{E^i}((A[i] + i -1)p^{i-1} + (d - A[i] - i +1)p^i).
\end{equation}

We now suppose that \(\lambda = \kconj{\lambda}\).  Then for any \(A \in \mathcal{T}^k(\lambda)\), the transpose tableau \(A^T\) is also an element of \(\mathcal{T}^k(\lambda)\).  The following lemma shows that this operation corresponds to Serre duality of limit line bundles.

\begin{lem} \label{lem:serre_duals}
    Suppose that \(\lambda = \kconj{\lambda}\), \(d=g-1\), and  \(A \in \mathcal{T}^k(\lambda)\).
    The limit line bundle \(L_{A^T}\) is the Serre dual of \(L_A\).
\end{lem}
\begin{proof}
    For all \(1 \leq i \leq g\), the contents in the transpose satisfy 
    \begin{equation}\label{eq:transpose_content}
    A^T[i] \equiv -A[i] \pmod{k}.
    \end{equation}

    Let \(\omega_X\) denote the dualizing sheaf of the chain \(X\) of \(g\) elliptic curves.  This corresponds to a limit line bundle of degree \(2g-2\) on \(X\), whose \(i\)th aspect is
    \[\omega_X^i \colonequals \O_{E^i}(2(i-1)p^{i-1} + 2(g-i)p^i).\]
    Using~\eqref{eq:aspects}, the Serre dual of the limit line bundle \(L_A\) therefore has \(i\)th aspect
    \begin{align*}
    (L_A^\vee \otimes \omega_X)^i &= (L_A^i)^\vee \otimes \omega_X^i \\
    &= \O_{E^i}((-A[i] + i -1)p^{i-1} + ((2g-2-d) + A[i] - i + 1)p^i) \\
    & \simeq \O_{E^i}((A^T[i] + i -1)p^{i-1} + (d - A^T[i] - i + 1)p^i) & \text{(by \eqref{eq:transpose_content})}\\
    &= L_{A^T}^i. \qedhere
    \end{align*}
\end{proof}

\begin{remark}
    Recall that by twisting by the point \(p\), the loci \(W^\lambda(C, p)\) in different degrees \(d\) are identified.  Twisting a limit line bundle on \(X\) by \(ap^g\)  for \(a \in \zz\) has the effect of twisting each aspect \(L^i\) by \(ap^{i}\).
\end{remark}

\begin{proof}[Proof of Theorem~\ref{thm:main}\eqref{part:selfdual}]
After tensoring with $\O(p)$ it suffices to treat the case when the degree $d$ is $g - 1$.
Since \(\lambda = \kconj{\lambda}\), we have \(\fc(\lambda) = \fc(\lambda)^T\).  Therefore, by~\eqref{eq:Gamma^T}, if \(L \in W^\lambda(C, p)\), then the Serre dual \(\omega_C \otimes L^\vee\) is also in \(W^\lambda(C, p)\).  Hence Serre duality gives an involution on \(\W^\lambda \to \H_{k, g, 1}\).  Since $\omega_C$ is preserved by monodromy, any Serre dual pair must be sent to another Serre dual pair. 
 Additionally, Lemma \ref{lem:serre_duals} shows that the limit in \(W^\lambda(X, p^g)\) of a pair of Serre dual line bundles corresponds to a pair of transpose tableaux. If $g > 1$, then no tableau is its own transpose. Hence, for general $(C, p) \in \H_{k,g,1}$, no $L \in W^\lambda(C, p)$ is its own Serre dual. Thus, the points of $W^\lambda(C, p)$ can be partitioned into groups $(L, L^\vee \otimes \omega_C)$ of size two. This proves that $\m(\lambda)$ is contained in the hyperoctahedral group $S_{N(\lambda)/2}^{\pm}$.  
\end{proof}

\begin{remark}
 Viewing $\m(\lambda)$ as a subgroup of the permutations of $\mathcal{T}^k(\lambda)$, Lemma~\ref{lem:serre_duals} and the proof above show that $\m(\lambda)$ is contained in the subgroup $S_{N(\lambda)/2}^{\pm}$ preserving pairs of transposed tableaux.  To prove the lower bound in Theorem~\ref{thm:main}\eqref{part:selfdual2}, it suffices to show that the image of the map \(\c(\lambda)\) to \(S_{N(\lambda)/2}\) induced by the action on transposed pairs of tableaux contains \(A_{N(\lambda)/2}\).  We do this in Section~\ref{sec:few}.
\end{remark}

\subsection{The combinatorial monodromy group} \label{sec:comb}

Let \(\lambda\) be a \((k-1)\)-bounded partition and let \(g \colonequals |\lambda|\) so that \(\W^\lambda \to \H_{k, g, 1}\) is generically finite of degree \(N = N(\lambda)\).  In this section we explicitly describe a subgroup \(\c(\lambda) \subset S_{N}\), which we term the \defi{combinatorial monodromy group}, since it is  defined in terms of natural combinatorial operations on \(k\)-core tableaux on \(\fc(\lambda)\)/reduced words for the corresponding \(0\)-Grassmannian affine permutation.
It is proved in \cite[Theorem 1.2]{larson.vogt} that this is a subgroup of the monodromy group \(\m(\lambda)\) of the cover \(\W^\lambda \to \H_{k, g, 1}\).

There are two relations~\eqref{eq:Sktilde_rels} in \(\tilde{S}_k\): (1) the commutation \(s_js_\ell = s_\ell s_j\) if \(j - \ell \not\equiv \pm 1\), and (2) the braid \(s_js_{j+1}s_j = s_{j+1}s_js_{j+1}\).  Using the bijection between reduced words and \(k\)-core tableaux, these relations define two families of permutations of \(\mathcal{T}^k(\lambda)\).

\begin{definition}\label{def:CinBi}
    Let \(T \in \mathcal{T}^k(\lambda)\).
    \begin{itemize}
        \item For \(i \in \{1, \dots, g-1\}\) and \(n \in \{2, \dots, \lfloor k/2 \rfloor\}\), the \defi{commutation of \(i\) and \(i+1\) at distance \(\pm n\)} of \(T\) is \(\sC_{i,n} T \in \mathcal{T}^k(\lambda)\) satisfying
        \[\sC_{i,n} T[j] = \begin{cases} T[j+1] & : \ j=i, \text{ and } T[i] - T[i+1] \equiv \pm n \pmod{k}, \\ T[j-1] & : \ j=i+1, \text{ and } T[i] - T[i+1] \equiv \pm n \pmod{k} \\ T[j] & : \ \text{else.} \end{cases}\]
        \item For \(i \in \{1, \dots, g-2\}\), the \defi{braid of \(i, i+1, i+2\)} of \(T\) is \(\sB_i T \in \mathcal{T}^k(\lambda)\) satisfying
        \[\sB_{i} T[j] = \begin{cases} T[j+1] & : \ j=i \text{ or } i+1, \text{ and } T[i] \equiv T[i+1] \pm 1 \pmod{k}, \\ & \qquad \qquad \qquad \text{ and } T[i] \equiv T[i+2] \pmod{k} \\ T[j-1] & : \ j=i+2, \text{ and } T[i] \equiv T[i+1] \pm 1 \pmod{k}, \\ & \qquad \qquad \qquad \text{ and } T[i] \equiv T[i+2] \pmod{k} \\ T[j] & : \ \text{else.} \end{cases}\]
    \end{itemize}
    In particular, \(\sC_{i,n} T = T\) if \(T[i] - T[i+1] \not\equiv \pm n \pmod{k}\) and \(\sB_i T = T\) if \(T[i] \not\equiv T[i+1] \pm 1 \pmod{k}\) or \(T[i] \not\equiv T[i+2] \pmod{k}\).
    Write \(\sC_{i,n}, \sB_i \in \operatorname{Perm}(\mathcal{T}^k(\lambda)) \simeq S_{N(\lambda)}\) for these permutations.  Write \(\sC_i \colonequals \prod_n \sC_{i,n}\).
\end{definition}

If \(T[i] - T[i+1] \not \equiv \pm 1\), then \(\sC_{i,n} T \neq T\) for exactly one value of \(n \in \{2, \dots, \lfloor k/2 \rfloor\}\), and \(\sC_i T = \sC_{i,n}T\) for that \(n\).  

\begin{remark}
    When \(k=3\), the set \(\{2, \dots, \lfloor k/2 \rfloor\}\) is empty, and so there are no commutations.  When \(k=4\), the only commutation distance is \(2\) and so \(\sC_i = \sC_{i, 2}\) in \(\operatorname{Perm}(\mathcal{T}^4(\lambda))\).
\end{remark}

\begin{example}
    Let \(k=4\) and \(\lambda = (3, 2, 1)\).  The set \(\mathcal{T}^4(\lambda)\) is
    \[
\tableau{
1&3&4&5& 6\\
2&6\\
4\\
} \qquad
\tableau{
1&2&3&4& 6\\
4&6\\
5\\
} \qquad
\tableau{
1&2&3&4&5\\
4&5\\
6\\
} \qquad 
\tableau{
1&2&4&5& 6\\
3&6\\
4\\
}
\]
Using this ordering to give an isomorphism of \(\operatorname{Perm}(\mathcal{T}^4(\lambda)) \simeq S_4\), we have \(\sC_2 = (14), \sC_5 = (23), \sB_3 = (24),\) and all other commutations and braids are trivial.
\end{example}

\begin{definition}
    We write \(\c(\lambda) \subset S_{N(\lambda)}\) for the subgroup generated by the \(\sC_{i,n}\) and \(\sB_j\) for \(1 \leq i \leq g-1\), \(2 \leq n \leq \lfloor k/2 \rfloor\), and \(1 \leq j \leq g-2\).  This is well-defined up to conjugacy.
\end{definition}

It will sometimes be convenient to talk about braids and commutations in the abstract, so that we can have them act on the set of \(k\)-core tableaux associated to \textit{different} \((k-1)\)-bounded partitions.

\begin{definition} \leavevmode
\begin{enumerate}
    \item The \(g\)th combinatorial monodromy group \(\c_g\) is the abstract group generated by symbols \(\sC_{i,n}\) for $1 \leq i \leq g-1$ and \(2 \leq n \leq \lfloor k/2 \rfloor\) and by \(\sB_i\) for \(1 \leq i \leq g-2\).
    \item The \(g\)th \(k\)-affine Bender--Knuth group \(\bk_g < \c_g\) is the abstract group generated by symbols \(\sC_{i}\) for $1 \leq i \leq g-1$ and \(\sB_i\) for  \(1 \leq i \leq g-2\).
    \end{enumerate}
    For any \((k-1)\)-bounded partition \(\lambda\) with \(|\lambda|=g\), the groups \(\c_g\) and \(\bk_g\) act on \(\mathcal{T}^k(\lambda)\) as in \cref{def:CinBi}. 
    These actions are transitive, since the reduced word graph is connected \cite[3.3.1(ii)]{bjorner.brenti}.
    We identify $\bk_{g-1}$ with the subgroup of $\bk_g$ avoiding the symbols $\sC_{g-1}$ and $\sB_{g-2}$, and similarly for $\c_{g-1}$ and $\c_g$. We write just $\bk$ and $\c$ for the direct limit of these inclusions.
\end{definition}
While we are primarily interested in $\c_g$, we will prove stronger versions of some results by using $\bk_g$ instead.

\subsection{Discussion of related monodromy problems and 
literature} \label{sec:BNconn}
We now discuss how monodromy in Brill--Noether theory is related to monodromy in Schubert calculus. While this connection is not new, we could not locate a clear explanation in the literature. For basic background on Schubert calculus, see, e.g., \cite{Fulton:YT,Manivel}. The remarks of this subsection are not used elsewhere in the paper. For clarity, we restrict here to working over $\mathbb{C}$ and assume $g \geq 3$. 

\defi{Schubert problems} over $\M_{0,g}$ are defined as follows.
Given a smooth $g$-pointed rational curve $(\pp^1, z_1, \ldots, z_g) \in \mathcal{M}_{0,g}$, one considers the \emph{osculating flag} $F(z_i)$ of each $z_i$ in the rational normal curve $\pp^1 \hookrightarrow \pp^{n}$. Consider the Grassmannian $\operatorname{Gr}(r+1, n+1) = \mathbb{G}(r, n)$, which has dimension $(r+1)(n - r)$. Suppose we are given Schubert conditions $(\lambda^1, \ldots, \lambda^g)$ where each $\lambda^i$ is a partition of length at most $r+1$ with $n - r \geq \lambda^i_1 \geq \cdots \geq \lambda^i_{r+1} \geq 0$ and $|\lambda^1| + \ldots + |\lambda^g| = (r+1)(n- r)$.
The intersections of the \emph{Schubert varieties} $\sigma_{\lambda^i}$ with respect to the flags $F(z_i)$ fit together into a family
\[
\mathcal{S}(\lambda^\bullet) \colonequals \bigcap_{i=1}^g \sigma_{\lambda^i} (F(z_i)) \subset \operatorname{Gr}(r+1,n+1) \times \M_{0,g}.
\]
Although collections of osculating flags at points on the rational normal curve are special collections of flags, the intersection is dimensionally transverse by \cite[Theorem 2.3]{eh2}, and we thus obtain a finite cover $\mathcal{S}(\lambda^\bullet) \to \M_{0,g}$.
The monodromy groups of variations of this finite cover have been much studied, especially from combinatorial perspectives; see, e.g., \cite{vakil,Leykin.Sottile,speyer,purbhoo,sottile.white,liao.rybnikov}. (Note that \cite{vakil,sottile.white} study monodromy problems over the space of all suitably generic flags; when the flags are constrained to be osculating flags of points on the rational normal curve, the monodromy can be smaller.)

From now on suppose that $\rho(g,r,d) = 0$ and $r >0$. A special case of note is when all $\lambda^i = (1,0, \ldots, 0) = \square$
correspond to the Schubert divisor and $n = g - d + 2r$.
In this case, the fiber of Speyer's extension of $\mathcal{S}$ to $\overline{\M}_{0,g}$ \cite[Theorems~1.1 \&~1.5]{speyer} over the degenerate chain
\begin{equation} \label{eq:schubertX} \includegraphics[width=3in]{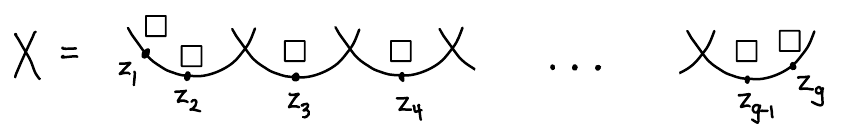}
\end{equation}
is naturally labeled by those standard tableaux whose shape is the $(r+1) \times (g - d + r)$ rectangle.  
For $2\leq i\leq g-2$, smoothing the node of $X$ between $z_i$ and
$z_{i+1}$ gives a component with four special points. Varying these points while keeping the rest of the curve fixed gives a copy of
$\overline{\M}_{0,4}$ through the point $X$. Starting at $X$, we traverse the circle
$\overline{\M}_{0,4}(\mathbb R)$ once. As an illustration, for the $2\times 3$ rectangle and $i=3$, equation
\eqref{eq:loop_cartoon} shows this loop and its preimage in $\mathcal{S}$.
The three dots on the lower circle mark the boundary points of $\overline{\M}_{0,4}$ and the curve drawn to the lower left of it indicates a general point on this circle.
\begin{equation}\label{eq:loop_cartoon}
\includegraphics[width=5.5in]{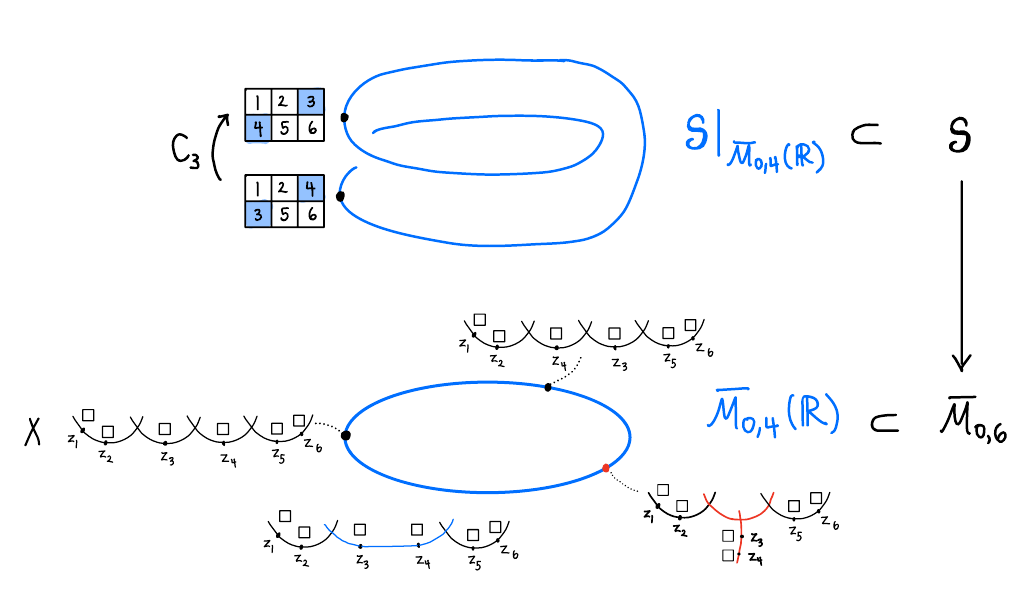}
\end{equation}

Fix all entries of a standard Young tableau except $i$ and $i+1$. If the positions of those two values are
forced, the corresponding cover has degree $1$. Otherwise, it is a double cover branched at two nonreal
conjugate points \cite[Corollary~4.3 and Theorem~4.4]{speyer}. Since the
real circle separates the branch points, the loop exchanges the two
choices, interchanging $i$ and $i+1$ whenever possible. Perturbing the
loop off the boundary gives the same permutation over $\M_{0,g}$.
This operator $\mathsf{C}_i$ is called a \defi{Bender--Knuth toggle}, since it is the analogue for standard tableaux of the toggles introduced for plane partition enumeration in \cite{bender.knuth}. 
The group generated by the $\mathsf{C}_i$ acting on all tableaux was first systematically studied in \cite{kirillov.berenstein}, and is sometimes called the \defi{Bender--Knuth} or \defi{Berenstein--Kirillov group}. However, this group remains poorly understood; the main tool is its realization in \cite{chmutov.glick.pylyavskyy} as a quotient of the \defi{cactus group} introduced by \cite{henriques.kamnitzer} in the context of crystal commutators. This paper studies novel generalizations to $k$-core tableaux of this Bender--Knuth group. For other recent work on the structure of Bender--Knuth groups and their generalizations see, e.g., \cite{lim.yacobi,chiang.hoang.kendall.lynch.nguyen.przybocki.xia,liao.rybnikov}.

The connection between Schubert problems and Brill--Noether theory can be explained via the \emph{flag curves} of Eisenbud and Harris \cite{eisenbud.harris}, which are the singular genus $g$ curves obtained by gluing $g$ elliptic tails at $g$ markings $z_1, \ldots, z_g$ of a rational curve. When the rational curve degenerates to $X$, we obtain the singular genus $g$ curve pictured below.
\begin{equation} \label{eq:flag} \includegraphics[width=2.5in]{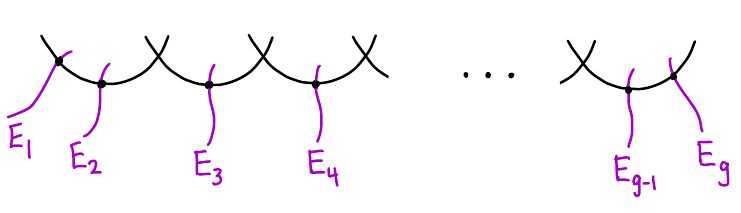}
\end{equation}

The limit linear series of rank $r$ and degree $d$ on flag curves are built out of linear series with special ramification on their components.
Specifically, when the rational component is smooth, the aspect on this component is an $r+1$ dimensional subspace of $H^0(\O_{\pp^1}(d))$ having vanishing sequence at least $0,2,3,\ldots, r+1$ at each of the $z_i$, equivalently satisfying the Schubert condition $\sigma_{(1,\ldots, 1, 0)}(F(z_i))$. 
By \cite[Proposition 2.1]{eisenbud.harris}, each such linear series on the rational component extends uniquely to a limit linear series on the flag curve. Thus the limit linear series of rank $r$ and degree $d$ on such a flag curve may be identified with the solutions of the Schubert problem $\mathcal{S}(\lambda^\bullet) \to \M_{0,g}$ for $\lambda^\bullet = ((1,\ldots,1,0)^g)$ in $\mathrm{Gr}(r+1,d+1)$. 
The Brill--Noether number is zero precisely when the codimension of these Schubert conditions equals the dimension of this Grassmannian, i.e.\ $rg = (r + 1)(d - r)$. 
In a neighborhood of a general such flag curve, the limit linear series of rank $r$ and degree $d$ form an unbranched cover \cite{lieblich.osserman}.
Thus, attaching fixed elliptic tails to a loop in a suitable dense open subset of $\M_{0,g}$ gives a loop of flag curves, which we may perturb to a loop of smooth curves without changing the induced
permutation of the linear series.
Since every $g^r_d$ on a general smooth curve is complete, it follows that the monodromy group of
$\mathcal{S}(\lambda^\bullet) \to \M_{0,g}$ is contained in the
monodromy group of $\W^r_d \to \M_g$.

By the Pieri rule, the degree of $(\sigma_{(1,\ldots,1,0)})^g$ on $\mathrm{Gr}(r+1,d+1)$ is the number of chains of diagrams $\varnothing = \xi^{(0)} \subset \xi^{(1)} \subset \cdots \subset \xi^{(g)} = (d-r)^{r+1}$ where $\xi^{(i)}$ is obtained from $\xi^{(i-1)}$ by adding $r$ boxes, no two in the same row. (Filling the boxes of $\xi^{(i)} \setminus \xi^{(i-1)}$ with value $i$, we obtain a \defi{dual semistandard Young tableau}.) In this procedure, $\xi^{(i)}$ is obtained from $\xi^{(i-1)}$ by adding a box to all but one row. When the omitted row is $j$th from the top, place the symbol $i$ in the $j$th row from the bottom in an $(r+1) \times (g -d + r)$ rectangle; this process yields a bijection with standard Young tableaux of shape $(r+1) \times (g -d + r)$, as observed in \cite[Proposition 2.5]{eisenbud.harris}. 

Geometrically, this bijection can be understood as a generalization of the relation between flex points of a plane curve and cusps of its dual. For $n=g-d+2r$, we identify $\mathrm{Gr}(r+1,n+1)$ with the $(r+1)$-dimensional subspaces of $H^0(\O_{\pp^1}(n))$. A solution of the Schubert divisor problem thereby determines a basepoint-free linear series $V\subset H^0(\O_{\pp^1}(n))$ of rank $r$ on $\pp^1$, giving a degree $n$ map $f \colon \pp^1 \to \pp^r$. Differentiating a parametrization $t\mapsto [(x-t)^n]$ of the rational normal curve shows that the Schubert divisor condition $V\cap F_{n-r}(z_i)\neq 0$ asks for a hyperplane whose pullback under $f$ has multiplicity at least $r+1$ at $z_i$. Now consider the dual map $f^\vee:\pp^1\to(\pp^r)^\vee$ sending a general point $t$ to the osculating hyperplane to $f$ at $t$, that is, the unique hyperplane whose pullback under $f$ has multiplicity at least $r$ at $t$. Writing $f=[f_0:\cdots:f_r]$, the coordinates of $f^\vee$ become the signed maximal minors of the matrix of derivatives $(f_j^{(i)})_{0\leq i<r,\,0\leq j\leq r}$. Up to sign, these are exactly the $r$-fold \defi{Wronskians} obtained by successively omitting each $f_j$. These Wronskians are sections of the line bundle
\[
\O_{\pp^1}(n)^{\otimes r}\otimes \omega_{\pp^1}^{\otimes \binom{r}{2}} \simeq \O_{\pp^1}(r(n-r+1)) = \O_{\pp^1}(d).
\]
Write $V^\vee$ for their span. We claim $V^\vee$ is a point of $\mathrm{Gr}(r+1,d+1)$ satisfying the Schubert condition $\sigma_{(1,\ldots,1,0)}(F(z_i))$ at each $z_i$. Indeed, suppose $V$ has vanishing sequence $a_0<\cdots<a_r$ at a point $z\in\pp^1$. Choosing a basis $f_0,\ldots,f_r$ adapted to this vanishing sequence, the Wronskian obtained by omitting $f_j$ vanishes at $z$ to order
\[
\sum_{\ell\neq j}a_\ell-\binom{r}{2}.
\]
Since these orders are distinct, $\dim V^\vee=r+1$.
Now the $(r+1)$-fold Wronskian of $f_0,\ldots,f_r$ is a nonzero section of $\O_{\pp^1}((r+1)(n-r))=\O_{\pp^1}(g)$ vanishing at each of the $g$ marked points, and so each $z_i$ is a simple zero. Since the order of vanishing of this Wronskian at $z$ is $\sum_{j=0}^r(a_j-j)$, the vanishing sequence of $V$ at each $z_i$ is $0,1,\ldots,r-1,r+1$. Consequently, with a basis adapted for $z_i$, the $r$-fold Wronskian obtained by omitting $f_j$ vanishes to order $r+1-a_j$ at $z_i$, whence we see that the vanishing sequence of $V^\vee$ at each $z_i$ is $0,2,3,\ldots,r+1$, as claimed. 
We have $(f^\vee)^\vee=f$, since $\langle f^\vee,f^{(j)}\rangle=0$ for $0\leq j<r$ by construction, and repeated differentiation then gives $\langle (f^\vee)^{(j)},f\rangle=0$ for $0\leq j<r$. This shows the construction $V \mapsto V^\vee$ is injective. Since the two Schubert problems have the same degree, this construction gives a bijection between their solutions for general choices of the marked points. Moreover, as the construction varies algebraically with the marked points, this bijection respects monodromy. 

This geometric bijection specializes over $X$ to the combinatorial bijection above. Indeed, taking the span of $r$-fold Wronskians gives a morphism even for linear series with base points, so the same calculation applies componentwise in Speyer's construction \cite[\S3]{speyer}.
Let $T$ be the standard Young tableau indexing a solution of the Schubert divisor problem over $X$, and let $U$ be the dual semistandard Young tableau indexing its image under duality. We claim that the combinatorial bijection above takes $U$ to $T$.

Let $\theta^{(i)}$ and $\xi^{(i)}$ be the shapes of the
subtableaux of $T$ and $U$, respectively, consisting of
the entries at most $i$.
For $2\leq i\leq g-2$, the vanishing sequence on the right branch of the node between $z_i$ and $z_{i+1}$ is given by
$a_\ell=\ell + \theta^{(i)}_{r+1-\ell}$ \cite[\S7]{speyer}.
Substituting into the previously-stated formula for 
Wronskian vanishing orders, we get
$
\xi^{(i)}_j=i-\theta^{(i)}_{r+2-j}.
$
Indeed, the same formula holds trivially for the remaining values of $i$. 
Comparing successive values of $i$, we see that the $j$th
row from the top of $U$ omits $i$ precisely when $i$ occupies the $j$th row from the bottom of $T$, as claimed.
In particular, each monodromy element for the Schubert divisor problem in $\mathrm{Gr}(r+1, g-d+2r+1)$ yields a corresponding Brill--Noether monodromy element for $\W^r_d \to \M_g$.

The combinatorics of standard Young tableaux also arise in degeneration to a general chain of elliptic curves, which is another important degeneration in Brill--Noether theory. 
Here, the limit linear series of rank $r$ and degree $d$ are again indexed by standard Young tableaux of shape $(r+1)\times(g - d + r)$. 
That the combinatorics for the flag curve is the same as for the chain of elliptic curves is not a coincidence:
the flag curve \eqref{eq:flag} is in fact a further degeneration of the chain of elliptic curves.
This is seen by
allowing the attachment points in the chain to collide with each other as pictured below
\[\includegraphics[width=2.5in]{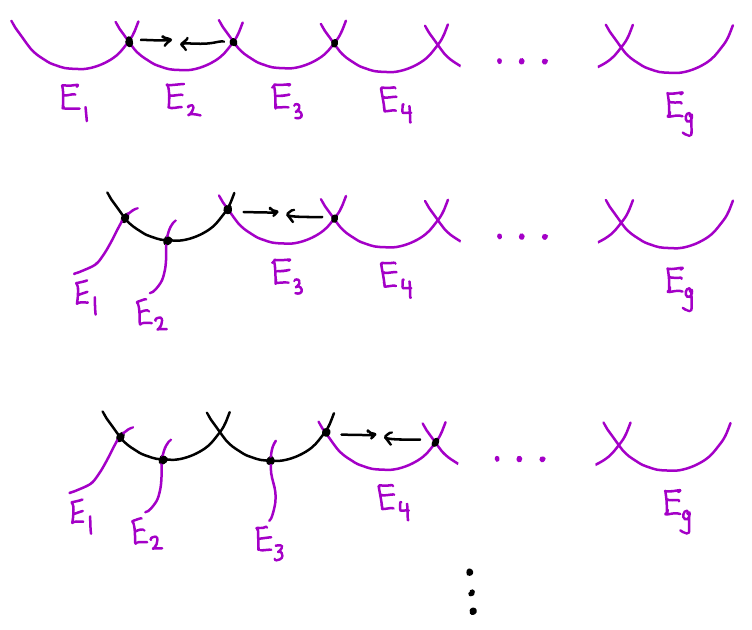}\]

On the other hand, Hurwitz--Brill--Noether theory makes use of a degeneration to a \emph{special} chain of elliptic curves in which the attachment points are forced to differ by non-trivial $k$-torsion. The flag curve is \emph{not} a limit of such special chains, as attachment points cannot collide while their difference remains non-trivial $k$-torsion, since the trivial line bundle lies in a different component of the space of $k$-torsion line bundles.

\section{Binomial partitions} \label{sec:binom}

In this section we prove \cref{thm:main}\eqref{thm:binom} regarding binomial $(k-1)$-bounded partitions, i.e., those of the form $\lambda = ((k-1)^s, y+1, 1^r)$, as in Definition~\ref{def:special}\eqref{it:binom} and pictured below.

\begin{equation} \label{kbd}
    \begin{tikzpicture}[scale=.65]
        \draw node at (-7, -2) {\(\lambda = ((k-1)^s, y+1, 1^r)\)};
        \draw (0, 0) -- (5, 0);
        \draw[decorate, decoration={brace, amplitude=5pt}] (0,0.25) -- (5,0.25);
        \draw node at (2.5, .75) {\(k-1\)};
        
        \draw (0,0) -- (0, -5);
        \draw[decorate, decoration={brace, amplitude=5pt, mirror}] (-0.25,-3) -- (-0.25, -5);
        \draw node at (-.75, -4) {\(r\)};
        
        \draw (0, -5) -- (1, -5);
        \draw[decorate, decoration={brace, amplitude=3pt, mirror}] (0, -5.25) -- (1, -5.25);
        \draw node at (.5, -5.75) {\(1\)};
        
        \draw (1, -5) -- (1, -3);
        
        \draw (1, -3) -- (3, -3);
        \draw[decorate, decoration={brace, amplitude=5pt, mirror}] (1.05, -3.25) -- (3, -3.25);
        \draw node at (2, -3.75) {\(y\)};
        
        \draw (3, -3) -- (3, -2);
        \draw[decorate, decoration={brace, amplitude=3pt, mirror}] (3.25, -3) -- (3.25, -2.05);
        \draw node at (3.75, -2.5) {\(1\)};
        
        \draw (3, -2) -- (5, -2);
        
        \draw (5, -2) -- (5,0);
        \draw[decorate, decoration={brace, amplitude=5pt, mirror}] (5.25, -2) -- (5.25,0);
        \draw node at (5.75, -1) {\(s\)};
        
    \end{tikzpicture}
\end{equation}

Given $\lambda = ((k-1)^s, y+1, 1^r)$, we set
\begin{equation} \label{nddef} g \colonequals |\lambda| = (k-1)s + y + 1 + r  \quad \text{and}\quad n \colonequals g - \left\lceil \frac{g}{k-1} \right\rceil \quad \text{and} \quad d \colonequals (k-2)s + y. 
\end{equation}
Note that $d$ is the number of boxes in the $(k-1)$-bounded partition that are not in the first column.  If \(d=0\) or \(d=n\), then \(\lambda = (1^g)\) or \(\kconj{(1^g)}\), respectively.  In these cases \(N(\lambda) = 1 = {n \choose d}\), and there is nothing to prove. We therefore restrict to \(0 < d < n\).

 The first part of this section is purely combinatorial.
In \cref{graph-binom}, we give a complete description of the reduced word graph associated to $\lambda$. In particular, we find that the number of reduced words is given by the binomial coefficient
$N(\lambda) = \binom{n}{d}$, justifying our terminology. Moreover, we find that the nontrivial generators of $\bk_g$ acting on \(\mathcal{T}^k(\lambda)\) correspond to the adjacent transpositions in $S_n$ acting on the subsets of $[n]$ of size $d$. This completes the proof that $S_n \subset \c(\lambda)$.

The second part of this section explains the geometric reason why the monodromy groups must be small in this case. 
In \cref{binom-geo} we give a geometric argument that, on a general degree $k$ cover $C \to \pp^1$ with a point $p$ of total ramification, the line bundles in \(W^\lambda(C, p)\) are realized as the size $d$ subsets of a certain collection of $n$ points on $C$, whose definition is intrinsic to $C$ and $p$. 
Consequently, $\m(\lambda)$ is contained in $S_n$ acting on the size $d$ subsets of $[n]$.  Hence \(\c(\lambda) = \m(\lambda) = S_n\).
Finally, in \cref{binom-split}, 
we observe that when $\lambda \neq (1^g), \kconj{(1^g)}$ is associated to a splitting type $\vec{e}$, then $g \equiv 1 \pmod{k - 1}$, and a distinguished such collection of $n$ points on $C$ may be defined, even when there is no point of total ramification. This shows that $\m(\vec{e})$ is also contained in $S_n$ acting on the size $d$ subsets of $[n]$, and hence $\m(\vec{e}) = S_n$.

\subsection{\texorpdfstring{Computation of $\c(\lambda)$}{Computation of Comb(lambda)}} 
\label{sec:binom-comb}
We explain how to generate the reduced word graph associated to $\lambda$ from a well-chosen word.
Consider the superstandard tableau $T_\lambda$ for $\lambda$ the $(k-1)$-bounded partition in \eqref{kbd}.
The diagonal index of boxes in the filling increases for $s(k-1) + y + 1$ terms as we move across rows, then jumps to diagonal index $j = -s-1 \mod k$, and then decreases for the rest. Thus, by \cref{rowfill}, the row filling $R_\lambda$ is a $k$-core tableau on $\fc(\lambda)$ corresponding to the 
 associated $0$-Grassmannian affine permutation with reduced word
\begin{equation} \label{magicword} \underbrace{ \cdots s_{k-1}s_0s_1 \cdots s_{j-1} s_j}_{\text{the rest decreasing}} \underbrace{s_i \cdots  s_0 s_{k-1} \cdots s_1s_0 s_{k-1}\cdots s_1s_0}_{s(k-1)+y+1 \text{ increasing}}.
\end{equation}

\begin{example}\label{ex:binom317}
For $k = 4$ and $\lambda = (3, 1^7)$, the word in \eqref{magicword} is 
\begin{equation}\label{eq:top_element}
s_1s_2s_3s_0s_1s_2s_3{\color{green!50!black} s_2s_1}s_0
\end{equation}
which is the
top of the reduced word graph below.
We have colored in green the numbers outside of the first column, i.e., outside of the decreasing sequence 
\(
  s_1s_2s_3s_0s_1s_2s_3s_0.  
\)
We can track the position of the green numbers as we proceed through all possible commutation and braid moves on the reduced word. 
Notice that every move involves exactly one green number.
\begin{itemize}
    \item For a commutation: \(j {\color{green!50!black} i} \longleftrightarrow {\color{green!50!black} i} j\),
    \item For a braid: $i j {\color{green!50!black} i} \longleftrightarrow {\color{green!50!black} j} i j$.
\end{itemize}
When this rule is followed, starting from our initial word in \eqref{magicword}, the green numbers always move to the left. Notice in addition, that a green never appears in positions $1,4,7,10$, which are $1$ mod $k-1$.

\begin{center}
\resizebox{6in}{!}{
\begin{tikzpicture}
\node at (0, 0) {1230123{\color{green!50!black}21}0};
\draw (0,-.25) -- (0,-1.75);
\node at (.5,-1) {$\mathsf{B}_{3}$};
\node at (.5,-3) {$\mathsf{C}_{5}$};
\node at (.5,-5) {$\mathsf{B}_{6}$};
\node at (.5,-7) {$\mathsf{C}_{8}$};
\node at (4.5,-3-2) {$\mathsf{C}_{5}$};
\node at (4.5,-5-2) {$\mathsf{B}_{6}$};
\node at (4.5,-7-2) {$\mathsf{C}_{8}$};
\node at (8.5,-5-2-2) {$\mathsf{B}_{6}$};
\node at (8.5,-7-2-2) {$\mathsf{C}_{8}$};
\node at (12.5,-7-2-2-2) {$\mathsf{C}_{8}$};

\node at (2.5,-3+.2) {$\mathsf{C}_{2}$};
\node at (2.5,-3+.2-2) {$\mathsf{C}_{2}$};
\node at (2.5,-3+.2-4) {$\mathsf{C}_{2}$};
\node at (2.5,-3+.2-6) {$\mathsf{C}_{2}$};

\node at (6.5,-3+.2-8) {$\mathsf{B}_{3}$};
\node at (6.5,-3+.2-4) {$\mathsf{B}_{3}$};
\node at (6.5,-3+.2-6) {$\mathsf{B}_{3}$};

\node at (10.5,-3+.2-10) {$\mathsf{C}_{5}$};
\node at (10.5,-3+.2-8) {$\mathsf{C}_{5}$};

\node at (14.5,-3+.2-12) {$\mathsf{B}_{6}$};

\draw (.25,-2.25) -- (3.75,-3.75);
\draw (.25,-4.25) -- (3.75,-5.75);
\draw (.25,-6.25) -- (3.75,-7.75);
\draw (.25,-8.25) -- (3.75,-9.75);
\draw (4.25,-10.25) -- (7.75,-11.75);
\draw (4.25,-6.25) -- (7.75,-7.75);
\draw (4.25,-8.25) -- (7.75,-9.75);
\draw (8.25,-10.25) -- (11.75,-11.75);
\draw (8.25,-12.25) -- (11.75,-13.75);
\draw (12.25,-14.25) -- (15.75,-15.75);
\node at (0, -2) {12301{\color{green!50!black}3}23{\color{green!50!black}1}0};
\draw (0,-2.25) -- (0,-3.75);
\node at (0, -4) {1230{\color{green!50!black}3}123{\color{green!50!black}1}0};
\node at (4, -4) {12301{\color{green!50!black}3}2{\color{green!50!black}1}30};
\draw (4,-4.25) -- (4,-5.75);
\node at (4,-6)
{1230{\color{green!50!black}3}12{\color{green!50!black}1}30};
\draw (4,-6.25) -- (4,-7.75);
\node at (4,-8)
{12{\color{green!50!black}0}3012{\color{green!50!black}1}30};
\draw (4,-8.25) -- (4,-9.75);
\node at (4,-10)
{1{\color{green!50!black}0}23012{\color{green!50!black}1}30};
\draw (0,-4.25) -- (0,-5.75);
\node at (0, -6) {12{\color{green!50!black}0}30123{\color{green!50!black}1}0};
\draw (0,-6.25) -- (0,-7.75);
\node at (0, -8) {1{\color{green!50!black}0}230123{\color{green!50!black}1}0};

\node at (8,-8)
{1230{\color{green!50!black}3}{\color{green!50!black}2}1230};
\draw (8, -8.25) -- (8, -9.75);
\node at (8,-10)
{12{\color{green!50!black}0}30{\color{green!50!black}2}1230};
\draw (8, -10.25) -- (8, -11.75);
\node at (8,-12)
{1{\color{green!50!black}0}230{\color{green!50!black}2}1230};
\node at (12,-12)
{12{\color{green!50!black}0}3{\color{green!50!black}2}01230};
\draw (12, -12.25) -- (12, -13.75);
\node at (12,-14)
{1{\color{green!50!black}0}23{\color{green!50!black}2}01230};
\node at (16,-16)
{1{\color{green!50!black}0}{\color{green!50!black}3}2301230};
\end{tikzpicture}}
\end{center}
Although we will not use this fact, we observe that, if oriented away from the vertex \eqref{eq:top_element}, this graph is abstractly isomorphic to the $\mathrm{GL}_6$ crystal graph $\mathcal{B}_{(1,1)}$ corresponding to the exterior square of the defining representation of $\mathrm{GL}_6$; moreover, the edge labels in this graph can be corresponded to the edge labels of the crystal. Indeed, this phenomenon always occurs; the edge-labeled reduced word graph for binomial $\lambda$ corresponds to the crystal for an exterior power of the defining representation of a general linear group.
\end{example}

\begin{proposition} \label{graph-binom}
Let $\lambda = ((k-1)^s, y+1,1^r)$ be a binomial $(k-1)$-bounded partition and let $n$ and $d$ be as in \eqref{nddef}. The reduced word graph for $\lambda$ is equivalent to the graph whose vertices are size $d$ subsets of $[n]$ and edges with a given label correspond to adding one to a fixed number (when it yields a valid subset).
\end{proposition}

\begin{example}
    Let \(\lambda = (3, 1^7)\) as in Example~\ref{ex:binom317}, which has \(g=10\), \(n = 6\), and \(d=2\).  Hence \(N(\lambda) = \binom{6}{2}  =15\).  The \(2\)-element subsets of \([6]\) corresponding to each of the reduced words are drawn below.

\begin{center}
\resizebox{6in}{!}{
\begin{tikzpicture}
\node at (0, 0) {12};
\draw (0,-.25) -- (0,-1.75);
\node at (.5,-1) {$\mathsf{B}_{3}$};
\node at (.5,-3) {$\mathsf{C}_{5}$};
\node at (.5,-5) {$\mathsf{B}_{6}$};
\node at (.5,-7) {$\mathsf{C}_{8}$};
\node at (4.5,-3-2) {$\mathsf{C}_{5}$};
\node at (4.5,-5-2) {$\mathsf{B}_{6}$};
\node at (4.5,-7-2) {$\mathsf{C}_{8}$};
\node at (8.5,-5-2-2) {$\mathsf{B}_{6}$};
\node at (8.5,-7-2-2) {$\mathsf{C}_{8}$};
\node at (12.5,-7-2-2-2) {$\mathsf{C}_{8}$};

\node at (2.5,-3+.2) {$\mathsf{C}_{2}$};
\node at (2.5,-3+.2-2) {$\mathsf{C}_{2}$};
\node at (2.5,-3+.2-4) {$\mathsf{C}_{2}$};
\node at (2.5,-3+.2-6) {$\mathsf{C}_{2}$};

\node at (6.5,-3+.2-8) {$\mathsf{B}_{3}$};
\node at (6.5,-3+.2-4) {$\mathsf{B}_{3}$};
\node at (6.5,-3+.2-6) {$\mathsf{B}_{3}$};

\node at (10.5,-3+.2-10) {$\mathsf{C}_{5}$};
\node at (10.5,-3+.2-8) {$\mathsf{C}_{5}$};

\node at (14.5,-3+.2-12) {$\mathsf{B}_{6}$};

\draw (.25,-2.25) -- (3.75,-3.75);
\draw (.25,-4.25) -- (3.75,-5.75);
\draw (.25,-6.25) -- (3.75,-7.75);
\draw (.25,-8.25) -- (3.75,-9.75);
\draw (4.25,-10.25) -- (7.75,-11.75);
\draw (4.25,-6.25) -- (7.75,-7.75);
\draw (4.25,-8.25) -- (7.75,-9.75);
\draw (8.25,-10.25) -- (11.75,-11.75);
\draw (8.25,-12.25) -- (11.75,-13.75);
\draw (12.25,-14.25) -- (15.75,-15.75);
\node at (0, -2) {13};
\draw (0,-2.25) -- (0,-3.75);
\node at (0, -4) {14};
\node at (4, -4) {23};
\draw (4,-4.25) -- (4,-5.75);
\node at (4,-6)
{24};
\draw (4,-6.25) -- (4,-7.75);
\node at (4,-8)
{25};
\draw (4,-8.25) -- (4,-9.75);
\node at (4,-10)
{26};
\draw (0,-4.25) -- (0,-5.75);
\node at (0, -6) {15};
\draw (0,-6.25) -- (0,-7.75);
\node at (0, -8) {16};

\node at (8,-8)
{34};
\draw (8, -8.25) -- (8, -9.75);
\node at (8,-10)
{35};
\draw (8, -10.25) -- (8, -11.75);
\node at (8,-12)
{36};
\node at (12,-12)
{45};
\draw (12, -12.25) -- (12, -13.75);
\node at (12,-14)
{46};
\node at (16,-16)
{56};
\end{tikzpicture}}
\end{center}
Notice that \(\sC_2\) increases \(1 \to 2\), \(\sB_3\) increases \(2 \to 3\), \(\sC_5\) increases \(3 \to 4\), and so on.
\end{example}

\begin{proof}
We construct a bijection between reduced words and size $d$ subsets of $[n]$, and show that the braid and commutation moves act by increasing numbers by one, when it is allowed.
Given a reduced word, we color
in green the numbers that fall outside of the consecutive decreasing sequence $0, k-1, k-2, \ldots, 1, 0, k-1, \ldots$ when read from the right.
Equivalently, these are the contents of 
numbers not in the first column of the associated $k$-core tableau.
There are always $d$ green positions.
We also underline the positions which are $1$ mod $k-1$.
Since the length of any reduced word is $g$, there are $\lceil \frac{g}{k-1} \rceil$ underlined positions, leaving $n = g - \lceil \frac{g}{k-1} \rceil$ positions that are not underlined.

For example, when $k=5$ and $\lambda = (4, 3, 1^6)$
the word in \eqref{magicword} is
\begin{equation} \label{start} \underline{3}401\underline{2}3{\color{green!50!black}10}\underline{4}{\color{green!50!black}321}\underline{0}.
\end{equation}
Another reduced word is
\begin{equation} \label{other} \underline{3}4{\color{green!50!black}21}\underline{0}12{\color{green!50!black}4}\underline{3}{\color{green!50!black}21}4\underline{0}. 
\end{equation}
Notice that the words in \eqref{start} and \eqref{other} satisfy the following three properties:
\begin{enumerate}
    \item All underlined numbers are black.
    \item The sequence of black numbers read from the right is consecutive decreasing.
    \item The sequence of underlined numbers and green numbers read from the right is consecutive increasing.
\end{enumerate}
Any reduced word satisfying properties (2) and (3) is determined by the positions of its green numbers.  Hence, once we show that all reduced words for a binomial partition satisfy (1)--(3), the bijection from the first sentence is given by the positions of the green numbers.

\noindent
 \textit{Claim 1:} If a reduced word satisfies (1) -- (3), then the only possible non-trivial commutation and braid moves acting on it are
\begin{itemize}
    \item $\mathsf{C}_{a}$ for $a, a+1 \neq 1$ mod $k-1$. Moreover, this swaps one green and one black number, neither of which is underlined:
    \[{\color{green!50!black}i}j \longleftrightarrow j{\color{green!50!black}i} \qquad \text{when $j \neq i\pm 1$}.\]
    \item $\mathsf{B}_{a-1}$ for $a = 1$ mod $k-1$: This braids three numbers where the middle number is underlined
    and exactly one of the outer numbers is green. If the underlined number is $1$ more than outer numbers mod $k$, then the green number is on the right
    \[     {\color{green!50!black}i+1} \ \underline{i} \ i+1 \longleftrightarrow 
    i \  \underline{i+1} \ {\color{green!50!black} i}.\]
\end{itemize}
\noindent
\textit{Proof:}
Because the black numbers are consecutive decreasing when read from the right, every move must involve a green number. 
Similarly, since the underlined and green numbers form a consecutive increasing sequence,
every move must involve a non-underlined black number.
Thus, the only possible commutations are those described.

Finally, we must show that any braid move involves an underlined number. 
We claim that the conditions (2) and (3) imply that any length $k$ string starting and ending with an underlined number consists of $k$ distinct values. Indeed, reading off the black numbers between the two underlined numbers gives a consecutive increasing sequence between the two underlined numbers; reading off the green numbers between the two underlined numbers gives a consecutive decreasing sequence between the two numbers. These two sequences are disjoint and together cover the $k - 2$ other residues mod $k$. From this claim,
we see that any braid move must involve three adjacent positions not contained in such a length $k$ string. The only possibility for three such adjacent positions is when the middle position is underlined.

\medskip
\noindent
\textit{Claim 2:} If a reduced word satisfies (1) -- (3), then any word adjacent to it in the reduced word graph also satisfies (1) -- (3).

\medskip
\noindent
\textit{Proof:} By Claim 1, we know all possible edges out of the given reduced word. These moves are easily seen to preserve properties (1) -- (3).

\medskip
\noindent
\textit{Conclusion:}
First we show that \eqref{magicword} satisfies (1) -- (3).  The word \eqref{magicword} corresponds to the superstandard tableau \(T_\lambda\) on \(\lambda\). We color/underline all of the positions in the \((k-1)\)-bounded partition as in the word:
\begin{center}
    \begin{tikzpicture}[scale=.75]
        \draw (0, 0) -- (5, 0);
        \draw[decorate, decoration={brace, amplitude=5pt}] (0,0.25) -- (5,0.25);
        \draw node at (2.5, .75) {\(k-1\)};
        \draw[decorate, decoration={brace, amplitude=5pt, mirror}] (-0.25, 0) -- (-0.25, -2);
        \draw node at (-.75, -1) {\(s\)};
        \draw (0,0) -- (0, -7);
        \draw (0, -7) -- (1, -7);
        \draw (1, -7) -- (1, -3);
        \draw (1, -3) -- (3, -3);
        \draw (3, -3) -- (3, -2);
        \draw (3, -2) -- (5, -2);
        \draw (5, -2) -- (5,0);

        \fill[color = green!50!black, opacity=.4] (1,0) -- (5, 0) -- (5, -2) -- (3, -2) -- (3, -3) -- (1, -3);
        \fill[color = black, opacity=.2] (0,0) -- (1, 0) -- (1, -7) -- (0,-7);

        \draw[ultra thick] (.15, -.85) -- (.85, -.85);
        \draw[ultra thick] (.15, -1.85) -- (.85, -1.85);
        \draw[ultra thick] (.15, -2.85) -- (.85, -2.85);
        \draw[ultra thick] (.15, -5.85) -- (.85, -5.85);

        \draw [densely dotted] (0, -1) -- (1, -1) -- (1, -2) -- (0, -2) -- (0, -1);
        \draw [densely dotted] (0, -2) -- (1, -2) -- (1, -3) -- (0, -3) -- (0, -2);
        \draw [densely dotted] (5, 0) -- (6, 0) -- (6, -1) -- (5, -1) -- (5, 0);
        \draw [densely dotted] (5, -1) -- (6, -1) -- (6, -2) -- (5, -2) -- (5, -1);
        \draw [densely dotted] (0, -5) -- (1, -5) -- (1, -6) -- (0, -6) -- (0, -5);
        \draw [densely dotted] (3, -2) -- (4, -2) -- (4, -3) -- (3, -3) -- (3, -2);

        \draw node at (.5, -5.5) {\(j\)};
        \draw[<->] (.5, -1.5) -- (5.5, -.5);
        \draw node at (2.75, -.75) {\(k\)};
        \draw[<->] (.5, -2.5) -- (5.5, -1.5);
        \draw node at (2.75, -1.75) {\(k\)};
        \draw[<->] (.75, -5.5) -- (3.5, -2.5);
        \draw node at (2, -4.5) {\(k\)};
    \end{tikzpicture}
\end{center}
Because the first \(s\) rows have length \(k-1\), the underlined positions all fall in the first column, which shows that \eqref{magicword} satisfies (1).  It satisfies (2) by construction, since the boxes in the first column have consecutive decreasing content when read from top to bottom.  Finally, in the diagram, 
the arrows indicate boxes with the same contents mod $k$.  Since the content of a symbol in \(T_\lambda\) is the same as in the \(k\)-core tableau \(R_\lambda\), we see that the first \((k-1)s + y + 1\) positions reading from the right (which are all either green or underlined) are increasing.  The next underlined position in the first column is also lattice distance \(k\) from the box to the right of the last box in row \(s+1\), and so also adds to the consecutive increasing sequence. Given an underlined position \(j\) in the first column at or after this point, the next underlined position \(j + k-1\) satisfies \(T_\lambda[j+ k-1] = T_\lambda[j] - (k-1) \equiv T_\lambda[j] + 1\), and so again adds to the increasing sequence.  This shows that \eqref{magicword} satisfies (3).

Since the reduced word graph is connected by \cite{tits}, Claim 2 implies that all reduced words for this affine permutation satisfy (1) -- (3). 
In particular, the
underlined position is never colored green. 
Thus, the green positions determine a size $d$ subset of the $n$ positions that are not underlined. For example, the word in \eqref{start} corresponds to the subset $\{1,2,3,4,5\}$ inside $\{1, \ldots, 9\}$, while the word in \eqref{other} corresponds to the subset $\{2,3,4,7,8\}$.
Moreover, Claim 1 describes all edges in the reduced word graph. 
Each of the allowed moves changes the position of the green numbers
by adding one to the number corresponding to the green position involved in the move (when this gives a valid subset).
\end{proof}

\begin{corollary} \label{binom-comb}
Let $n$ and $d$ be as in \eqref{nddef}, and assume \(0 < d < n\).
For $\lambda = ((k-1)^s, y+1, 1^r)$ a binomial $(k-1)$-bounded partition, we have
\begin{enumerate}
    \item $S_n \subset \c(\lambda)$,
    \item $N(\lambda) = \binom{n}{d}$. \label{binom-N}
\end{enumerate}
\end{corollary}
\begin{proof}
The edges in the reduced word graph correspond exactly to the adjacent transpositions in $S_n$ acting on size $d$ subsets. 
\end{proof}

\begin{remark}\label{rem:firstrowcol}
    The labeling of the positions in the reduced word as green, black, or underlined has the following reinterpretation.
    A symbol is black if and only if it appears in the first column of the corresponding \(k\)-core tableau.
    The symbols appearing in the first row of the \(k\)-core tableau are precisely the consecutive increasing sequence, i.e., the green and underlined symbols.  Since every symbol is one of these two types, every symbol appears in either the first row or the first column, and \(i\) appears in both the first row and first column if and only if \(i \equiv 1 \mod k-1\).
\end{remark}

\begin{remark}
In the next subsection, we will give a geometric explanation showing that $\m(\lambda)$, and hence $\c(\lambda)$ is contained in $S_n$, and so equality holds in \cref{binom-comb}(1). This can also be checked directly by observing in Claim 1 that in fact the only commutations that act non-trivially are the $\mathsf{C}_{a,n}$ with $a, a+1 \neq 1$ mod $k-1$ and $n \equiv \pm(a + \lfloor \frac{a-1}{k-1} \rfloor)$ mod $k$. This constraint on $n$ follows from the fact that every symbol in the $k$-core tableau appears in either the first row or the first column, and symbols that are $1$ mod $k-1$ land in both the first row and the first column. Thus, the distance between $a$ and $a+1$ is always either \(1\) or $a + \lfloor \frac{a-1}{k-1} \rfloor$ mod $k$.
\end{remark}

\subsection{\texorpdfstring{Geometric restrictions on $\m(\lambda)$}{Geometric restrictions on Mon(lambda)}} 
\label{binom-geo}
Let $C \to \pp^1$ be a general degree $k$ cover, totally ramified at a point $p \in C$.
After twisting by $p$, we may work in the distinguished degree given in Section~\ref{sec:special_line_bundles}
\[\deg(L) = g - \ell(\lambda) = g - (r + s + 1) = d,\]
where $d$ was defined in \eqref{nddef}.
With $n$ as in \eqref{nddef}, we also define the quantity
\[m \colonequals 2g - 2 - n = g + \left\lceil \frac{g}{k-1} \right\rceil - 2.\]
\begin{lem}\label{lem:boundary_mp2}
If $\lambda$ is binomial, then the number of boundary segments of $\fc(\lambda)$ (starting at the bottom most horizontal segment and ending at the right most vertical segment) is equal to $m + 2$.
\end{lem}
\begin{proof}
We consider building up \(\fc(\lambda)\) using the \(\tilde{S}_k\)-action as in Example~\ref{ex:hyp_tableau} and keep track of how the number of boundary segments changes.
When a box is added outside of the first row or first column of the core, the boundary segments change from vertical/horizontal to horizontal/vertical and the total number of boundary segments remains unchanged. However, when a box is added in the first row, it increases the number of horizontal boundary segments in the core by $1$, and when a box is added in the first 
column it increases the number of vertical boundary segments by $1$.
As in Remark \ref{rem:firstrowcol}, when we build up this binomial core, each symbol lands in the first row or in the first column, with the symbols that are $1$ mod $k-1$ landing in both the first row and the first column. This implies the claim.
\end{proof}

\begin{lem} \label{lem:binom_boundary}
Suppose $\lambda$ is binomial and $L \in W^\lambda(C) \subset \Pic^d(C)$ with $h^0(L) = 1$. Then $h^1(L(mp)) = 1$.
\end{lem}
\begin{proof}
Recall that the points
\(\{(h^0(L(ap)), -h^1(L(ap))) : a \in \zz\}\)
are the lattice points on the boundary of $\Gamma(L,p) =\fc(\lambda)$ (see Section \ref{sec:special_line_bundles}).
We are given $L$ with $h^0(L) = 1$. The point $(h^0(L), -h^1(L))$ is the right end of the first boundary segment of $\fc(\lambda)$ (the red dot in the picture below). Since there are $m+2$ boundary segments, $(h^0(L(mp)), -h^1(L(mp)))$ corresponds to the 
bottom of the last boundary segment (the blue dot in the picture below), which is when $h^1(L(mp)) = 1$.
\end{proof}

\begin{example}
The $4$-core of $\lambda = (3, 1^7)$ has $m + 2 = 14$ boundary segments.
\begin{center}
\begin{tikzpicture}[scale=.45]
\draw (0, 0) -- (0,-8) -- (1,-8) -- (1,-5) -- (2,-5) -- (2,-2) -- (3,-2) -- (3,-1) -- (6,-1) -- (6,0) -- (0,0);
\node[color=blue] at (6,-1) {$\bullet$};
\node[color=red] at (1,-8) {$\bullet$};
\end{tikzpicture}
\end{center}
There are $m = 12$ segments between the red and blue dots. Here, $g = 10$ and $n = 6$.
\end{example}
Next we use these cohomological conditions to help us describe $W^\lambda(C)$.

\begin{lem} \label{lem:sum_D}
Let $f: C \to \pp^1$ be a general degree $k$ genus $g$ cover which is totally ramified at $p$ and let \(\lambda\) be a binomial partition with \(|\lambda| = g\). Then $K-mp$ is represented by a unique effective divisor $A$ whose support is $n$ distinct points. Moreover, $W^\lambda(C)$ consists of the line bundles $\O(D)$ where $D$ is a subset of $d$ points in $A$.
\end{lem}
\begin{proof}
Let $\tau = (1^g)$. Then $d = g - \ell(\tau) = 0$. Hence, any $L \in W^\tau(C)$ has $h^0(L) = 1$ and $\deg(L) = 0$, so $L = \O_C$.
Hence, by \cref{lem:binom_boundary}, we have
$h^1(\O(mp)) = 1$. By Serre duality, $h^0(K_C-mp) = 1$. Let $A$ be the effective divisor representing $K_C - mp$.

Now let $\mu = (2, 1^{g-2})$. Then $d = g - \ell(\mu) = 1$. Hence, any $L \in W^\mu(C)$ has the form $L = \O(q)$ for some point $q$. Moreover, by \cref{lem:binom_boundary} and Serre duality, the point $q$ must satisfy $h^0(K - mp - q) = 1$. That is, $q \in A$. Meanwhile, 
Corollary~\ref{binom-comb}\eqref{binom-N} shows that $N(\mu) = n$. 
By \cite[Theorem 1.2]{larson.larson.vogt} and \cite[Theorem 1.1(2)]{aggarwal}, since $C$ is general, $W^\mu(C)$ consists of $n$ distinct points.
Hence, $A$ must consist of $n$ distinct points.

Now suppose $\lambda$ is any binomial partition. By \cref{lem:binom_boundary}, if $L \in W^\lambda(C)$ then
$L = \O(D)$ where $K - mp - D = A - D$ is also effective. That is, 
$W^\lambda(C)$ is contained in the set of effective subdivisors of $A$ of degree $d$.
Having shown that $A$ consists of $n$ distinct points, the degree $d$ effective subdivisors are exactly the subsets of $A$ of size $d$. Since $\# W^\lambda(C) = N(\lambda) = \binom{n}{d}$ by Corollary \ref{binom-comb}\eqref{binom-N}, we conclude that $W^\lambda(C)$ is exactly the line bundles $\O(D)$ for $D$ a subset of $A$ of size $d$.
\end{proof}

\begin{corollary} \label{cor:binommm}
Let $\lambda$ be binomial and let $n$ and $d$ be as in \eqref{nddef} and assume \(0 < d < n\).
The monodromy group of $\W^{\lambda} \to \H_{k,g, 1}$ is $S_n \subset S_{\binom{n}{d}}$ acting on the subsets of \([n]\) of size $d$.
\end{corollary}
\begin{proof}
Let $U \subset \H_{k,g,1}$ be the open subset of $(C, p)$ where $A = K - mp$ is reduced of degree $n$. Over $U$, there is a degree $n$ cover $\mathcal{A} = \W^{(2,1^{g-2})}|_U \to U$ whose fiber over $[f\colon C \to \pp^1]$ is the distinguished degree $n$ divisor $A$. By Corollary \ref{binom-comb} and \cite[Theorem 1.2]{larson.vogt}, the monodromy group of $\mathcal{A} \to U$ contains $S_n$ and so equals $S_n$. Let 
\[\mathcal{A}^{n,\circ} \subset \mathcal{A} \times_U \cdots \times_U \mathcal{A}\]
denote the locus in the $n$-fold fiber product where the $n$ points of $A$ are distinct, so the fibers of $\mathcal{A}^{n,\circ} \to U$ correspond to orderings of the support of $A$.
The fact that $\mathcal{A}$ has monodromy group $S_n$ implies that $\mathcal{A}^{n,\circ}$ is irreducible.

By Lemma \ref{lem:sum_D}, we have that $\W^{\lambda}|_U \to U$ is precisely the cover of size $d$ unordered subsets of fibers of $\mathcal{A} \to U$. 
As such, there is a natural map $\mathcal{A}^{n,\circ} \to \W^\lambda|_U$ given by sending an ordered tuple representing the $n$ points of $A$ to the first $d$ entries, viewed as an unordered set. In fact, this map is the quotient of $\mathcal{A}^{n,\circ}$ by the Young subgroup $S_d \times S_{n-d} \subset S_n$ of permutations preserving the subset $\{1, \ldots, d\} \subset \{1, \ldots, n\}$.
Thus, we have a diagram
\begin{center}
\begin{tikzcd}
\mathcal{A}^{n,\circ} \arrow{dr}{/S_d \times S_{n-d}} \arrow{dd}[swap]{/S_n} \\
& \W^\lambda|_U \arrow{dl} \\
U.
\end{tikzcd}
\end{center}
Here the function field of $\mathcal{A}^{n,\circ}$ is Galois over the function field of $U$
with Galois group $S_n$ and the function field of $\W^\lambda|_U$ is the fixed field of the subgroup $S_d \times S_{n-d}$. It follows that the monodromy group of $\W^\lambda|_U \to U$ is $S_n/NC(S_d \times S_{n-d})$ where
\[NC(S_d \times S_{n-d}) = \bigcap_{\sigma \in S_n} \sigma(S_d \times S_{n-d}) \sigma^{-1}\]
is the \defi{normal core} of the subgroup 
$S_d \times S_{n-d}$. The conjugates of $S_d \times S_{n-d}$ are the subgroups of $S_n$ preserving another subset of $d$ elements. In particular, the intersection of all conjugates above preserves every subset of size $d$, and so is the trivial subgroup. Hence, we conclude that the monodromy group of $\W^{\lambda}|_U \to U$ is $S_n$.
\end{proof}

\subsection{\texorpdfstring{Geometric restrictions on $\m(\vec{e})$}{Geometric restrictions on Mon(e)}} \label{binom-split}
If $\lambda$ is associated with a splitting type $\vec{e}$, then in general, one only has a containment $\m(\lambda) \subseteq \m(\vec{e})$.
We have shown above that when $\lambda$ is binomial, then $W^\lambda(C)$ corresponds to a subset of $d$ points in a distinguished degree $n$ divisor representing $K - mp$. A priori, this divisor requires a point $p$ of total ramification to define, and thus more work is required to show that $\m(\vec{e})$ is contained in $S_n \hookrightarrow S_{\binom{n}{d}}$.

\begin{lem} \label{lem:whensplit}
The partition $\lambda = ((k-1)^s, y+1, 1^r)$ corresponds to a splitting type if and only if $k-1$ divides $y+r$ or \(\lambda = (1^g)\) or \(\kconj{(1^g)}\).
\end{lem}
\begin{proof}
We must determine when $\fc(\lambda)$ has a unique removable box.
If \(\lambda = (1^g)\) or \(\kconj{(1^g)}\), then \(\fc(\lambda)\) has a unique removable box.  We assume for the remainder that we are outside of this case.

First assume that \(y>0\) (and so \(r > 0\) by our assumption). When forming the core \(\fc(\lambda)\) from \(\lambda\) as in Section~
\ref{sec:partitions}, the boxes in the first column push out in groups of height $k-1$ until we have some remainder equal to $r' \colonequals r \mod k-1$.  We claim that the only way the next corner will be in the same residue is if $r' + y + 1 = k$. First, if $r' + y + 1 = k$, then the row of length $y + 1$ slides over $1$ more. Additionally, the boxes at ends of the rows of length $k-1$ all have the same content as the box at the end of the row of length $y + 1$.
If $r' + y + 1 < k$, then the row of length $y + 1$ does not slide over and so the content of this box is different from the bottom box. If $r' + y + 1 > k$, then the row of length $y+1$ slides over and the content of the box at its end is greater than $k$ more than the bottom most box.

If \(y=0\) (and so \(s > 0\) by our assumption), then the boxes in the first column push out in groups of height \(k-1\) until we have a remainder of height \(r' \colonequals (r+1) \mod k-1\); let \(\fc(\bb)\) be the box at the bottom of this last group.  The boxes at the ends of the rows of length \(k-1\) will have the same content as \(\fc(\bb)\) if and only if \(r' = 1\), i.e., \(r \equiv 0 \pmod{k-1}\).
\end{proof}

Next, notice that if $k-1$ divides $y+r$, then $g = (k-1)s + y + r + 1 \equiv 1 \pmod {k-1}$. Consequently, one finds that our quantity $m = g + \lceil \frac{g}{k-1} \rceil - 2$ is a multiple of $k$.
In fact, $\frac{m}{k} = \frac{g-1}{k-1}$.
Thus, if $p$ is a point of total ramification, then $K - mp = K - \frac{m}{k} H$ where $H = f^*\O_{\pp^1}(1)$. On the other hand, even if $f$ has no point of total ramification, we can still consider the divisor $K - \frac{m}{k} H$, 
which we claim has a unique effective representative $A$ for general $f \colon C \to \pp^1$. It suffices to show that $h^1(\frac{m}{k}H) = 1$. The boundary of $\fc((1^g))$ consists of $m + 2$ segments by Lemma~\ref{lem:boundary_mp2}. Each twist by $H$ moves us to a point $k$ segments further on the boundary. Thus, as in Lemma~\ref{lem:binom_boundary}, $(h^0(\frac{m}{k} H), -h^1(\frac{m}{k}H))$ must be the bottom vertex of the last vertical boundary segment, which is to say $h^1(\frac{m}{k}H) = 1$.
Similarly to the previous section, $W^{\vec{e}}(C)$ can then be described as effective subdivisors of $A$ of degree $d$.

In the case that $g \equiv 1 \pmod{k-1}$, \cref{lem:whensplit} shows that $(2,1^{g-2})$ corresponds to a splitting type, say $\vec{a}$. Then, $\W^{\vec{a}} \to \H_{k,g}$ is a degree $n$ cover whose fiber over a general point is the divisor $A$ representing $K - \frac{m}{k} H$. 
Let $U \subset \H_{k,g}$ be the open locus on which $K - \frac{m}{k}H$ has a unique effective representative $A$ and $A$ consists of $n$ distinct points.
Then $\mathcal{A}' = \W^{\vec{a}}|_U \to U$ is a degree $n$ cover whose monodromy group contains $S_n$ by \cref{binom-comb} and \cite[Theorem 1.2]{larson.vogt}.
Moreover, for each binomial splitting type $\vec{e}$, we have that $\W^{\vec{e}}|_U \to U$ is the cover corresponding to size $d$ subsets of the fibers of $\mathcal{A}'$. Arguing exactly as in \cref{cor:binommm}, using $\mathcal{A}'$ in place of $\mathcal{A}$, we conclude that the monodromy group of $\W^{\vec{e}}$ is $S_n \hookrightarrow S_{\binom{n}{d}}$. This completes the proof of \cref{thm:main}\eqref{thm:binom}.

\begin{remark} \label{rem:scroll}
The effective divisor $A$ of class $K - \frac{m}{k}H$ has a nice geometric description.
Associated to a degree $k$ cover $f \colon C \to \pp^1$, there is a natural rank $k-1$ vector bundle on $\pp^1$, defined as $E \colonequals (f_*\O_C/\O_{\pp^1})^\vee = f_*\omega_f/\O_{\pp^1}$,
where $\omega_f = \omega_C \otimes f^*\omega_{\pp^1}^\vee$ is the relative canonical bundle. The bundle $E$ is sometimes
called the \defi{Tschirnhausen bundle}. The degree of the Tschirnhausen bundle is
\[\deg E = g + k - 1 = (k-1)\left(\frac{g - 1}{k-1} + 1\right) + 1 = (k-1)\left(\frac{m}{k} + 1\right) + 1.\]
The Tschirnhausen bundle of a general cover is balanced \cite{ballico} and hence splits as
\[E = \O(\tfrac{m}{k}+1) \oplus \cdots \oplus \O(\tfrac{m}{k}+1) \oplus \O(\tfrac{m}{k} + 2).\]
Consequently, $E$ has a distinguished subline bundle $\O(\frac{m}{k}+2) \hookrightarrow E$ corresponding to its largest summand. Dually, this determines a distinguished codimension $1$ subscroll $S \subset \pp E^\vee$. In the special case $k = 3$, the degree of $E$ is odd and $S$ is the directrix of the Hirzebruch surface $\pp E^\vee$.

The relative canonical embedding of the degree $k$ map $f \colon C \to \pp^1$ defines an inclusion $C \hookrightarrow \pp E^\vee$ such that $\O_{\pp E^\vee}(1)|_C = \omega_f = K_C \otimes f^*\O_{\pp^1}(2)$ is the relative canonical bundle; see \cite[Section 1.2]{deopurkar.patel} for more details. Geometrically, the fibers of the scroll $\pp E^\vee$ are the spans of fibers of $f$ under the canonical embedding of \(C\). Let $\epsilon\colon \pp E^\vee \to \pp^1$ be the structure map.
By construction, $S$ is cut out inside $\pp E^\vee$ by a section of $\epsilon^*\O_{\pp^1}(-\frac{m}{k} - 2) \otimes \O_{\pp E^\vee}(1)$. Thus the restriction of $S$ to $C$ is cut out by a section of the line bundle $K_C \otimes f^*\O_{\pp^1}(-\frac{m}{k})$. Hence, $A$ is the intersection of $C$ with this distinguished subscroll.
\end{remark}

\section{Hypercube partitions} \label{sec:hyper}

In this section we prove \cref{thm:main}\eqref{thm:hyper} concerning hypercube partitions, that is those of the form $\lambda = (2^a, 1^b)$ with $b \leq 2$, when $k = 4$. Given such $\lambda$, we set 
\[g \colonequals |\lambda| = 2a + b \qquad \text{and} \qquad n \colonequals \left\lceil \frac{g}{2} \right\rceil = a + \left\lceil \frac{b}{2} \right\rceil.\]

As in the previous section, this argument has a purely combinatorial part and geometric part. 
The combinatorial input, proved in \cref{hc-comb}, is that $N(\lambda) = 2^{n-1}$ and the reduced word graph is a hypercube where parallel edges are labeled by commutations \(\sC_i\). These elements all commute, so the combinatorial monodromy is $(\zz/2\zz)^{n-1}$.

The geometric argument is considerably more complicated than in the previous section, in part because the combinatorial monodromy is \textit{strictly smaller} than the geometric monodromy for all \(n \geq 3\).  The geometric constraint in this case comes from the relative canonical embedding of a tetragonal curve in the projectivization of the dual of the Tschirnhausen bundle as a complete intersection of a pencil of relative quadrics.  In Section~\ref{sec:pointed_pairs}, we  describe the special geometry of these quadrics when the tetragonal curve has a point of total ramification.  The fact that the monodromy groups that we obtain are \(W(D_n)\) and \(S_{n-1}^{\pm}\) is related to the fact that the monodromy of the cover of the moduli of conic bundles with \(n\) singular fibers given by a choice of line in a bad fiber is \(W(D_n)\), see Hassett--Hernandez \cite{hassett.hernandez}.

The geometric argument is different depending on whether \(g\) is even or odd.
In \cref{hc-geo}, we treat the even genus case (where \(\lambda\) corresponds to a splitting type) and
give a geometric description of the $2^{n-1}$ special line bundles as corresponding to maps from $C$ to Hirzebruch surfaces.
In \cref{hc-special}, we treat the odd genus case, and realize the special line bundles via maps of $C$ to Hirzebruch surfaces having special behavior at the point $p$ of total ramification.

\subsection{\texorpdfstring{Computation of $\c(\lambda)$}{Computation of Comb(lambda)}} 
\label{hc-comb}
We explain how to generate the reduced word graph from a well-chosen word, which comes from the superstandard tableau \(T_\lambda\) on the $(k-1)$-bounded partition \(\lambda\). 
If $\lambda = (2^a, 1^b)$, then the corresponding reduced word constructed in Lemma \ref{rowfill} has the form
\begin{equation} \label{22mw}
\underbrace{s_{i-b}\cdots s_{i-2} s_{i-1}}_{b}\underbrace{s_{i+1}s_i \cdots s_1s_0s_2s_1 s_3s_2s_0s_3s_1s_0}_{2a} 
\end{equation}
where $i = 1-a$ mod $4$.

\begin{example} \label{ex:hyper}
For $\lambda = (2^4)$, which corresponds to the splitting type $\vec{e} = (-3,-3,0,0)$, the word \eqref{22mw}
was computed in Example \ref{ex:hyp_word}
to be $s_2(s_1s_3)(s_2s_0)(s_3s_1)s_0$. Here, $g = 8$ and $N(\vec{e}) = 8$.  Notice that the only non-trivial braid or commutation moves on this word are the commutations $\mathsf{C}_{2}, \mathsf{C}_{4},$ and $\mathsf{C}_{6}$, which flip the order in the parenthesized pairs. 
Hence \(\c((2^4)) = (\zz/2\zz)^3\).
In fact, the reduced word graph for this affine permutation is a cube and all edges are labeled by one of these three commutations.
Parallel edges correspond to the same commutation.
\begin{center}
    
\begin{tikzpicture}[scale=1]
  \coordinate (A) at (0,0);
  \coordinate (B) at (4,0);
  \coordinate (C) at (4,4);
  \coordinate (D) at (0,4);
  \coordinate (E) at (1.6,1.6);
  \coordinate (F) at (4+1.6,1.6);
  \coordinate (G) at (4+1.6,4+1.6);
  \coordinate (H) at (1.6,4+1.6);

  \draw (0.2,.2) --(1.6-.05,1.6-.2);
  \node at (1.4,.7) {$\mathsf{C}_{4}$};
    \node at (1.4+4,.7) {$\mathsf{C}_{4}$};
\node at (.5, 5) {$\mathsf{C}_{4}$};
\node at (4.5, 5) {$\mathsf{C}_{4}$};
  \draw (0.2+4,.2) --(4+1.6-.05,1.6-.2);
  \draw (0.2,4+.2) --(1.6-.05,4+1.6-.2);
  \draw (0.2+4,4+.2) --(4+1.6-.05,4+1.6-.2);

\node at (A) {21320310};
\node at (B) {21320130};
\node at (E) {21302310};
\node at (F) {21302130};
\node at (D) {23120310};
\node at (C) {23120130};
\node at (H) {23102310};
\node at (G) {23102130};

\draw (.9, 0) -- (3.1,0);
\node at (2-.2, -.3) {$\mathsf{C}_{2}$};
\draw (.9+1.6, 0+1.6) -- (3.1+1.6,0+1.6);
\node at (2+1.6-.2, -.3+1.6) {$\mathsf{C}_{2}$};

\draw (.9, 4) -- (3.1,4);
\node at (2, 4.3) {$\mathsf{C}_{2}$};
\draw (.9+1.6, 4+1.6) -- (3.1+1.6,4+1.6);
\node at (2+1.6, 4.3+1.6) {$\mathsf{C}_{2}$};

\draw (0,.2) -- (0,3.8);
\node at (-.4,2) {$\mathsf{C}_{6}$};
\draw (1.6+0,1.6+.2) -- (1.6+0,1.6+3.8);
\node at (1.6-.4,1+2) {$\mathsf{C}_{6}$};

\draw (4+0,.2) -- (4+0,3.8);
\node at (4+.4,2+.4) {$\mathsf{C}_{6}$};
\draw (4+1.6+0,1.6+.2) -- (4+1.6+0,1.6+3.8);
\node at (4+1.6+.4,1+2+.4) {$\mathsf{C}_{6}$};
\end{tikzpicture}
\end{center}
Similarly to \cref{ex:binom317}, this edge-labeled graph, oriented away from \eqref{22mw} can be identified with a crystal graph, this time for $\mathrm{GL}_2^3$ acting by the tensor product of defining representations for each factor. Indeed, the edge-labeled graph for any hypercube $\lambda$ corresponds to the crystal for a tensor product of defining representations of $\mathrm{GL}_2$ factors.
\end{example}

\begin{proposition} \label{prop:hgraph}
If $\lambda = (2^a, 1^b)$ is hypercube, then the reduced word graph is a hypercube with $2^{n-1}$ vertices where each collection of parallel edges is labeled by a commutation $\mathsf{C}_{2m}$ for $1 \leq m \leq n-1$.
\end{proposition}

\begin{proof}
Clearly, for the word in \eqref{22mw}, the only non-trivial commutations are $\mathsf{C}_{2m}$ for 
\[1 \leq m \leq \begin{cases} a - 1 & \text{if $b = 0$} \\ a & \text{if $b> 0$}\end{cases} = n - 1.\]
Applying commutations of this form always leaves the word in the form
\[  i (\cdots ) \cdots (\text{02 or 20})(\text{31 or 13})0\]
if $b = 0$ or $2$ or
\[(\cdots ) \cdots (\text{02 or 20})(\text{31 or 13})0\]
if $b = 1$.
Consequently, the only edges in the reduced word graph are labeled by the $\mathsf{C}_{2m}$. These all commute, and so the reduced word graph is the hypercube we have described.
\end{proof}

\begin{corollary} \label{hyp-enum}
If $\lambda$ is hypercube, we have
\begin{enumerate}
    \item \(\c(\lambda) = (\zz/2\zz)^{n-1}\)
    \item $N(\lambda) = 2^{n-1}$.
\end{enumerate}
\end{corollary}
\begin{proof}
Since $k = 4$, the only commutations occur at distance $2$, so we have $\mathsf{C}_i = \mathsf{C}_{i,2}$. Thus, $\c(\lambda)$ is generated by the elements corresponding to the edges of the reduced word graph, which is described in Proposition \ref{prop:hgraph}.
\end{proof}

\subsection{Totally ramified pointed pairs of conic bundles}\label{sec:pointed_pairs}
We briefly recall the structure theorem for tetragonal curves.
Let $f\colon C \to \pp^1$ be a degree $4$, genus $g$ cover. Let $E \colonequals (f_*\O_C/\O_{\pp^1})^\vee$ be the \defi{Tschirnhausen bundle}, which has degree $g+3$.  Write \(\epsilon \colon \pp E^\vee \to \pp^1\) for the structure map. The map $f \colon C \to \pp^1$ factors through the relative canonical embedding $C \hookrightarrow \pp E^\vee$, which satisfies $\O_{\pp E^\vee}(1)|_C = \omega_f = K_C \otimes f^*\O_{\pp^1}(2)$.
Moreover, by \cite[Section 6.2]{schreyer}, $C$ is a complete intersection of a pencil of relative quadrics on $\pp E^\vee$. Let $F \colonequals \ker( \Sym^2 E \rightarrow f_*\omega_f^{\otimes 2})$, which is the rank $2$ bundle parameterizing this pencil. Then $C$ is the vanishing of a section of $F^\vee \otimes \O_{\pp E^\vee}(2)$.
The degree of $F$ is $g + 3$. If $f$ is general, then $E$ and $F$ are both balanced (this is a consequence of Lemma~\ref{lem:master_lemma}\eqref{it:curve} below). 
Conversely, for balanced $E$ and $F$, the vanishing of a general section of $F^\vee \otimes \O_{\pp E^\vee}(2)$ is a general tetragonal curve of genus $g$. See for example, \cite[Section 4]{deopurkar.patel}. 

In this section, we consider the structure of the relative canonical embedding for a tetragonal curve \(f \colon C \to \pp^1\) that has a totally ramified point.

Throughout this section, \(A\) will denote the rank \(3\) balanced bundle on \(\pp^1\) of degree \(g + 3\) and \(B\) will denote the rank \(2\) balanced bundle on \(\pp^1\) of degree \(g+3\).
We write
\[A = \O_{\pp^1}(a_1) \oplus \O_{\pp^1}(a_2) \oplus \O_{\pp^1}(a_3) \qquad \text{and} \qquad B = \O_{\pp^1}(b_1) \oplus \O_{\pp^1}(b_2)\]
for $\lfloor \tfrac{g+3}{3} \rfloor = a_1 \leq a_2 \leq a_3 = \lceil \tfrac{g+3}{3} \rceil$ and $\lfloor \frac{g+3}{2} \rfloor = b_1 \leq b_2 = \lceil \frac{g+3}{2} \rceil$. We write $\epsilon\colon \pp A^\vee \to \pp^1$ for the structure map.

\begin{definition}\label{def:pointed_pair}
    A \defi{totally ramified pointed pair of conic bundles} in \(\pp A^\vee\) is a tuple \((Q_1, Q_2, p)\) where \(p \in Q_1 \cap Q_2\) and
    \begin{itemize}
        \item \(Q_1\) is the vanishing of a section of \(H^0( \pp A^\vee, \O_{\pp A^\vee}(2) \otimes \epsilon^*\O(-b_1))\),
        \item \(Q_2\) is the vanishing of a section of \(H^0( \pp A^\vee, \O_{\pp A^\vee}(2) \otimes \epsilon^*\O(-b_2))\) \item The fiber of \(Q_1\) containing \(p\) is a double line \(2\ell\),
        \item The fiber of \(Q_2\) containing \(p\) is a smooth conic tangent to \(\ell\) at \(p\).
    \end{itemize}
\end{definition}

\begin{lem}\label{lem:master_lemma}
Let \(g \geq 3\).
    \begin{enumerate}
        \item\label{it:irred} The space \(\mathcal{P}_g\) of totally ramified pointed pairs is irreducible.
        \item\label{it:open} The forgetful map from $\mathcal{P}_g$ to $\pp H^0( \pp A^\vee, \O_{\pp A^\vee}(2) \otimes \epsilon^*\O(-b_2))$ sending \((Q_1, Q_2, p)\) to \(Q_2\) is dominant and factors as an open inclusion in a projective bundle over an open inclusion in a conic bundle.
        \item\label{it:open2} 
        Let $\mathcal{D}$ be the moduli space of quadrics in $\pp H^0(\pp A^\vee, \O_{\pp A^\vee}(2) \otimes \epsilon^*\O(-b_1))$ together with a choice of line $\ell$ whose double is a fiber of the quadric. 
        Then the forgetful map
        $\P_g \to \mathcal{D}$ sending $(Q_1, Q_2, p)$ to $(Q_1, \ell)$ is dominant and factors as an open inside a
        projective bundle over a \(\pp^1\)-bundle over $\mathcal{D}$.
        \item\label{it:smooth} For general $(Q_1, Q_2, p) \in \mathcal{P}_g$,  $Q_1$ is smooth away from two \(A_1\) singularities on $\ell \smallsetminus \{p\}$ and \(Q_2\) is smooth.
        \item\label{it:curve} For general $(Q_1, Q_2, p) \in \mathcal{P}_g$, the intersection $Q_1 \cap Q_2$ is a smooth tetragonal curve of genus \(g\) totally ramified at $p$, with $E = A$ and $F = B$.
        \item\label{it:converse} Conversely, if \((f \colon C \to \pp^1, p) \in \H_{4, g, 1}\) is a general totally ramified tetragonal curve, then \(C\) is the complete intersection in \(\pp A^\vee\) of a totally ramified pointed pair.
        \begin{enumerate}
        \item If $b_2 > b_1$, then there is a unique quadric $Q_2$ such that $C = Q_1 \cap Q_2$ for $(Q_1, Q_2, p) \in \mathcal{P}_g$.
        \item If $b_2 = b_1$, then there is a unique quadric $Q_1$ such that $C = Q_1 \cap Q_2$ for $(Q_1, Q_2, p) \in \mathcal{P}_g$.
        \end{enumerate}
    \end{enumerate}
\end{lem}
\begin{proof}
Let $t$ be a coordinate on $\pp^1$ and let $X, Y, Z$ be relative coordinates on $\pp A^\vee$ corresponding to our choice of splitting. Having chosen a splitting of $A$, an element of
\[H^0(\pp A^\vee, \O_{\pp A^\vee}(2) \otimes \epsilon^* \O(-b_i))\] 
can be represented by an  equation of the form
\begin{equation} \label{eq:qi}
q_i(t, X, Y, Z) = q_{i,1,1}(t) X^2 + q_{i,1,2}(t) XY + q_{i,1,3}(t)XZ + q_{i,2,2}(t)Y^2 + q_{i,2,3}(t) YZ + q_{i,3,3}(t) Z^2
\end{equation}
where $q_{i,j,k}$
is a polynomial on $\pp^1$ of degree $-b_i + a_j + a_k$. Taken together, the $q_{i,j,k}$ form a section of $\Sym^2 A(-b_i)$.

Because $A, B$ are balanced, we have that $-b_i + a_j + a_k \geq - \lceil \frac{g+3}{2} \rceil + 2 \lfloor \frac{g+3}{3} \rfloor$, and the latter is nonnegative by our assumption that $g \geq 3$. In particular, $h^1(\pp^1, \Sym^2A(-b_i-1)) = 0$.
Note additionally that 
\begin{equation} \label{eq:qdegs} \deg q_{1,3,3} \geq \deg q_{1, 2, 3} \geq \deg q_{1,2,2} = -b_1 + 2a_2 = -\lfloor \tfrac{g+3}{2} \rfloor + 2(g+3 - \lfloor \tfrac{g+3}{3} \rfloor - \lceil \tfrac{g+3}{3} \rceil) \geq 1
\end{equation}
for all $g \geq 3$. One also checks that
\[\deg q_{2,3,3} = -b_2 + 2a_3 = - \lceil \tfrac{g+3}{2} \rceil + 2 \lceil \tfrac{g+3}{3} \rceil \geq 1\] for all $g \geq 3$.

We now prove part~\eqref{it:irred}.  We have a forgetful map from \(\mathcal{P}_g\) to the space of pairs 
    \[\mathrm{Fl}(1,2, A^\vee) = \{(p, \ell) \in \pp A^\vee \times \pp A : p \in \ell\}.\] 
Fixing \((p, \ell)\), there is a sublinear system \(S_\ell \subset H^0( \pp A^\vee, \O_{\pp A^\vee}(2) \otimes \epsilon^*\O(-b_1))\) consisting of sections whose restriction to the fiber containing \(\ell\) vanishes to order \(2\) along \(\ell\), and a sublinear system of \(H^0( \pp A^\vee, \O_{\pp A^\vee}(2) \otimes \epsilon^*\O(-b_2))\) consisting of sections containing the length \(2\) subscheme of \(\ell\) supported at \(p\).  

Because $h^1(\Sym^2 A(-b_i - 1)) = 0$, the restriction map
\begin{equation} \label{eq:rest} H^0(\pp A^\vee, \O_{\pp A^\vee}(2) \otimes \epsilon^*\O(-b_i)) = H^0(\pp^1, \Sym^2 A(-b_i)) \to \Sym^2 A(-b_i)|_{\epsilon(p)}
\end{equation}
is surjective. Thus, the dimensions of these linear systems are independent of $(p, \ell)$.
It follows that \(\mathcal{P}_g\) is an open in a vector bundle over \(\mathrm{Fl}(1, 2, A^\vee)\), and hence is irreducible.
 
Moreover, for part~\eqref{it:open}, if we fix $Q_2$ to be any quadric in $\pp H^0( \pp A^\vee, \O_{\pp A^\vee}(2) \otimes \epsilon^*\O(-b_2))$ and $p$ any point on a smooth fiber of $Q_2$, then surjectivity of \eqref{eq:rest} for $i = 1$ shows that there exists $Q_1$ such that $(Q_1, Q_2, p)$ is a totally ramified pointed pair (we just need to choose $Q_1$ so that in the fiber containing \(p\) it is the double of the tangent line to $p$ in the fiber of $Q_2$ containing $p$). 
Once we fix $p \in Q_2$ a point in a smooth fiber, it is a linear condition on $Q_1$ for its fiber containing $p$ to be the double of the tangent line to the fiber of $Q_2$ at $p$.
This proves the claim about the factoring of the forgetful map.

For part~\eqref{it:open2}, if we fix $(Q_1, \ell)$ to be any point in $\mathcal{D}$ and $p \in \ell$ any point, then surjectivity of \eqref{eq:rest} for $i = 2$ shows that there exists $Q_2$ such that $(Q_1, Q_2, p)$ is a totally ramified pointed pair (we just need to choose $Q_2$ so that the fiber containing $p$ is tangent to the line $\ell$). This shows dominance of $\P_g \to \mathcal{D}$.
Once we fix $p \in \ell \subset Q_1$, it is a linear condition on $Q_2$ to have a fiber tangent to $\ell$ at $p$.
This proves the claim about the factoring of the forgetful map.

For part~\eqref{it:smooth}, to prove the smoothness of $Q_2$, first note that
the surjectivity of \eqref{eq:rest} for $i = 2$ shows that the linear system $H^0(\pp A^\vee, \O_{\pp A^\vee}(2) \otimes \epsilon^*\O(-b_2))$ is base point free.
By Bertini's theorem, the general member of the linear system is smooth. Thus, smoothness of $Q_2$ follows from dominance of the map in part~\eqref{it:open}.
To prove the claim about $Q_1$,
it suffices to treat the case where
 $p = [0:0:1]$ and \(\ell = V(X)\) in the fiber over $t = 0$ inside $\pp A^\vee$ in order to conclude for general totally ramified pointed pair. In this case
 the equation of $Q_1$ has the form 
 \begin{equation}\label{eq:q1}
     q_1(t, X, Y, Z) = X^2 + tq'(X, Y, Z) + \text{higher order terms in $t$}.
 \end{equation}
We begin by showing that the linear system \(S_\ell\) of quadrics containing \(2\ell\) has base locus supported along \(\ell\). 
Suppose $p' = [x:y:z]$ is a point in a fiber over $t' \neq 0$.  We claim there exists $q_1$ such that $q_1(0, X, Y, Z)$ is a multiple of $X^2$ and $q_1(t',x,y,z) \neq 0$.
If $y = z = 0$, then all we need to do is choose $q_{1,1,1}(t)$ to be any polynomial that is non-vanishing at $t'$, which is possible since \(\deg q_{1, 1, 1}(t) \geq 0\). Now suppose at least one of $y$ or $z$ is nonzero. Because $q_{1,3,3}$ and $q_{1,2,2}$ have degree at least $1$, we can choose them to vanish when $t = 0$ and take any nonzero value when $t = t'$. Thus, we can ensure $q_1(t',x,y,z) \neq 0$.
Hence a general such quadric is smooth away from \(\ell\) by
Bertini's theorem. Using~\eqref{eq:q1}, we have $(\partial_X q)|_{t = 0} = 2X$ and $(\partial_Y q)|_{t = 0} = 0$ and $(\partial_t q)_{t = 0} = q'(X, Y, Z)$. Thus, the singular points along $\ell$ are given by the intersection of $\ell$ with $V(q')$. We have
\[q'(0, Y, Z) = (\partial_tq_{1, 2, 2})(0) Y^2 + (\partial_tq_{1, 2, 3})(0) YZ + (\partial_tq_{1, 3, 3})(0) Z^2. \]
Since \(\deg q_{1, 2, 2}, \deg q_{1, 2,3}, \deg q_{1,3,3}  \geq 1\)
by \eqref{eq:qdegs},
we can choose $q_{1, j,k}$ for $j, k \geq 2$ 
such that $q_{1,j,k}(0) = 0$ and $(\partial_tq_{1,j,k})(0)$ takes on any value.
Hence, for a generic choice of $q'$ this intersection will consist of two distinct points and $q'$ will be smooth at each of them. Thus, $Q_1$ will have exactly two $A_1$-singularities along $\ell$.

For part~\eqref{it:curve}, it suffices to find some $(Q_1, Q_2, p) \in \mathcal{P}_g$ such that $Q_1 \cap Q_2$ is a smooth tetragonal curve totally ramified at $p$. We again suppose that \(p = [0:0:1]\) and \(\ell = V(X)\) in the fiber over \(t=0\).  Let us choose $q_2$ so that 
$q_2(0, X, Y, Z)$ is a multiple of $Y^2 - XZ$. Observe that the tangent space to $Q_2$ at $p$ is $V(-X + (\partial_t q_{2,3,3})(0) \cdot t)$. We have already shown that the base locus of $S_\ell$ is supported at $\ell$, so the base locus of the restriction of the linear system $S_\ell$ to $Q_2$ is supported at $\mathrm{Supp}(\ell \cap Q_2) = \{p\}$. By Bertini's theorem, for general $Q_1$ in $S_\ell$, we have $Q_1 \cap Q_2$ is smooth away from $p$. Thus, it suffices to exhibit $Q_1 \in S_\ell$ such that $Q_1 \cap Q_2$ is smooth at $p$. Because $\deg q_{1,3,3} \geq 1$, we can choose $q_{1,3,3}$ so that $q_{1,3,3}(0) = 0$ and $(\partial_t q_{1,3,3})(0) = 1$. Then the tangent space to $Q_1$ at $p$ is $V(t)$. Hence, the tangent space to $Q_1 \cap Q_2$ at $p$ is $V(t, -X + (\partial_t q_{2,3,3})(0) \cdot t) = V(t, X)$, which is $1$-dimensional, so $Q_1 \cap Q_2$ is smooth at $p$.
Finally, as in \cite[Theorem 4.4]{casnati.ekedahl}, using adjunction, one sees that a curve of this class has genus $g$ and is embedded in $\pp A^\vee$ by its relative canonical embedding, thus $E = A$ and $F = B$.

We now prove part~\eqref{it:converse}.
Since balancedness is open, 
we know from part~\eqref{it:curve} that a general tetragonal curve of genus \(g\) with a point \(p\) of total ramification has $E$ and $F$ balanced, thus lies in $\pp E^\vee = \pp A^\vee$ as the vanishing of a section of \(H^0(\pp A^\vee, \O_{\pp A^\vee}(2) \otimes \epsilon^*B^\vee)\). 
Let us again choose coordinates in the fiber of $\pp A^\vee$ containing $p$ so that $p = [0:0:1]$, and let us write the section of \(H^0(\pp A^\vee, \O_{\pp A^\vee}(2) \otimes \epsilon^*B^\vee)\) defining $C$ as in \eqref{eq:qi}.  By assumption \(q_{i, 3, 3}(0) = 0\).
We must show that after replacing $q_1$ and $q_2$ with linear combinations of each other, $(V(q_1),V(q_2),p)$ is a totally ramified pointed pair.
As a first step, note that when $b_2 > b_1$, there is a unique (up to scaling) inclusion $\O_{\pp^1}(b_2) \rightarrow B$, which induces a unique map
$H^0(\pp A^\vee, \O_{\pp A^\vee}(2) \otimes \epsilon^* B^\vee) \to H^0(\pp A^\vee, \O_{\pp A^\vee}(2) \otimes \epsilon^* \O_{\pp^1}(-b_2))$, so the equation $q_2$ is unique up to scaling.
Since $q_2$ is unique and having the fiber containing $p$ be smooth is an open condition, part~\eqref{it:curve} implies that for general $(f \colon C \to \pp^1, p) \in \H_{4,g,1}$, $V(q_2)$ is smooth in the fiber containing $p$.

(I) We claim that not all of $q_{1,1,3}(0), q_{1,2,3}(0), q_{2,1,3}(0), q_{2,2,3}(0)$ vanish. We work in the affine chart of the fiber containing $p$ where $Z \neq 0$, and set $x = X/Z$ and $y = Y/Z$. If all of $q_{1,1,3}(0), q_{1,2,3}(0), q_{2,1,3}(0), q_{2,2,3}(0)$ vanish, then we would have $(q_1(0,x,y,1), q_2(0,x,y,1)) \subset (x, y)^2 = \mathfrak{m}_p^2$, which implies $V(q_1(0,x,y,1), q_2(0,x,y,1))$ is not curvilinear at $p$. However, $V(q_1(0,X,Y,Z), q_2(0,X,Y,Z))$ is the intersection of $C$ with the fiber of $\pp A^\vee$ containing $p$, and hence is curvilinear of length $4$ at $p$.

(II) We claim that $q_{1,1,3}(0)q_{2,2,3}(0) = q_{2,1,3}(0)q_{1,2,3}(0)$. Indeed, $V(q_1, q_2)$ is a length $4$ curvilinear scheme at $p$, so $q_1(0,X,Y,Z)$ and $q_2(0,X,Y,Z)$ must both vanish along the tangent direction of this length $4$ curvilinear scheme, i.e., \(V(q_1(0,X,Y,Z))\) and \(V(q_2(0,X,Y,Z))\) are tangent at \([0:0:1]\).

First suppose $b_1 = b_2$.
In this case, it follows from (I) and (II) that there is a unique (up to scaling) scalar linear combination $q$ of $q_1$ and $q_2$ such that $q(0,x,y,1)$ has no linear term in $x, y$. If $V(q)$ were the union of two distinct lines through \(p\), then the intersection with another smooth member of the pencil cannot be supported entirely at $p$ (this other member of the pencil would need to be tangent to both lines, which would force it to be singular, contradicting (I)). Hence, $V(q(0,X,Y,Z))$ must be a double line. 
After replacing $q_1$ with $q$ and $q_2$ with any general linear combination of $q_1$ and $q_2$, we have that $(Q_1, Q_2, p) = (V(q_1), V(q_2), p)$ is a totally ramified pointed pair with $Q_1 \cap Q_2 = C$. Moreover, the proof has shown that the choice of $Q_1$ is unique.

Now suppose $b_2 > b_1$. We have already observed that since the equation $q_2$ is unique up to scaling, the fiber of $V(q_2)$ containing $p$ is a smooth conic.
Meanwhile, $q_1$ is only well-defined modulo multiples of $q_2$ by degree $1$ polynomials on $\pp^1$. By (I) and (II), there exists a linear combination $q$ of $q_1$ and $q_2$ whose fiber containing $p$ is a double line. Since $q_2$ is smooth in the fiber containing $p$, we have $q \neq q_2$. After replacing $q_1$ with $q$, $(Q_1, Q_2, p)$ is a totally ramified pointed pair.
\end{proof}

\subsection{The even genus case}
\label{hc-geo}
In this section, we treat the cases when \(g = |\lambda|\) is even, i.e., $b = 0$ or $2$. These cases are slightly simpler than the case $b = 1$, which will be treated in the next section.
If $g = 2$, then $N(\lambda) = 1$, so we assume throughout that $g \geq 4$.
For fixed even $|\lambda|$, there are two possibilities for \(\lambda\) which are hypercube:
\((2^a)\) and \((2^a, 1, 1)\).
The corresponding cores have the following shapes:
\begin{center}
\begin{minipage}{.2\textwidth}
\begin{center}
    \begin{tikzpicture}[scale=.35]
        \draw (0,0) -- (8, 0);
        \draw (8, 0) -- (8, -1);
        \draw (7, 0) -- (7, -1);
        \draw(8, -1) -- (6, -1);
        \draw (6, 0) -- (6, -3);
        \draw (4, -1) -- (6, -1);
        \draw (4, -2) -- (6, -2);
        \draw (4, -3) -- (6, -3);
        \draw (5, -1) -- (5, -3);
        \draw (4, -1) -- (4, -3);
        \draw node at (3, -4) {\(\iddots\)};
        \draw (0, -5) -- (2, -5);
        \draw (0, -6) -- (2, -6);
        \draw (0, -7) -- (2, -7);
        \draw (0,0) -- (0, -7);
        \draw (1, -5) -- (1, -7);
        \draw (2, -5) -- (2, -7);
        \draw node at (4, -10) {\(\lambda = (2^a)\), \(a\) odd}; 
    \end{tikzpicture}
\end{center}
\end{minipage}
\begin{minipage}{.25\textwidth}
\begin{center}
    \begin{tikzpicture}[scale=.35]
        \draw (0,1) -- (8, 1);
        \draw (4, -1) -- (8, -1);
        \draw (6, 0) -- (8, 0);
        \draw (6, -1) -- (6, 1);
        \draw (7, -1) -- (7, 1);
        \draw (8, -1) -- (8, 1);
        \draw (6, -1) -- (6, -3);
        \draw (4, -2) -- (6, -2);
        \draw (4, -3) -- (6, -3);
        \draw (5, -1) -- (5, -3);
        \draw (4, -1) -- (4, -3);
        \draw node at (3, -4) {\(\iddots\)};
        \draw (0, -5) -- (2, -5);
        \draw (0, -6) -- (2, -6);
        \draw (0, -7) -- (2, -7);
        \draw (0,1) -- (0, -7);
        \draw (1, -5) -- (1, -7);
        \draw (2, -5) -- (2, -7);
        \draw node at (3.5, -9) {\(\lambda = (2^a)\), \(a\) even};
    \end{tikzpicture}
\end{center}
\end{minipage}
\begin{minipage}{.25\textwidth} 
\begin{center}
    \begin{tikzpicture}[scale=.35]
        \draw (-1,-1) -- (6, -1);
        \draw (6, -1) -- (6, -3);
        \draw (4, -1) -- (6, -1);
        \draw (4, -2) -- (6, -2);
        \draw (4, -3) -- (6, -3);
        \draw (5, -1) -- (5, -3);
        \draw (4, -1) -- (4, -3);
        \draw node at (3, -4) {\(\iddots\)};
        \draw (0, -5) -- (2, -5);
        \draw (0, -6) -- (2, -6);
        \draw (-1, -7) -- (2, -7);
        \draw (-1,-1) -- (-1, -9);
        \draw (1, -5) -- (1, -7);
        \draw (2, -5) -- (2, -7);
        \draw (0, -5) -- (0, -9);
        \draw (-1, -8) -- (0, -8);
        \draw (-1, -9) -- (0, -9);
        \draw node at (4, -11) {\(\lambda = (2^a, 1, 1)\), \(a\) even};
    \end{tikzpicture}
\end{center}
\end{minipage}
\begin{minipage}{.2\textwidth} 
\begin{center}
    \begin{tikzpicture}[scale=.35]
        \draw (-1,0) -- (8, 0);
        \draw (8, 0) -- (8, -1);
        \draw (7, 0) -- (7, -1);
        \draw(8, -1) -- (6, -1);
        \draw (6, 0) -- (6, -3);
        \draw (4, -1) -- (6, -1);
        \draw (4, -2) -- (6, -2);
        \draw (4, -3) -- (6, -3);
        \draw (5, -1) -- (5, -3);
        \draw (4, -1) -- (4, -3);
        \draw node at (3, -4) {\(\iddots\)};
        \draw (0, -5) -- (2, -5);
        \draw (0, -6) -- (2, -6);
        \draw (-1, -7) -- (2, -7);
        \draw (-1,0) -- (-1, -9);
        \draw (1, -5) -- (1, -7);
        \draw (2, -5) -- (2, -7);
        \draw (0, -5) -- (0, -9);
        \draw (-1, -8) -- (0, -8);
        \draw (-1, -9) -- (0, -9);
        \draw node at (4, -10) {\(\lambda = (2^a, 1, 1)\), \(a\) odd};
    \end{tikzpicture}
\end{center}
\end{minipage}
\end{center}

One quickly checks that they each have a unique removable box and so both correspond to splitting types.
As is visible above, the corresponding splitting types have a different shape depending on the value of $g \mod{4}$ (i.e., whether \(a\) is even or odd).
For $g = 4c$, the associated splitting types for $b = 0$, respectively $b = 2$, are as follows
\begin{equation} \label{g1} \vec{e} = (-c-1, -c-1, 0, 0) \qquad \text{and} \qquad \vec{e} = (-c-1, -c, 0, 1).
\end{equation}
For $g = 4c - 2$, the associated splitting types are
\begin{equation} \label{g2} \vec{e} = (-c-1, -c, 0, 0) \qquad \text{and} \qquad \vec{e} = (-c, -c, 0, 1).
\end{equation}
The goal of this section is to give a geometric description of $W^{\vec{e}}(C)$ for such $\vec{e}$ using the special geometry of tetragonal curves. 

First, we relate line bundles in $W^{\vec{e}}(C)$ for $\vec{e}$ in \eqref{g1} and \eqref{g2} to maps of $C$ to a Hirzebruch surface $\mathbb{F}_m \colonequals \pp(\O_{\pp^1} \oplus \O_{\pp^1}(m))^\vee$ satisfying certain conditions.
Here, we always assume $m \geq 0$. If $m >0$, there is a unique section of $\ff_m \to \pp^1$ with self-intersection $-m$, which is called the \defi{directrix}. If $m = 0$, we will still allow ourselves to call a section of $\ff_0 = \pp^1 \times \pp^1 \to \pp^1$ with self-intersection $0$ (i.e., a line of the other ruling) a directrix (even though it is not unique).
Let $\gamma\colon \ff_m \to \pp^1$ be the structure map. Throughout this section, all maps $\phi \colon C \to \ff_m$ will be understood to be maps over $\pp^1$, i.e.,\ we always assume that $f = \gamma \circ \phi$.

\begin{lem} \label{lem:phi_pullback}
Suppose $\phi\colon C \to \mathbb{F}_m$ does not
factor through a section of $\ff_m \to \pp^1$. Then the nonnegative part of the splitting type $\vec{e}$ of $f_*\phi^*\O_{\mathbb{F}_m}(1)$ is at least \((0,m)\), i.e.,  $e_k \geq m$ and $e_{k-1} \geq 0$.
If the nonnegative part of \(\vec{e}\) is \textit{exactly} \((0,m)\), then \(\phi\) is the unique (up to automorphisms of $\ff_m$ over $\pp^1$) map $\phi' \colon C \to \ff_m$ such that \(\phi'^*\O_{\ff_m}(1) \simeq \phi^*\O_{\ff_m}(1)\).

Moreover, given a
splitting type \(\vec{e}\) with nonnegative part exactly $(0, m)$, and general
$(f \colon C \to \pp^1,L)$ such that \(f_*L \simeq \O(\vec{e})\), there exists a map $\phi \colon C \to \ff_m$ 
such that $\phi^*\O_{\ff_m}(1) = L$.
\end{lem}

\begin{remark}
The uniqueness claim in the above lemma is a Hurwitz--Brill--Noether analogue of the classical fact that if $h^0(L) = 2$, then there is a unique map $\phi \colon C \to \pp^1$ such that $\phi^* \O_{\pp^1}(1) = L$. Of course, if $h^0(L) > 2$, this uniqueness can fail as there are multiple ways to choose a $2$-dimensional subspace of sections of $H^0(L)$.
\end{remark}

\begin{proof}
The data of a map $\phi \colon C \to \ff_m$ is equivalent to the data of a surjection of vector bundles
\begin{equation} \label{eq:surj}
f^*(\O_{\pp^1} \oplus \O_{\pp^1}(m)) \to L
\end{equation} 
on $C$. Under this equivalence, $L = \phi^*\O_{\ff_m}(1)$.
By adjunction, \eqref{eq:surj} corresponds to a map $\O_{\pp^1} \oplus \O_{\pp^1}(m) \to f_*L$ on $\pp^1$, which we claim  must be an injection of sheaves. 
Suppose for contradiction that this map has a non-trivial kernel.
Since \eqref{eq:surj} is a surjection, the map is not identically zero. Since a subsheaf of a locally free sheaf on $\pp^1$ is always locally free, it follows that the kernel is of the form $\O_{\pp^1}(a)$. Now pull back by $f$ and consider the following composition:
\[f^*\O_{\pp^1}(a) \to f^*(\O_{\pp^1} \oplus \O_{\pp^1}(m)) \to f^*f_*L \to L.\]
The composition of the first two maps is zero because it is the pullback of the zero map. On the other hand, the composition of the second two maps is \eqref{eq:surj}. Thus, $f^*\O_{\pp^1}(a)$ maps to the kernel of \eqref{eq:surj}. This implies that the image of $\phi$ is contained in the vanishing of $\gamma^*\O_{\pp^1}(a) \to \gamma^*(\O_{\pp^1} \oplus \O_{\pp^1}(m)) \to \O_{\ff_m}(1)$ on $\ff_m$, which is effective and has intersection number $1$ with every fiber.
Hence, the image of $\phi$ would be contained in either a section of $\gamma$ or the union of a section and fibers. However, the image of $\phi$ is not contained in a section or a fiber, so we obtain a contradiction. Having established that $\O_{\pp^1} \oplus \O_{\pp^1}(m) \to f_*L$ is an injection of sheaves, the claim about the splitting type of $f_*L$ follows: If $e_k < m$, there is no injection from $\O_{\pp^1}(m)$ to $f_*L$; moreover, if $e_{k-1} < 0$, then $\O_{\pp^1}$ and $\O_{\pp^1}(m)$ would both only map to the largest summand of $f_*L$, which is also not injective.

The paragraph above shows that maps $\phi\colon C \to \ff_m$ with $\phi^*\O_{\ff_m}(1) = L$ correspond to certain choices of subsheaves $\O(0, m) \hookrightarrow f_*L$. If the nonnegative part of $f_*L$ is exactly $(0, m)$, then there is a unique such subsheaf. 

Finally, suppose that $(f \colon C \to \pp^1,L)$ is general such that \(f_*L \simeq \O(\vec{e})\). Geometrically, the  map \(\phi \colon C \to \ff_m\) is constructed as follows. The surjection $f^*f_*L \to L$ defines a map $C \to \pp(f_*L)^\vee$. If the nonnegative part of $f_*L$ is $(0, m)$, then there is a canonical projection $\pp(f_*L)^\vee \dashrightarrow \ff_m$.
As shown in \cite[Theorem~1]{embedding}, when $(C, L)$ is general, $C$ does not meet the base locus of the projection $\pp(f_*L)^\vee \dashrightarrow \ff_m$.
Hence, composing $C \to \pp(f_*L)^\vee \dashrightarrow \ff_m$ gives the desired morphism such that
the pullback of $\O_{\ff_m}(1)$ is $L$.
\end{proof}

\medskip
To give an overview of what is to come:
The main idea to construct the desired maps of $C$ to Hirzebruch surfaces is as follows.
As in Section~\ref{sec:pointed_pairs}, a tetragonal curve admits a canonical embedding into a $\pp^2$-bundle over $\pp^1$, where it is a complete intersection of a pencil of relative quadrics. When the genus is even, \(g+3\) is odd, and so \(F\) is not perfectly balanced and there is a distinguished relative quadric $Q$ (i.e., a conic bundle) in this pencil. 
Below, we prove that contracting $-1$-curves on $Q$ gives rise to maps of $C$ to the Hirzebruch surfaces $\mathbb{F}_0$, respectively $\mathbb{F}_1$, such that the pullback of the $\O_{\mathbb{F}_m}(1)$ has splitting types given by \eqref{g1} or \eqref{g2}. Moreover, a counting argument shows that every line bundle of one of these splitting types is realized in this way. 
Hence, the line bundles in $W^{\vec{e}}(C)$ may be labeled by a string of bits of length $n$, corresponding to choices of lines to contract in singular fibers of $Q$. As a consequence of our geometric description of the line bundles of splitting type $\vec{e}$, we will obtain the following description of the monodromy group. Recall that $S_n^\pm$ is the group of signed permutations, and we write $W(D_{n}) \subset S_n^{\pm}$ for the index \(2\) subgroup of signed permutations with an even number of sign changes and $S_n \subset W(D_n)$ for the subgroup of sign-preserving permutations.  The group \(S_n^{\pm}\) acts on strings of \(n\) bits by permutations and flipping bits, and the subgroup \(W(D_n)\) preserves the parity of the sum of the bits.
As explained in Remark \ref{rem:F0_vs_F1}, the parity of the sum of bits determines whether the resulting contraction of $Q$ is $\ff_0$ or $\ff_1$, corresponding to splitting types $\vec{e}$ with $e_4 = 0$ or $1$, respectively.
Hence, we see that
$\m(\vec{e})$ is in fact contained in the subgroup $W(D_n) \subset S^\pm_n$ of signed permutations with an even number of sign changes.
Since \(\m(\lambda) \subset \m(\vec{e})\), we also have \(\m(\lambda) \subset W(D_n)\).  To determine \(\m(\lambda)\) and \(\m(\vec{e})\), we must, therefore, prove that \(\m(\lambda)\) is equal to \(W(D_n)\) for \(n \geq 3\).  Lemma~\ref{lem:master_lemma}\eqref{it:converse} guarantees that the quadric \(Q_2\) in \(C = Q_1 \cap Q_2\) is the distinguished quadric for a tetragonal curve with a point of total ramification.

\begin{example}\label{ex:WD4}
We illustrate the action of \(W(D_4)\) on the \(8\) sequences of \(4\) bits with even parity, numbering positions starting from the right.  Let \(c_{ij} \in W(D_4)\) denote the permutation that flips the bits in positions \(i\) and \(j\).  Let \((ij)\in S_4 \subset W(D_4)\) denote the permutation that exchanges the bits in positions \(i\) and \(j\).  Below we illustrate the action of \(c_{12}, c_{13}, c_{14}, (12), (23)\), and \((34)\).  
\begin{center}
    
\begin{tikzpicture}[scale=.75]
  \coordinate (A) at (0,0);
  \coordinate (B) at (4,0);
  \coordinate (C) at (4,4);
  \coordinate (D) at (0,4);
  \coordinate (E) at (1.6,1.6);
  \coordinate (F) at (4+1.6,1.6);
  \coordinate (G) at (4+1.6,4+1.6);
  \coordinate (H) at (1.6,4+1.6);

  \draw node at (.4, 5) {{\color{cyan!70!black} \(c_{13}\)}};
  \draw node at (2, -.4) {{\color{blue}\(c_{12}\)}};
  \draw node at (-.5, 2) {{\color{red!80!black}\(c_{14}\)}};

  \draw[color=magenta, ultra thick, densely dotted] (10, 4) -- (11, 4);
  \draw node at (12, 4) {{\color{magenta}\((12)\)}};
  \draw[color=violet, ultra thick, dashed] (10, 3) -- (11, 3);
  \draw node at (12, 3) {{\color{violet}\((23)\)}};
  \draw[color=green!50!black, ultra thick, dotted] (10, 2) -- (11, 2);
  \draw node at (12, 2) {{\color{green!50!black}\((34)\)}};

\draw[color=blue, thick] (A) -- (B);
\draw[color=cyan!70!black, thick] (A) -- (E);
\draw[color=cyan!70!black, thick] (B) -- (F);
\draw[color=blue, thick] (E) -- (F);

\draw[color=cyan!70!black, thick] (D) -- (H);
\draw[color=blue, thick] (D) -- (C);
\draw[color=cyan!70!black, thick] (C) -- (G);
\draw[color=blue, thick] (H) -- (G);

\draw[color=red!80!black, thick] (A) -- (D);
\draw[color=red!70!black, thick] (E) -- (H);
\draw[color=red!70!black, thick] (B) -- (C);
\draw[color=red!70!black, thick] (F) -- (G);

\draw[color=magenta, ultra thick, densely dotted] (D) to[bend left=15] (C);
\draw[color=magenta, ultra thick, densely dotted] (E) to[bend left=15] (F);

\draw[color=violet, ultra thick, dashed] (A) to[bend left=5] (F);
\draw[color=violet, ultra thick, dashed] (D) to[bend left=5] (G);

\draw[color=green!50!black, ultra thick, dotted] (D) to[bend left=5] (E);
\draw[color=green!50!black, ultra thick, dotted] (C) to[bend left=5] (F);

\fill[color=white] (A) ellipse (.65cm and .3cm);
\fill[color=white] (B) ellipse (.65cm and .3cm);
\fill[color=white] (C) ellipse (.65cm and .3cm);
\fill[color=white] (D) ellipse (.65cm and .3cm);
\fill[color=white] (E) ellipse (.65cm and .3cm);
\fill[color=white] (F) ellipse (.65cm and .3cm);
\fill[color=white] (G) ellipse (.65cm and .3cm);
\fill[color=white] (H) ellipse (.65cm and .3cm);

\node at (A) {1100};
\node at (B) {1111};
\node at (E) {1001};
\node at (F) {1010};
\node at (D) {0101};
\node at (C) {0110};
\node at (H) {0000};
\node at (G) {0011};
\end{tikzpicture}
\end{center}
The commuting elements \(c_{12}, c_{13}, c_{14}\) define the subgroup \((\zz/2\zz)^3 \subset W(D_4)\) and each corresponds to a set of parallel edges of the cube.
\end{example}

The subgroup \(W(D_n)\) appears in the work of Hassett--Hernandez \cite{hassett.hernandez} on moduli of conic bundles. Building off the perspective introduced there and our explicit description of $W^{\vec{e}}(C)$, we show that $\m(\lambda) = \m(\vec{e}) = W(D_n)$.

\medskip
We now begin the task of relating line bundles in \(W^{\vec{e}}(C)\) to strings of \(n\) bits whose sum has fixed parity.  First, we construct the distinguished quadric.
Since $g$ is even, for general $f$, we have
$F = \O_{\pp^1}(g/2+1) \oplus  \O_{\pp^1}(g/2+2)$, which has a distinguished subline bundle. 
Composing the distinguished inclusion $\O_{\pp^1}(g/2+2) \hookrightarrow F$ with $F \to \Sym^2 E$ gives rise to a distinguished section (up to scale) in
\begin{equation} \label{eq:lin_syst}H^0(\pp^1, \Sym^2 E \otimes \O_{\pp^1}(-g/2-2)) = H^0(\pp E^\vee, \O_{\pp E^\vee}(2) \otimes \epsilon^*\O_{\pp^1}(-g/2-2)).
\end{equation}
Let $Q \subset \pp E^\vee$ be the vanishing of this section, which we call the \defi{distinguished quadric}. By construction, $Q$ contains $C \subset \pp E^\vee$.

The defining equation of $Q$ can be represented as a symmetric $3 \times 3$ matrix whose entries are homogeneous polynomials on $\pp^1$.
The degrees of these polynomials on $\pp^1$ are determined by the degrees of the summands of $E$. If $E$ is balanced, then its summands have degree at least $\lfloor \frac{g+3}{3} \rfloor$. Thus, each entry of this matrix is a polynomial of degree at least $2 \lfloor \frac{g+3}{3} \rfloor - \frac{g}{2} - 2 \geq 0$ for $g \geq 4$. It follows that the linear system \eqref{eq:lin_syst} has empty base locus, so Bertini's theorem implies that the general member is smooth.

Next, the vanishing of the determinant of this symmetric $3 \times 3$ matrix 
defines the points in $\pp^1$ over which the fiber of $Q \to \pp^1$ is singular.
Via the inclusion 
\[\Sym^2 E \otimes \O_{\pp^1}(-g/2 - 2) \to E \otimes E(-g/2 - 2) \cong \mathcal{H}\mathrm{om}(E^\vee, E(-g/2 - 2))\]
the determinant of a section of $\Sym^2 E$ is a section of 
\begin{equation}\label{eq:deg_det}
    \mathcal{H}\mathrm{om}(\wedge^3 E^\vee, \wedge^3 E(-g/2-2)) \cong \det(E)^{\otimes 2} \otimes \O(-g/2 - 2)^{\otimes 3},
\end{equation} which is a line bundle of degree $2\deg E + 3(-g/2 - 2) = 2g + 6 - 3g/2 - 6 = g/2$.
Hence, $Q$ has $n = g/2$ singular fibers counted with multiplicity. Specializing to the case of a general diagonal matrix, one sees that 
in general, the determinant has no repeated roots and the matrix never has rank $1$ or less.
Hence, for general $C$, the distinguished quadric has exactly $n$ singular fibers. Moreover, each singular fiber is a union of two distinct lines.
Following \cite{hassett.hernandez}, we call relative quadrics with smooth total space whose singular fibers are each a union of two distinct lines \defi{good conic bundles}.

A line in a singular fiber has self-intersection $-1$. Thus, $Q$ has $n$ pairs of $-1$-curves contained in fibers. In each singular fiber we can choose one line or the other to blow down. There are $2^{n}$ possible choices of a line to contract from every singular fiber; after choosing an order of the singular fibers and a labeling of the lines in each, we can keep track of these possibilities by strings of $0$'s and $1$'s of length $n$.
Each contraction maps $Q$ to a conic bundle smooth over \(\pp^1\), i.e., some Hirzebruch surface \(\ff_m\).
As a consequence of our analysis below, we will see that, when $C$ is general, every contraction of $Q$ is $\ff_0$ or $\ff_1$. Following \cite{hassett.hernandez}, when all blow downs of a good conic bundle are $\ff_0$ or $\ff_1$ we will call it \defi{typical} (this condition is equivalent to all even blow downs being $\ff_0$, c.f.\ Remark \ref{rem:F0_vs_F1}). 

When \(C\) is general, the following shows that the pullbacks of $\O_{\ff_m}(1)$ to $C$ along these different maps give $2^{n}$ different line bundles of splitting types $\vec{e}$ in \eqref{g1} or \eqref{g2}.  

\begin{lem} \label{construct}
Let $C$ be a general tetragonal curve and let $Q \to \ff_m$ be one of the maps obtained by blowing down a line in each singular fiber of the distinguished quadric. Write $\phi$ for the composition $C \to \ff_m$. Then $m = 0$ or $1$ and $\phi^*\O_{\ff_m}(1)$ has splitting type as in \eqref{g1} or \eqref{g2}.

Furthermore, these results also hold if \((f \colon C \to \pp^1, p) \in \H_{4, g, 1}\) is a general tetragonal curve of even genus with a point of total ramification corresponding to a totally ramified pointed pair \((Q_1, Q_2, p)\) and \(Q = Q_2\).
\end{lem}
\begin{proof}
Let $D \subset \ff_m$ be the image of $C$. Then $D$ is obtained by gluing two (possibly infinitely near) points in $g/2 $ fibers of $C$ and so has arithmetic genus $g_D = g + g/2 = 3g/2$. We write $\zeta$ for the class of $\O_{\ff_m}(1)$ and $z$ for the class of a fiber.
With this notation, $\zeta^2 = m$ and
the canonical bundle on $\ff_m$ is
\[K_{\ff_m} = -2\zeta + (m - 2)z.\]
The curve $D$ must have class $4\zeta + r z$ for some \(r \in \mathbb{Z}\) so that \(D \cdot z = 4\). Then, by adjunction we have
\[2g_D - 2 = \deg(\omega_D) = (K_{\ff_m} + D) \cdot D = (2\zeta + (r + m - 2)z)\cdot (4\zeta + rz)= 12m + 6r - 8.\]
Solving for $r$ we find
\[r = g_D/3 - 2m + 1 =  g/2 - 2m + 1.\] Now, the degree \(d\) of $\phi^*\O_{\ff_m}(1)$ is
\[d = [D] \cdot \zeta = (4\zeta + rz) \cdot \zeta =4m + r = g/2 + 2m +1.\]
Let $\vec{e} = (e_1, e_2, e_3, e_4)$ be the splitting type of 
$f_*\phi^*\O_{\ff_m}(1)$. By Riemann--Roch, we have
\begin{align*} \deg(\vec{e}) &=  \chi(f_*\phi^*\O_{\ff_m}(1)) - 4 = \chi(\phi^*\O_{\ff_m}(1)) - 4  = d - g + 1 - 4 \\
&= g/2 + 2m +1 - g + 1 - 4 = -g/2  + 2m - 2.
\end{align*}
By Lemma \ref{lem:phi_pullback},
we have $e_4 \geq m$ and $e_3 \geq 0$. Thus,
$\vec{e} \leq (-x, -y, 0, m)$ for some $x, y$ satisfying $x + y = g/2 - m  + 2$.
If $C$ is a general tetragonal curve (or a general tetragonal curve with a point of total ramification), then by \cite{larson.larson.vogt, aggarwal}, we must have
\[g \geq u(\vec{e}).\]
Meanwhile,
\begin{align*} u(\vec{e}) &\geq u(-x, -y, 0, m) \\
&\geq (x - 1) + (y - 1) + (x + m - 1) + (y + m - 1) \\
&\qquad \qquad + \max\{0, m - 1\} + \max\{0, x - y - 1\} \\
&= g + \max\{0, m - 1\} + \max\{0, x - y - 1\}.
\end{align*}
Thus, equality must hold everywhere and we have $m = 0$ or $1$ and $|x - y| \leq 1$ and $\vec{e} = (-x, -y, 0, m)$. This shows that $\vec{e}$ is one of the splitting types in \eqref{g1} or \eqref{g2}.
\end{proof}

\begin{corollary}\label{cor:wehypercube}
Let $\vec{e}$ be a splitting type as in \eqref{g1} or \eqref{g2} and let $m = e_4$. Then for general $C$, we have
\[W^{\vec{e}}(C) = \{\phi^*\O_{\ff_m}(1) \text{ where $\phi \colon C \subset Q \to \ff_m$ obtained by contracting singular fibers}\}.\]
Furthermore, if \((f \colon C \to \pp^1, p) \in \H_{4, g, 1}\) is general with totally ramified pointed pair \((Q_1, Q_2, p)\), then the same holds with \(Q = Q_2\).
\end{corollary}
\begin{proof}
    Lemma~\ref{construct} manufactures $2^{n}$ different maps of $C$ to $\ff_0$ or $\ff_1$ with splitting types given by \eqref{g1} or \eqref{g2}. Since the nonnegative parts of the splitting type of these line bundles is exactly $(0, m)$,
    Lemma \ref{lem:phi_pullback} ensures that these different maps produce different line bundles on $C$.
    Moreover, we know by Corollary \ref{hyp-enum} that there are exactly $2^{n-1}$ line bundles of each of the two possible splitting types. Thus, we have realized them all as $\phi^*\O_{\ff_m}(1)$ under some contraction $C \subset Q \to \ff_m$ for $m = 0, 1$.
\end{proof}

\begin{remark} \label{rem:F0_vs_F1}
To explain further the relationship between the maps to $\ff_0$ and maps to $\ff_1$, let $Q \to \ff_m$ be one of the blow down maps.
If we change which line is blown down in just one of the singular fibers (flip one of the bits in our string of length $n$), then we obtain a map $Q \to \ff_{m'}$. This process is called an \defi{elementary transformation} and $|m' - m| = 1$. Hence if \(m=0\), we have \(m' = 1\) and if \(m=1\), then \(m' = 0\).  The maps to one Hirzebruch surface correspond to strings of $0$'s and $1$'s whose sum is even while the maps to the other Hirzebruch surface correspond to strings whose sum is odd.
\end{remark}

\begin{figure}[h!]
    \centering
\includegraphics[width=6in]{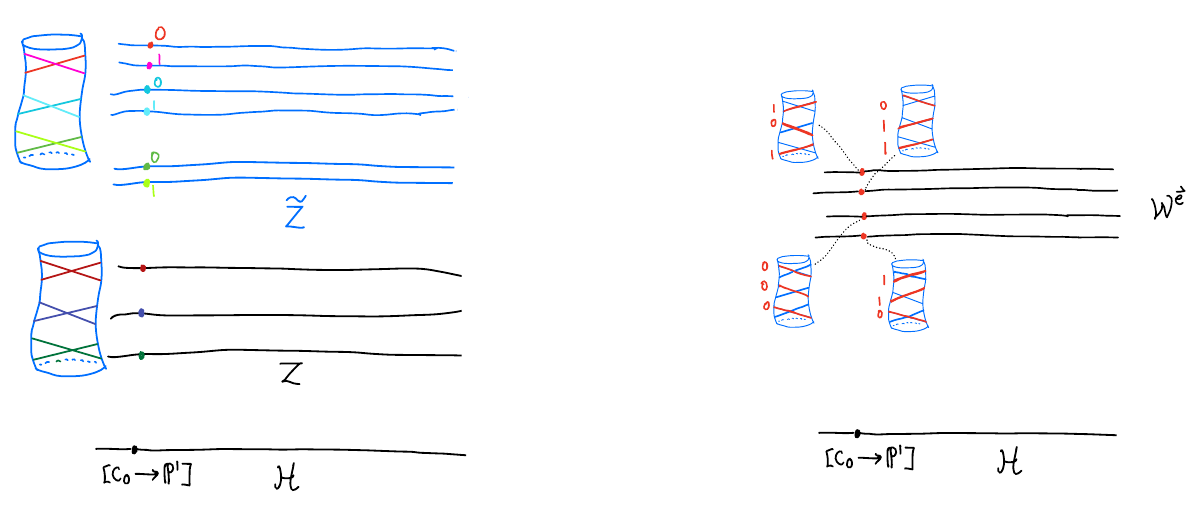}
    \caption{Left: The cover $Z$ labeling singular fibers of the distinguished quadric and its double cover $\tilde{Z}$ labeling lines in singular fibers.    Right: The cover $\W^{\vec{e}} \to \H_{4,g}$, whose fibers are labeled by strings of choices of lines in singular fibers. The monodromy group $W(D_n)$ of $\W^{\vec{e}} \to \H$ acts by permuting strings of bits and simultaneously flipping an even number of bits.}
    \label{fig:bitscollide}
\end{figure}

Let $U \subset \H_{4,g}$ be the open substack where $E, F$ are balanced, the distinguished quadric $Q$ is a typical, good conic bundle, and the description of Corollary \ref{cor:wehypercube} holds for every cover in $U$.
The singular fibers of the distinguished quadric define an $n$-sheeted cover $Z \to U$ and the lines in singular fibers form an unramified double cover $\widetilde{Z} \to Z$. See Figure~\ref{fig:bitscollide}, a cartoon of the covers $Z, \tilde{Z}$ and $\W^{\vec{e}}$.

Let $m = e_4$, which is either $0$ or $1$. Define $$(\widetilde{Z}^n)_m \subset \widetilde{Z} \times_U \cdots \times_U \widetilde{Z}$$ to be the locus inside the $n$-fold fiber product where no two of the lines are contained in the same fiber over $\pp^1$ and the blow down of the distinguished quadric along the $n$ specified lines is $\mathbb{F}_m$. There is a natural action of $W(D_n)$ on $(\widetilde{Z}^n)_m$ corresponding to permuting the entries of the fiber product, with signs encoding replacing a line with the other line in the same fiber. This action is free and the quotient is $U$.

Let $U_1 \subset \H_{4,g,1}$ be the base change of $U \subset \H_{4,g}$ and let $(\widetilde{Z}^n)_{m,1}$ be the base change of $(\widetilde{Z}^n)_m$ to $U_1$.

\begin{lem} \label{lem:Z1}
For $m = 0,1$ we have that $(\widetilde{Z}^n)_{m,1}$ is irreducible.
\end{lem}
\begin{proof}
Let $\P_g^\circ \subset \P_g$ be the open on which $Q_1 \cap Q_2$ is a smooth tetragonal curve with a point of total ramification satisfying Corollary~\ref{cor:wehypercube} and $Q_2$ is a typical good conic bundle.  
Sending $(Q_1, Q_2, p)$ to $(Q_1 \cap Q_2, p)$ defines a natural map $\P_g^\circ \to U_1$.
Let 
$\B^\dagger \subset \pp H^0(\Sym^2 A \otimes \epsilon^*\O(-b_2))$ be the open locus of typical, good conic bundles.
The dominance 
of the forgetful map $\P_g^\circ \to \B^\dagger$ (Lemma \ref{lem:master_lemma}\eqref{it:open}) implies that the locus inside $\P_g$ where $Q_2$ is a typical, good conic bundle is nonempty.
Moreover, Lemma \ref{lem:master_lemma}\eqref{it:curve} implies that the locus in $\P_g$ where $Q_1 \cap Q_2$ is a smooth tetragonal curve with a point of total ramification is nonempty. Hence, since $\P_g$ is irreducible by Lemma~\ref{lem:master_lemma}\eqref{it:irred}, we have that $\P_g^\circ$ is nonempty.

Next, let $\B_n$ be the moduli space of balanced typical good conic bundles with \(n\) singular fibers constructed in \cite{hassett.hernandez}, and let $\mathcal{C}_{n,m} \to \B_n$ be the moduli space of balanced typical good conic bundles with an ordered tuple consisting of a choice of line from each singular fiber, so that the blow down of the lines is $\mathbb{F}_m$. Similarly to \cite[Proposition 25]{hassett.hernandez}, there is a natural map $\mathcal{C}_{n,m} \to [\ff_m^n/\mathbf{Aut}]$, where \(\mathbf{Aut} = \mathrm{Aut}(\ff_m)\) when \(m=1\) and \(\mathbf{Aut} = \PGL_2 \times \PGL_2\) when \(m=0\), sending a tuple of lines to the images of their blow downs, which is an open embedding. In particular $\mathcal{C}_{n,m}$ is irreducible.

There is a map $\B^\dagger \to \B_n$, which is a $\mathrm{Aut}(\pp A^\vee)$-torsor, since the equation defining a conic bundle inside a $\pp^2$-bundle is only well-defined up to choice of automorphism of the $\pp^2$-bundle.

Let $\mathcal{Q}^\circ_{g,m} \to \P^\circ_g$ be the cover parameterizing ordered tuples consisting of a choice of line from each singular fiber of $Q_2$, with blow down \(\ff_m\). 
Then, these spaces fit together into the following diagram, in which each of the squares is cartesian.
\begin{equation} \label{eq:Zdiagram}
\begin{tikzcd}
\mathcal{C}_{n,m} \arrow{d} & \mathcal{C}^{\dagger}_{n,m} \arrow[dl, phantom, "\llcorner", very near start] \arrow{d} \arrow{l} & \arrow{l} \mathcal{Q}^\circ_{g,m} \arrow[dr, phantom, "\lrcorner", very near start] \arrow[dl, phantom, "\llcorner", very near start] \arrow{d} \arrow{r} & (\tilde{Z}^n)_{m,1} \arrow{d} \\
\mathcal{B}_n &\mathcal{B}^\dagger \arrow{l} & \P_g^\circ \arrow{l}  \arrow{r} & U_1
\end{tikzcd}
\end{equation}
Because $\B^\dagger \to \B_n$ is an $\mathrm{Aut}(\pp A^\vee)$-torsor, so is $\mathcal{C}_{n,m}^\dagger \to \mathcal{C}_{n,m}$. In particular, irreducibility of $\mathcal{C}_{n, m}$ implies irreducibility of $\mathcal{C}_{n,m}^\dagger$. Meanwhile, $\P_g^\circ \to \B^\dagger$ is an open inside an affine bundle over an open inside a family of conic bundles by Lemma~\ref{lem:master_lemma}\eqref{it:open}, so the morphism $\mathcal{Q}_{g,m}^\circ \to \mathcal{C}_{n,m}^\dagger$ also has this form, which implies $\mathcal{Q}_{g,m}^\circ$ is irreducible.
 Finally, since the base change of $(\tilde{Z}^n)_{m,1}$ along $\P_g^\circ \to U_1$ is irreducible and $\P_g^\circ \to U_1$ is dominant by Lemma~\ref{lem:master_lemma}\eqref{it:converse}, it follows that $(\tilde{Z}^n)_{m,1}$ is irreducible.
\end{proof}

\begin{corollary} \label{cor:wdn}
The monodromy group of $(\widetilde{Z}^n)_{m,1} \to U_1$ is $W(D_n)$ and the monodromy group of $(\widetilde{Z}^n)_{m}  \to U$ is $W(D_n)$.
\end{corollary}
\begin{proof}
The first claim follows immediately from the fact that $(\widetilde{Z}^n)_{m,1}$ is irreducible and $U_1$ is the quotient by $W(D_n)$. Second, we claim that  $(\widetilde{Z}^n)_{m}$ is irreducible. Indeed, if it were reducible, then the base change $(\widetilde{Z}^n)_{m,1}$ would also be reducible, contradicting Lemma \ref{lem:Z1}. Similarly, $U$ is the quotient of $(\widetilde{Z}^n)_{m}$ by $W(D_n)$, implying the claim about its monodromy group.
\end{proof}

\begin{proposition}\label{prop:geo_res}
Let $\vec{e}$ be a hypercube splitting type as in \eqref{g1} or \eqref{g2}, with associated \((k-1)\)-bounded partition \(\lambda = \lambda(\vec{e})\). 
\begin{enumerate}
    \item If $n = 2$, then \(\m(\lambda) = \m(\vec{e}) = \zz/2\zz\).
    \item If $n \geq 3$, then \(\m(\lambda) = \m(\vec{e})= W(D_{n})\). 
\end{enumerate} 
\end{proposition} 
\begin{proof}
By Corollary \ref{cor:wehypercube}, the elements of $\W^{\vec{e}}|_U$ (resp.\ $\W^\lambda|_{U_1}$) correspond to \emph{unordered} tuples of lines in the singular fibers of the distinguished quadric where no two lines are in the same fiber and the blow down of the lines is $\ff_m$. In other words, $\W^{\vec{e}}|_U$ (resp. $\W^\lambda|_{U_1}$) is the quotient of $(\widetilde{Z}^n)_m$ (resp. $(\widetilde{Z}^n)_{m,1}$) by the $S_n$ action permuting the order of the $n$ lines. Hence, we have a diagram as follows
\begin{center}
\begin{tikzcd}
(\widetilde{Z}^n)_m \arrow{dr}{/S_n} \arrow{dd}[swap]{/W(D_n)} \\
& \W^{\vec{e}}|_U \arrow{dl} \\
U
\end{tikzcd}
\end{center}
and similarly for $\W^\lambda|_{U_1} \to U_1$.
By Corollary~\ref{cor:wdn}, the function field of $(\widetilde{Z}^n)_m$ (resp.\  $(\widetilde{Z}^n)_{m,1}$) is Galois over the function field of $U$ (resp.\ $U_1$) with Galois group $W(D_n)$.
The function field of $\W^{\vec{e}}|_U$ (resp.\ $\W^\lambda|_{U_1}$) is the fixed field of the subgroup $S_n \subset W(D_n)$. The Galois group of the Galois closure of this field is the quotient $W(D_n)/NC(S_n)$
where 
\[NC(S_n) \colonequals \bigcap_{\sigma \in W(D_n)} \sigma S_n \sigma^{-1}\]
is the normal core of $S_n$. Thus, it remains to show that if $n =2$, then $NC(S_2) = S_2 \subset W(D_2) = \zz/2 \times S_2$ and if $n \geq 3$, then
$NC(S_n) = 1$.

The \(n=2\) case follows because the subgroup $S_2$ is already normal.  Now suppose $n \geq 3$ and let $\tau  \in NC(S_n)$. Suppose for contradiction there exists $i$ such that $\tau(i) \neq i$. 
Since $n \geq 3$, there exists a sign change $\sigma \in (\zz/2\zz)^{n-1} \subset W(D_n)$ such that $\sigma(i) = -i$ and $\sigma(\tau(i)) = \tau(i)$ and $\sigma(j) = \pm j$ for all other $j$. Then $\sigma \tau \sigma^{-1}(i) = \sigma\tau(-i) = \sigma(-\tau(i)) = -\sigma(\tau(i)) = -\tau(i)$, so $\sigma\tau\sigma^{-1} \notin S_n$. This contradicts that $\tau \in NC(S_n)$. Hence $\tau(i) = i$ for all $i$, which is to say $NC(S_n) = 1$.
\end{proof}

\subsection{\texorpdfstring{Geometric restrictions on $\m(\lambda)$}{Geometric restrictions on Mon(lambda)}} 
\label{hc-special}
In this section, we treat the case $b = 1$, so $\lambda = (2^a, 1)$ and $g = 2a + 1$ is odd.  The shape of \(\fc(\lambda)\) is pictured below:

\begin{center}
    \begin{tikzpicture}[scale=.35]
        \draw (0,0) -- (8, 0);
        \draw (8, 0) -- (8, -1);
        \draw (7, 0) -- (7, -1);
        \draw(8, -1) -- (6, -1);
        \draw (6, 0) -- (6, -3);
        \draw (7, -1) -- (7, -2);
        \draw (5, -1) -- (6, -1);
        \draw (4, -2) -- (7, -2);
        \draw (4, -3) -- (6, -3);
        \draw (5, -1) -- (5, -3);
        \draw (4, -2) -- (4, -3);
        \draw node at (3, -4) {\(\iddots\)};
        \draw (0, -5) -- (2, -5);
        \draw (0, -6) -- (2, -6);
        \draw (0, -7) -- (1, -7);
        \draw (0,0) -- (0, -7);
        \draw (1, -5) -- (1, -7);
        \draw (2, -5) -- (2, -6);
    \end{tikzpicture}
\end{center}

Let $f\colon C \to \pp^1$ be a general degree $k$ cover which is totally ramified at a point $p \in C$.

\begin{lem} \label{lem:Wlam}
We have
\begin{align*} 
W^\lambda(C) &= \left\{L \in \Pic^a(C) : {f_*L(2p) \text{ has nonnegative part $(0,0)$ and }} \atop {\qquad \quad \ f_*L(4p) \text{ has nonnegative part $(0, 1)$}}\right\} \\
&= \left\{L \in \Pic^a(C) : {f_*L(2p) \text{ has nonnegative part at least $(0,0)$ and }} \atop {\qquad \quad \ f_*L(4p) \text{ has nonnegative part at least $(0, 1)$}}\right\}.
\end{align*}
\end{lem}
\begin{proof}
To show these two equalities, we will prove that the first set is contained in the second and the third is contained in the first (the second is clearly contained in the third).

To see that the first is contained in the second, note that since \(g = |\lambda|\) and $C$ is general, for $L \in W^\lambda(C)$, we have \(\Gamma(L,p) = \fc(\lambda)\). Note that 
\[a = 2a + 1 - (a+1) = g - \ell(\lambda)\] is the distinguished degree from Section \ref{sec:special_line_bundles}, corresponding to the right end point of the first horizontal boundary segment. Hence $h^0(L) = 1$ and $h^0(L(-p)) = 0$.
Considering $\fc(\lambda)$, we see that $h^0(L(2p)) = 2$. Since $0 = h^0(L(-2p)) = h^0(L(2p)\otimes f^{*}\O_{\pp^1}(-1))$, it follows that the nonnegative part of $f_*L(2p)$ is exactly $(0, 0)$.
Continuing along the boundary of $\fc(\lambda)$, we also see that
$h^0(L(4p)) = 3$. Since $1 = h^0(L) = h^0(L(4p) \otimes f^*\O_{\pp^1}(-1))$, we conclude that the nonnegative part of $f_*L(4p)$ is $(0, 1)$. 

To prove that the third set in the statement is contained in the first, suppose that $f_*L(2p)$ has nonnegative part at least $(0, 0)$ and $f_*L(4p)$ has nonnegative part at least $(0, 1)$. Then for \(s \geq 0\), $h^0(L((2 + 4s)p)) \geq h^0(\O_{\pp^1}(s,s)) = 2s + 2$ and $h^0(L(4sp)) \geq h^0(\O_{\pp^1}(s-1, s)) = 2s +1$. These together imply that $\Gamma(L, p)$ contains $\fc(\lambda)$.
\end{proof}

As in Lemma \ref{lem:phi_pullback}, the line bundles
$L(2p)$ and $L(4p)$ correspond to unique maps of $C$ to $\ff_0$ and $\ff_1$. This suggests that we can 
manufacture line bundles in $W^\lambda(C)$ using maps to Hirzebruch surfaces. In fact, as we will show these maps have special ramification behavior at $p$, and the
maps to $\ff_0$ and $\ff_1$ defined by $L(2p)$ and $L(4p)$ are related by an elementary transformation.

Let \([f \colon C \to \pp^1, p] \in \H_{4, g, 1}\) be a general totally ramified tetragonal curve.  By Lemma~\ref{lem:master_lemma}\eqref{it:converse}, there is a totally ramified pointed pair \((Q_1, Q_2, p)\) as in Definition~\ref{def:pointed_pair} such that \(C\) is the complete intersection of \(Q_1\) and \(Q_2\) in \(\pp E^\vee = \pp A^\vee\).  Since \(g\) is odd, the bundle \(F = B\) is balanced (\(b_1 = b_2\)) and so the quadric \(Q_1\) is unique.
The defining equation of $Q_1$ can be represented as a symmetric $3 \times 3$ matrix whose entries are homogeneous polynomials on $\pp^1$. The vanishing of the determinant of this matrix defines the points in $\pp^1$ over which the fiber of $Q_1 \to \pp^1$ is singular, counted with multiplicity. As in \eqref{eq:deg_det} (replacing $(-g/2-2)$ with $(-\frac{g+3}{2})$) we find that the determinant has degree $2\deg(E) - 3\cdot \frac{g+3}{2} = \frac{g+3}{2}$. The fiber of $Q_1$ containing $p$ is a double line, which we call $\ell$, and hence counts with multiplicity two in the discriminant locus, leaving $\frac{g+3}{2} - 2 = \frac{g-1}{2} = n - 1$ other singular fibers.

\begin{figure}
    \centering
\includegraphics[width=5in]{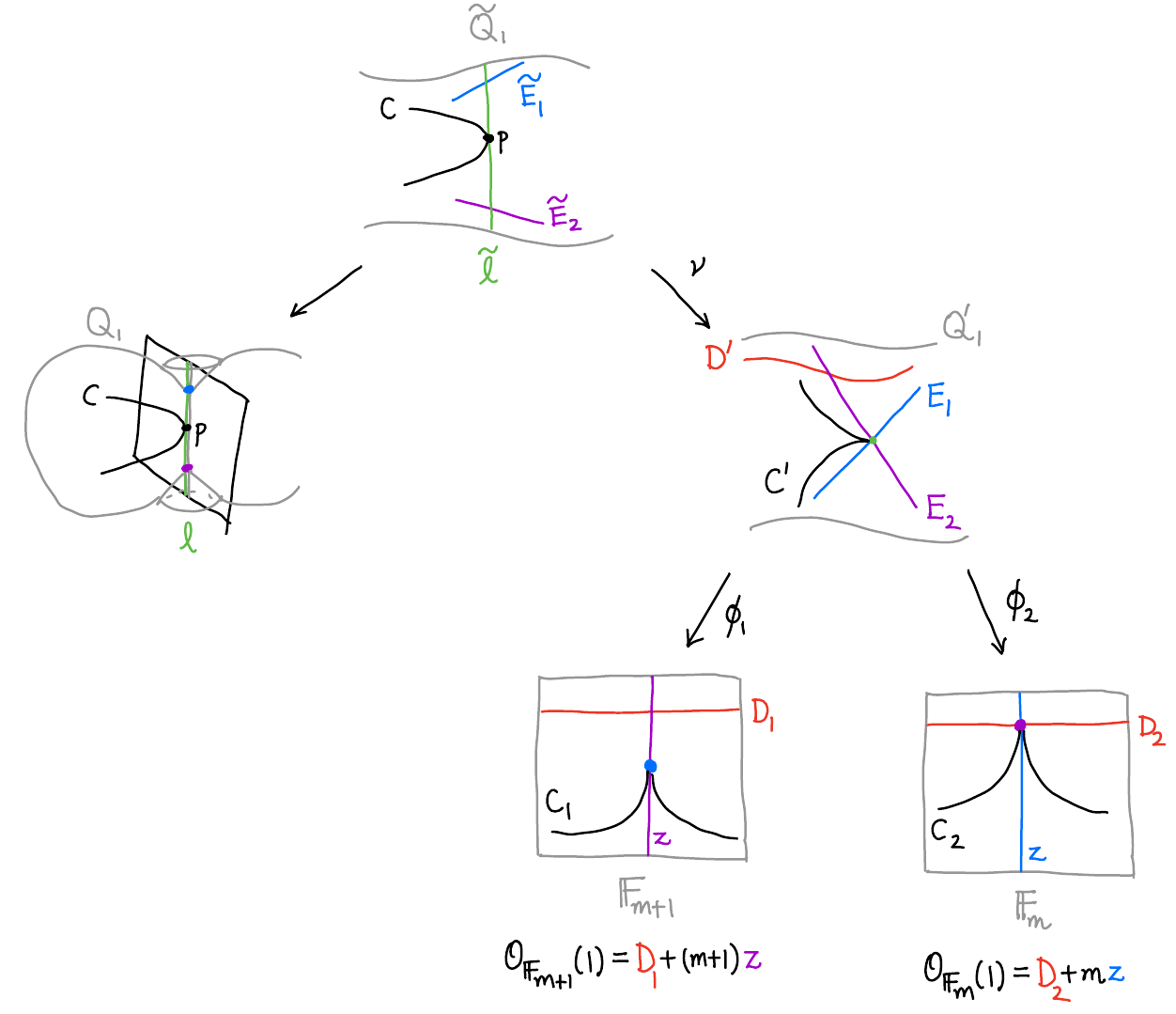}
    \caption{A series of blow ups and blow downs on the quadric $Q_1$ leads to two distinguished maps to Hirzebruch surfaces related by an elementary transformation.}
\label{fig:elementary_transformation}
\end{figure}

As in Lemma~\ref{lem:master_lemma}\eqref{it:smooth}, the quadric \(Q_1\) is smooth away from two \(A_1\)-singularities on the line \(\ell\).
Let $\widetilde{Q}_1$ be the blow up of $Q_1$ at these two singular points on $\ell$, as pictured in the left of Figure \ref{fig:elementary_transformation}.
The two exceptional divisors $\tilde{E}_1$ and $\tilde{E}_2$ are $-2$-curves and $\widetilde{Q}_1$ is smooth. Let $\tilde{\ell} \subset \tilde{Q}_1$ be the strict transform of $\ell$. Since $\ell$ occurs with multiplicity two in the fiber of $Q_1$, we have that $\tilde{\ell}$ also occurs with multiplicity $2$ in the fiber of \(\widetilde{Q}_1\). That is, the special fiber of $\widetilde{Q}_1$ is $2\tilde{\ell} + \tilde{E}_1 + \tilde{E}_2$. Thus,
\begin{align*} 
0 &= (2\tilde{\ell} + \tilde{E}_1 + \tilde{E}_2)^2 = 4\tilde{\ell}^2 + \tilde{E}_1^2 + \tilde{E}_2^2 + 2 (\tilde{E}_1 \cdot 2\tilde{\ell} + \tilde{E}_2 \cdot 2\tilde{\ell} + \tilde{E}_1 \cdot \tilde{E}_2) \\
&= 4\tilde{\ell}^2 - 2 - 2 + 2(2 + 2 + 0),
\end{align*}
which implies that $\tilde{\ell}^2 = -1$. 
Let $\nu \colon \tilde{Q}_1 \to Q'_1$ be the contraction of $\tilde{\ell}$, which is also smooth. 

Abusing notation, we also write $C \subset \tilde{Q}_1$ for the strict transform of $C \subset Q_1$.
Because $C$ does not meet the singular points of $Q_1$ on $\ell$, we have $\tilde{E}_i \cdot C = 0$. Thus,
computing the intersection of $C$ with a fiber, we see
\[4 = C \cdot (2\tilde{\ell} + \tilde{E}_1 + \tilde{E}_2) = 2C \cdot \tilde{\ell},\]
which implies $C \cdot \tilde{\ell} = 2$.
Hence,
the image $C'$ of $C$ under $\nu$ has an ordinary cusp at $p$.

Let $E_i \subset Q_1'$ be the image of $\tilde{E}_i$. The special fiber of $Q_1'$ is now $E_1 + E_2$, so we have $E_i^2 = -1$. Moreover, the $n-1$ singular fibers of $Q_1 \to \pp^1$ away from $p$ give rise to $n-1$ singular fibers of $Q_1' \to \pp^1$, each of which is also a union of two $-1$-curves. 
Let us fix a choice $c \in (\zz/2\zz)^{n-1}$ of line in each of these $n-1$ other singular fibers of $Q_1'$ to contract. Our goal is to construct a line bundle $L_c$ associated to this choice $c$, which we will show lies in $W^\lambda(C)$.

For a fixed choice of \(c\), in order to map to a Hirzebruch surface, in the special fiber, we can choose to contract $E_1$ or $E_2$.  We call these two resulting maps from \(Q_1'\) to a Hirzebruch surface $\phi_1 = \phi_{1,c} $ and $\phi_2 = \phi_{2,c}$ respectively.
The two maps $\phi_1$ and $\phi_2$ are related to each other by performing a blow up on one Hirzebruch surface and then contracting the strict transform of the fiber to get to another, a process known as an \defi{elementary transformation}. An elementary transformation increases or decreases the degree of the Hirzebruch surface, depending on whether the blow up occurs on or off of a directrix (since every point is on a directrix of \(\ff_0\), an elementary transformation of \(\ff_0\) is always \(\ff_1\)). After possibly switching the indices $1$ and $2$, we may assume that the target of $\phi_1$ is $\mathbb{F}_{m+1}$ and the target of $\phi_2$ is $\ff_m$. Moreover, with this labeling $\phi_2(p)$ lies on a directrix of $\mathbb{F}_m$ and $\phi_1(p)$ is not on the directrix of $\mathbb{F}_{m+1}$. See Figure \ref{fig:elementary_transformation}. 

Let $D_1$ denote the directrix on $\mathbb{F}_{m+1}$, which is the unique curve of self-intersection $-(m+1)$. Similarly, let $D_2$ denote the directrix on $\ff_{m}$ containing $\phi_2(p)$, which has self-intersection $-m$.
We write \(D' \colonequals \phi_1^*D_1\) for the total transform of \(D_1\) inside \(Q_1'\).
On $Q_1'$ we have the following equivalences of divisors
\begin{equation} \label{eq:onQ'} \phi_1^*D_1 \sim D' \sim \phi_2^* D_2 - E_2.
\end{equation}
For a given choice of \(c\), we define the line bundle 
\[L = L_c = \nu^*\O_{Q_1'}(D')|_C  = \nu^*\phi_{1,c}^*\O(D_1)|_C.\]

\begin{lemma} \label{lem:h0L}
The line bundle $L$ satisfies $h^0(L) \geq 1$ and $f_*L((4m + 2)p)$ has nonnegative part at least $(0,m)$.
\end{lemma}
\begin{proof}
The fact that $h^0(L) \geq 1$ is immediate from the definition since it is effective. 
Meanwhile, adding $m$ fibers to \eqref{eq:onQ'}, we have the following equivalence of divisors on $Q_1'$
\begin{equation}\label{eq:phi2star1}
D' + E_2 + m(E_1 + E_2) = \phi_2^* (D_2 + mz) = \phi_2^*\O_{\ff_m}(1),
\end{equation}
where \(z \in \Pic(\ff_m)\) is the class of a fiber.
Pulling back the left-hand side by $\nu^*$ we obtain
\[\nu^*D' + \nu^*E_2 + m \nu^*(E_1 + E_2) = \nu^*D' + (2m + 1) \tilde{\ell} + m \tilde{E}_1 + (m+1)\tilde{E}_2.
\]
Restricting to $C \subset \tilde{Q}_1$, the above becomes $L((4m+2)p)$. Meanwhile pulling back the right-hand side of \eqref{eq:phi2star1} and restricting to $C$, we obtain 
\begin{equation} \label{eq:phi2star} L((4m + 2)p) = \nu^*\phi_2^*\O_{\ff_m}(1)|_C.
\end{equation}
Now, Lemma \ref{lem:phi_pullback} implies the nonnegative part of $f_*L((4m+2)p)$ is at least $(0, m)$.
\end{proof}

\begin{lem} \label{lem:degL}
We have $\deg L = \frac{g-1}{2} - 2m = a - 2m$.
\end{lem}
\begin{proof}
To compute the degree of $L$, we wish to find the class of $C_1 = \phi_1(C') \subset \ff_{m+1}$, and then intersect it with $D_1$. To find the class of $C_1$, we first find its arithmetic genus and then use adjunction.

First, we claim that $C_1$ has a double point at $p$ of $\delta$-invariant $2$. To see this, recall that $C \cdot \tilde{\ell} = 2$, so $C' \subset Q_1'$ has an ordinary cusp at $p$. Moreover, since $\tilde{E}_i$ does not meet $C$ in $\tilde{Q}_1$, we have that $E_i$ is transverse to the tangent cone of $C'$. Hence, $C_1$ also has a double point at $p$. Because $p$ in $C_1$ is a double point, remains a double point after one blow up, and is resolved after the next blow up, we have
\[\delta_p = \sum_{x \text{ infinitely near $p$}} \frac{m_x(m_x - 1)}{2} = \frac{2(2-1)}{2} + \frac{2(2-1)}{2} = 2.\]
The special fiber thus contributes $2$ to the arithmetic genus of $C_1$. Meanwhile, we contracted $n-1$ other $-1$-curves on $Q_1'$, which glues two (possibly infinitely near) points in $n-1$ fibers. Hence,
the arithmetic genus of $C_1$ is $g + (n -1) + 2 = \frac{3g+3}{2}$.

Next, we determine the class of $C_1 \subset \ff_{m+1}$. Let us write $\zeta$ for the class of $\O_{\ff_{m+1}}(1)$ and $z$ for the class of a fiber. Suppose
that $C_1$ has class $4\zeta + rz$ on $\ff_{m+1}$.
Using adjunction exactly as in Lemma \ref{construct}, but replacing $m$ with $m+1$, we find
\[r = g_{C_1}/3 - 2(m+1) + 1 = (g-1)/2 - 2m.\]

Having found the class of $C_1 \subset \ff_{m+1}$, we can now compute the degree of $L$ as
\[\deg L = D_1 \cdot [C_1] = (\zeta - (m+1)z)\cdot (4\zeta + (\tfrac{g-1}{2} - 2m)z)= \tfrac{g-1}{2} - 2m. \qedhere\]
\end{proof}

In order to demonstrate that the line bundle $L$ we have constructed is indeed in $W^\lambda(C)$, it remains to show that in fact $m = 0$.

\begin{lem} \label{lem:rightkind}
We have $m = 0$ and hence $L \in W^\lambda(C)$.
\end{lem}
\begin{proof}
Since $h^0(L) \geq 1$, we have
$h^1(L) \geq 1 - \chi(L)$.
Moreover, since $h^0(L((4m+2)p)) \geq m+2$, we have
\[h^1(L((4m+2)p)) \geq m + 2 - \chi(L((4m+2)p))= m+2 - \chi(L) - (4m+2).\]
Combining these inequalities yields
\begin{align*} h^1(L) + h^1(L((4m+2)p)) &\geq m+3 - 2\chi(L) - (4m+2)  \\
&= m+3 -2\left(\tfrac{g-1}{2} - 2m - g + 1\right) - (4m+2) \\
& = g + m.
\end{align*}

We claim that the left-hand side above is a lower bound for $|\fp(\Gamma(L,p))|$.
First observe that the first column of $\fp(\Gamma(L,p))$ has length at least $h^1(L)$.
Next recall from~\eqref{eq:phi2star} that $L((4m+2)p) = \nu^*\phi_2^*\O_{\ff_m}(1)|_C$. By Lemma \ref{lem:phi_pullback}, 
the splitting type of $L((4m+2)p)$ has at least two nonnegative parts. Thus, 
$h^0(L((4m+2)p)(-4p)) \leq h^0(L((4m+2)p)) -2$.
That is, the four boundary segments of $\Gamma(L,p)$ 
preceding $(h^0(L((4m+2)p)), -h^1(L((4m+2)p)))$
contain at least two horizontal boundary segments.
This implies that the second column of $\fp(\Gamma(L,p))$ has length at least $h^1(L((4m+2)p))$.
Combining these inequalities, we obtain
\[g \geq |\fp(\Gamma(L,p))| \geq h^1(L) + h^1(L((4m+2)p)) \geq g+m, \]
which implies that $m = 0$.

Finally, now that we know $m = 0$, Lemma \ref{lem:degL} says that $\deg L = \frac{g-1}{2} = a$. Then Lemma \ref{lem:h0L} says the nonnegative part of $f_*L(2p)$ is at least $(0, 0)$. Since $h^0(L) \geq 1$, the nonnegative part of $f_*L(4p)$ must have a $1$ in it. It must also be at least $(0, 0)$ since $f_*L(4p)$ is a positive modification of $f_*L(2p)$. Hence, the nonnegative part of $f_*L(4p)$ must be at least $(0,1)$. 
By Lemma  \ref{lem:Wlam}, it follows that $L \in W^\lambda(C)$ as desired.
\end{proof}

\begin{corollary}\label{cor:wlamhypercube}
Let $\lambda = (2^a, 1)$ and let $(C, p) \in \H_{4, 2a+1, 1}$ be a general point.  Let \(Q_1\) be the distinguished quadric with a double line in the fiber containing \(p\).  Then
\[W^{\lambda}(C) = \{(\nu^*\phi_{2,c}^*\O_{\ff_0}(1)|_C)(-2p) \text{ for $c \in (\zz/2\zz)^{n-1}$}\},\]
where $(\zz/2\zz)^{n-1}$ labels choices of a line in each singular fiber of $Q_1$ besides the fiber containing $p$.
\end{corollary}
\begin{proof}
By Lemma \ref{lem:rightkind}, for each choice $c \in (\zz/2\zz)^{n-1}$ of lines to contract, we obtain a line bundle $L_c \in W^\lambda(C)$.
By Lemma \ref{lem:Wlam}, the nonnegative part of the splitting type of $L_c(2p)$ is exactly $(0, 0)$. 
Moreover, by \eqref{eq:phi2star} the line bundles $L_c(2p)$ are given by $\nu^*\phi_{2, c}^*\O_{\ff_{0}}(1)|_C$ for distinct maps $\phi_{2,c} \circ \nu \colon C \to \ff_0$.
Thus, Lemma \ref{lem:phi_pullback} implies that the line bundles $L_c$
are all distinct as we range over $c \in (\zz/2\zz)^{n-1}$. By Corollary \ref{hyp-enum}, we have $N(\lambda) = 2^{n-1}$, so this accounts for all line bundles in $W^\lambda(C)$.
\end{proof}

\begin{proposition}\label{prop:geo_res2}
Let $\lambda = (2^a,1)$ be a hypercube partition. The monodromy group of $\W^{\lambda} \to \H_{4,g,1}$ is $S_{n-1}^{\pm}$ for $n = \frac{g+1}{2}$.
\end{proposition}
\begin{proof}
Let $U_1 \subset \H_{4,g,1}$ be an open subset on which Corollary~\ref{cor:wlamhypercube} holds and the $Q_1'$ constructed from $Q_1$ is a good, typical conic bundle. Let $Z \to U_{1}$ be  the $n-1$-sheeted cover that labels the singular fibers of $Q_1'$ that do not contain $p$. Let $\widetilde{Z}  \to Z$ be the double cover which labels a line in each singular fiber besides the one containing $p$. Let 
\[\tilde{Z}^{n-1} \subset \tilde{Z} \times_{U_{1}} \cdots \times_{U_{1}} \tilde{Z}\]
be the locus inside the $n-1$-fold fiber product where no two lines are in the same fiber. By Corollary~\ref{cor:wlamhypercube}, we have $\W^\lambda|_{U_{1}} = \tilde{Z}^{n-1}/S_{n-1}$.

\vspace{.1in}
\noindent
\textit{Claim:} $\tilde{Z}^{n-1}$ is irreducible.

\vspace{.1in}
\noindent
\textit{Proof:}
Let $\P_g^\circ \subset \P_g$ be the open on which $Q_1 \cap Q_2$ is a smooth tetragonal curve with a point of total ramification and $Q_1'$ is a typical good conic bundle.  
Sending $(Q_1, Q_2, p)$ to $(Q_1 \cap Q_2, p)$ defines a natural map $\P_g^\circ \to U_1$.
Let $\mathcal{D}$ be as in Lemma~\ref{lem:master_lemma}\eqref{it:open2} and let $\mathcal{D}^\circ \subset \mathcal{D}$ 
be the open subset defined by the condition that $Q_1'$ is a typical good conic bundle.
The dominance 
of the forgetful map $\P_g^\circ \to \mathcal{D}$ (Lemma \ref{lem:master_lemma}\eqref{it:open2}) implies that the locus inside $\P_g$ where $Q_1'$ is a typical, good conic bundle is non-empty.
Moreover, Lemma \ref{lem:master_lemma}\eqref{it:curve} implies that the locus in $\P_g$ where $Q_1 \cap Q_2$ is a smooth tetragonal curve with a point of total ramification is nonempty. Hence, since $\P_g$ is irreducible by Lemma~\ref{lem:master_lemma}\eqref{it:irred}, we have that $\P_g^\circ$ is nonempty.

Next, let $\B_{n-1,1}$ be the moduli space of typical good conic bundles with \(n\) singular fibers, one of which is distinguished. Let $\mathcal{C}_{n-1,1} \to \B_{n-1,1}$ be the cover defined by an ordered choice of lines, one from each non-distinguished singular fiber. 
Once we choose $n-1$ lines in non-distinguished singular fibers, there is a unique choice of line in the distinguished singular fiber such that the blow down of the lines is $\mathbb{F}_0$.
Similarly to \cite[Proposition 25]{hassett.hernandez}, there is a natural map $\mathcal{C}_{n-1, 1} \to [\ff_0^n/\PGL_2 \times \PGL_2]$, sending a tuple of lines to the images of their blow downs, which is an open embedding. In particular $\mathcal{C}_{n-1,1}$ is irreducible.

We claim that the map
$\mathcal{D}^\circ \to \B_{n-1,1}$
sending $Q_1$ to $Q_1'$
is an $\mathrm{Aut}(\pp A^\vee)$-torsor over an open locus of $\B_{n-1,1}$. Indeed, given any $Q' \in \B_{n-1,1}$, we can construct an associated $Q$ with a double line by blowing up the intersection point of the two lines in the distinguished singular fiber of $Q'$ and blowing down their proper transforms. The pushforward of the relative anticanonical bundle on $Q$ is a rank $3$ vector bundle on $\pp^1$. The condition that this rank $3$ bundle is balanced is an open condition. When balanced, its projectivization is isomorphic to $\pp A^\vee$. Once we choose such an isomorphism, we obtain an embedded  conic bundle $Q \subset \pp A^\vee$, which defines a point in $\mathcal{D}^\circ$.

Let $\mathcal{Q}^{(1)}_g \to \P^\circ_g$ be the cover parameterizing ordered tuples consisting of a choice of line in each singular fiber of $Q_1$ away from $p$. 
These spaces fit together into the following diagram, in which each of the squares is cartesian.
\begin{equation} \label{eq:Zdiagram2}
\begin{tikzcd}
\mathcal{C}_{n-1,1} \arrow{d} & \mathcal{C}^{\dagger}_{n-1,1} \arrow[dl, phantom, "\llcorner", very near start] \arrow{d} \arrow{l} & \arrow{l} \mathcal{Q}^{(1)}_g \arrow[dr, phantom, "\lrcorner", very near start] \arrow[dl, phantom, "\llcorner", very near start] \arrow{d} \arrow{r} & \tilde{Z}^{n-1} \arrow{d} \\
\mathcal{B}_{n-1, 1} &\mathcal{D}^\circ \arrow{l} & \P_g^\circ \arrow{l}  \arrow{r} & U_1
\end{tikzcd}
\end{equation}
Because $\mathcal{D}^\circ \to \B_{n-1,1}$ is an $\mathrm{Aut}(\pp A^\vee)$-torsor over an open subset of the image, so is $\mathcal{C}_{n-1,1}^\dagger \to \mathcal{C}_{n-1,1}$. In particular, irreducibility of $\mathcal{C}_{n-1,1}$ implies irreducibility of $\mathcal{C}_{n-1,1}^\dagger$. Meanwhile, $\P_g^\circ \to \mathcal{D}^\circ$ is an open inside an affine bundle over an open inside a $\pp^1$-bundle by Lemma~\ref{lem:master_lemma}\eqref{it:open2}, so the morphism $\mathcal{Q}_g^{(1)} \to \mathcal{C}_{n-1,1}^\dagger$ also has this form, which implies $\mathcal{Q}_g^{(1)}$ is irreducible.
Hence \(\tilde{Z}^{n-1}\) is also irreducible.

Notice that $S_{n-1}^{\pm}$ acts transitively and freely on the fibers of $\tilde{Z}^{n-1} \to U_{1}$, so in fact $U_{1} = \tilde{Z}^{n-1}/S_{n-1}^{\pm}$.
Now consider the following diagram

\begin{center}
\begin{tikzcd}
\tilde{Z}^{n-1} \arrow{dd}{/S_{n-1}^\pm} \arrow{dr}{/S_{n-1}} \\
& \W^\lambda|_{U_{1}} \arrow{dl} \\
U_{1}
\end{tikzcd}
\end{center}

The function field of $\tilde{Z}^{n-1}$ is Galois over the function field of $U_{1}$ with Galois group $S_{n-1}^{\pm}$. The function field of $\W^\lambda|_{U_{1}}$ is the fixed field of the subgroup $S_{n-1} \subset S_{n-1}^{\pm}$. The Galois group of the Galois closure of this field is the quotient $S_{n-1}^{\pm}/NC(S_{n-1})$. We claim $NC(S_{n-1}) = 1$. If \(n=2\), then \(NC(S_{1}) = S_1\) is trivial, so assume now that \(n -1 \geq 2\).  Let \(\tau \in NC(S_{n-1})\) and suppose for contradiction there exists $i$ such that $\tau(i) \neq i$. 
There exists a sign change $\sigma \in (\zz/2\zz)^{n-1} \subset S_{n-1}^{\pm}$ such that $\sigma(i) = -i$ and $\sigma(\tau(i)) = \tau(i)$ and $\sigma(j) = \pm j$ for all other $j$. Then $\sigma \tau \sigma^{-1}(i) = \sigma\tau(-i) = \sigma(-\tau(i)) = -\sigma(\tau(i)) = -\tau(i)$, so $\sigma\tau\sigma^{-1} \notin S_{n-1}$. This contradicts that $\tau \in NC(S_{n-1})$. Hence $NC(S_{n-1}) = 1$.
\end{proof}

\section{Two-transitivity of the combinatorial monodromy}\label{sec:2transitivity}

Throughout this section, we assume $k \geq 4$ since for $k \leq 3$ all $(k-1)$-bounded partitions are binomial, which was treated in Section \ref{sec:binom}. Recall that the action of \(\bk_g\) on \(\mathcal{T}^k(\lambda)\) is transitive.
To prove that the combinatorial monodromy group is $2$-transitive, we prove a stronger statement about the action of $\bk_g$ on pairs of tableaux of possibly different shapes. This approach is inspired by an inductive strategy in the work of Liao and Rybnikov \cite{liao.rybnikov} on the transitivity of Bender--Knuth toggles on standard tableaux. Indeed, in order to set up inductive arguments, one would like to remove the largest symbol from both tableaux, but doing so may result in different shapes!

\begin{definition}
A pair of \(k\)-core tableaux \((A_1, A_2) \in \mathcal{T}^k(\lambda^1) \times \mathcal{T}^k(\lambda^2)\) with $|\lambda^1| = |\lambda^2| = g$ is \defi{viable} if at most one of \(\lambda^1\) and \(\lambda^2\) is binomial,
at most one of $\lambda^1$ and $\lambda^2$ is hypercube,
and \(A_1 \neq A_2\) and \(A_1^T \neq A_2\).
\end{definition}

The action of \(\alpha \in \bk_g\) on \(\mathcal{T}^k(\lambda^1)\) and \(\mathcal{T}^k(\lambda^2)\) takes viable pairs \((A_1, A_2)\) to viable pairs \((\alpha A_1, \alpha A_2)\).
The main result of this section is that the \(\bk_g\)-action on viable pairs is transitive. This has the following geometric interpretation mentioned in the introduction. If at most one of $\lambda^1$ and $\lambda^2$ is hypercube and at most one of $\lambda^1$ and $\lambda^2$ is binomial, then
the fiber product $\W^{\lambda^1} \times_{\H_{k,g,1}} \W^{\lambda^2}$ --- minus its diagonal if $\lambda^1 = \lambda^2$ and minus a component picked out by a Serre duality relationship if $\lambda^1$ is the $k$-conjugate of $\lambda^2$ --- has a unique irreducible component dominating the base.

\subsection{\texorpdfstring{Cores with few \(k\)-core tableaux}{Cores with few k-tableaux}}

In the course of the argument, we will require a classification of shapes with a small number of fillings. Roughly speaking, we show that when $N(\lambda) = \#\mathcal{T}^{k}(\lambda)$ is small, either $|\lambda|$ is small or $\lambda$ or $\kconj{\lambda}$ is $(1^g)$.

\begin{lem}\label{lem:unique_removable}
Suppose that $A$ has a unique removable box, which occurs in residue $i$. If $A \smallsetminus g$ has a unique removable box, 
then $\fp(A) = (1^g)$ or $\kconj{(1^g)}$, depending on whether the unique removable box is in residue $i+1$ or $i-1$.
\end{lem}
\begin{proof}
Since $A$ has a unique removable box, $A \smallsetminus g$ can only have a removable box in residue $i-1$ or $i+1$ (indeed, if $A \smallsetminus g$ has a removable box in residue $\ell \neq i \pm 1$, then $A$ would have a removable box in residue $\ell$ too).
If $A \smallsetminus g$ has a unique removable box, then up to taking transposes, we may assume it is in residue $i+1$. 
Since residue $i-1$ is not removable in $A \smallsetminus g$, every boundary segment in residue $i-1$ must be vertical. We claim that all horizontal boundary segments of $\fc(\lambda)$ are in residue $i$. Indeed, if some other boundary segment is horizontal, then since residue $i-1$ is always vertical, we would have a (horizontal, vertical) occurring in residue not equal to $i$, which contradicts that $A$ has a unique removable box.
\end{proof}

\begin{lem}\label{lem:small_N}
    \begin{enumerate}
        \item \(N(\lambda) = 1\) if and only if \(\lambda = (1^g)\) or $\kconj{(1^g)}$.
        \item  If \(N(\lambda) = 2\), then \(\lambda = (2,2)\) or \((2, 1)\) (or \((2,1,1)\) if \(k=4\)).  
    \end{enumerate}
    In particular, if \(|\lambda| \geq 5\) and \(\lambda, \kconj{\lambda} \neq (1^g)\), then \(N(\lambda) \geq 3\).
\end{lem}
\begin{proof} (1) If $N(\lambda) = 1$, then $\lambda$ has a unique removable box $\mathsf{b}$ and $\lambda - \mathsf{b}$ also has a unique removable box. Hence, the result follows from Lemma \ref{lem:unique_removable}.

(2) We now assume that \(N(\lambda) = 2\).  Hence there is some \((k-1)\)-bounded partition \(\lambda'\) and an addable box \(\mathsf{b}\) such that \(\lambda' + \mathsf{b} \leq \lambda\), \(N(\lambda') = 1\), and \(N(\lambda' + \mathsf{b}) = 2\).
It suffices to show:
        \begin{enumerate}
            \item[(a)] If \(|\lambda| \leq 4\) and \(N(\lambda) = 2\), then \(\lambda = (2,2)\) or \((2,1)\), or $\lambda = (2,1,1)$ and $k = 4$.
            \item[(b)] If \(|\lambda| = 5\), then \(N(\lambda) \neq 2\).
            \item[(c)] If \(|\lambda'| \geq 5\) and \(N(\lambda') = 1\), then \(N(\lambda' + \mathsf{b})=1\) or \(N(\lambda' + \mathsf{b}) \geq 3\).
        \end{enumerate}
        Parts (a) and (b) are verified in the \href{https://github.com/ivogt161/monodromy}{GitHub Repository}.
    For part (c),  it suffices to prove that if \(\lambda' = (1^{g'})\) for \(g' \geq 5\) and \(\lambda' + \mathsf{b} \neq (1^{g'+1})\),
    then \(N(\lambda' + \mathsf{b}) \geq 3\).
     In this case, \(\lambda' + \mathsf{b} = (2, 1^{g'-1})\). Hence \(N(\lambda' + \mathsf{b}) \geq N((2, 1^4))\).  Once \(k \geq 7\), \(N((2, 1^4))\) is independent of \(k\), since then \((2, 1^4) = \mathfrak{c}((2, 1^4))\). When \(4 \leq k \leq 6\), we have \(N((2, 1^4)) = 4\) and when \(k \geq 7\), we have \(N((2, 1^4)) = 5\). \qedhere 
\end{proof}

\begin{lem}\label{lem:mins_3_boxes}
If \(|\lambda| \geq 9\) and neither \(\lambda\) nor \(\kconj{\lambda}\) has at least three \(1\)'s, then for any \(A \in \mathcal{T}^k(\lambda)\), we have \(N(\fp(A \smallsetminus \{g-2, g-1, g\})) \geq 3\).
\end{lem}
\begin{proof}
Suppose for contradiction that $|\lambda| \geq 9$, 
 neither \(\lambda\) nor \(\kconj{\lambda}\) has at least three \(1\)'s, but $N(\fp(A \smallsetminus \{g-2, g-1, g\})) \leq 2$.

If $N(\fp(A \smallsetminus \{g-2, g-1, g\})) = 2$, then $\lambda$ minus $3$ boxes is $(2,1,1)$ or $(2,2)$ or $(2,1)$ by Lemma~\ref{lem:small_N}, so $|\lambda| \leq 7$, yielding a contradiction.

If $N(\fp(A \smallsetminus \{g-2, g-1, g\})) = 1$, then by \cref{lem:small_N}, $\lambda$ minus three boxes is $(1^{g-3})$ or $\kconj{(1^{g-3})}$. Replacing $\lambda$
by $\kconj{\lambda}$, we may assume that $\lambda$ minus three boxes is $(1^{g-3})$. It follows that $\lambda$ has at least $(g-3)-3$ ones. 
However, if $\lambda$ does not have three ones, then $g - 3 - 3 \leq 2$, yielding a contradiction. 
\end{proof}

\begin{lem}\label{lem:al_hyp_N3}
    Suppose \(k=4\).
    If \(\lambda = (3, 2^a, 1^b)\) with \(a \geq 4\) even and \(b=0,2\), then for any \(A \in \mathcal{T}^4(\lambda)\), we have \(N(\fp(A \smallsetminus \{g-2, g-1, g\})) \geq 3\).
\end{lem}
\begin{proof}
    If \(N(\fp(A \smallsetminus \{g-2, g-1, g\})) \leq 2\), then since \(|\lambda| \geq 11\), we have \(\fp(A \smallsetminus \{g-2, g-1, g\}) = (1^{g-3})\) or \(\kconj{(1^{g-3})}\) by Lemma~\ref{lem:small_N}.  Both of these are impossible since \(a \geq 4\).
\end{proof}

\subsection{Almost binomial and almost hypercube shapes}

In the course of our inductive argument, we will need to pay special attention to shapes that can give rise to a binomial or hypercube shape after removing a single box.

\begin{definition}
A $(k-1)$-bounded partition $\lambda$ is \defi{almost binomial} if it is not binomial but has a removable box $\bb$ so that $\lambda - \bb$ is binomial. A $(k-1)$-bounded partition $\lambda$ is \defi{almost hypercube} if it is not hypercube but has a removable box $\bb$ so that $\lambda - \bb$ is hypercube.
\end{definition}

The following lemma classifies almost binomial $(k-1)$-bounded partitions.
\begin{lem} \label{lem:binom_classification}
A $(k-1)$-bounded partition is almost binomial if and only if it has the form $((k-1)^s, y+1, 2, 1^{r})$ where $1 \leq y < k-2$ and $r \neq -1 \pmod{k-1}$.    
\end{lem}
\begin{proof}
If $\lambda$ is almost binomial, then it must be obtained from a binomial $(k-1)$-bounded partition by adding a box. This box must be added in such a way that the result is not again binomial.
Thus, $\lambda$ must have the form $((k-1)^s, y+1, 2, 1^{r})$ so that the box $\mathsf{b}$ at the end of the $2$ row is removable. This box $\mathsf{b}$ is removable unless $\fc(\mathsf{b}) \in \mathfrak{c}(\lambda)$ has the same content as the bottom box. This occurs if and only if $r = -1 \pmod{k-1}$.
\end{proof}

The following lemma classifies almost hypercube $3$-bounded partitions.
\begin{lem}\label{lem:almost_hyp_shape}
The $3$-bounded partition $\lambda$ is almost hypercube if and only if $\lambda = (2^a, 1^3)$; or $\lambda = (3, 2^a,1^b)$ with $b =0, 2$ and $a$ is even.  The \(4\)-conjugate of \((2^a, 1^3 )\) is \((3, 2^a)\) if \(a\) is even and is \((3, 2^{a-1}, 1^2)\) if \(a\) is odd.
\end{lem}
\begin{proof}
A \(3\)-bounded partition is hypercube if and only if it has the form \((2^a, 1^b)\) where \(b=0, 1, 2\).  Hence an almost hypercube partition must either have the shape \((2^a, 1^3)\), or have shape \((3, 2^a, 1^b)\) for \(b \leq 2\) with the box $\mathsf{b}$ at the end of row \(1\) removable.  In the first case we are done, so assume that the shape is \((3, 2^a, 1^b)\) for \(b \leq 2\). In order for $\mathsf{b}$ to be removable, the content of $\fc(\mathsf{b})$ cannot equal the content of any corner below it.

The box $\fc(\mathsf{b})$ always has the same content as the box at the end of the row one below it (which may or may not be a corner).  If there is a corner in \(\fc(\lambda)\) in row \(2\), then the box $\mathsf{b}$ in row \(1\) is not removable.

As shown in the pictures below, if \(b=1\), then there is always a corner in row \(2\).  If \(b=0, 2\) there is a corner in row \(2\) if and only if \(a\) is odd.
\[
\begin{tikzpicture}
\node at (-5,2.5) {$b=1$};
\node at (0,2.5) {$b=0,2$};
\node at (5,2.5) {$b=0,2$};
\draw [thick,decorate,decoration={brace,amplitude=5pt}] (1,1)--(1,-.5);
\draw [thick,decorate,decoration={brace,amplitude=5pt}] (6,1.25)--(6,-.25);
\node at (1.9,.5){$a$ odd};
\node at (6.9,.5){$a$ even};
\node at (-5,0){\tableau{
&&&&{}&{}&\gsqr{}\\
&&{}&\gsqr{}\\
&{}&{}\\
{}&{}\\
{}
}};
\node at (0,0){
\tableau{
&&&&&{}&{}&\gsqr{}\\
&&&{}&\gsqr{}\\
&{}&{}\\
&{}&{}\\
\bwsqr{}\\
\bwsqr{}
}};
\node at (5,0){
\tableau{
&&&&&{}&{}&\gsqr{}\\
&&&{}&\gsqr{}\\
&&&{}&{}\\
&{}&{}\\
&{}&{}\\
\bwsqr{}\\
\bwsqr{}
}};
\end{tikzpicture}
\]

Finally, if \(b=0, 2\) and \(a\) is even, then the box at the end of row \(2\) (which is not a corner) is not equivalent to any of the lower corners. Hence, $\mathsf{b}$ is removable.

The formula for the \(4\)-conjugate of \(\lambda = (3, 2^a, 1^b)\) follows from the above description of the boxes in \(\fc(\lambda)\) with hook length less than \(4\).
\end{proof}

The following lemma shows that our different types of special shapes can only coincide when $\lambda$ is small.

\begin{lem}\label{lem:binom_and_hyp}
Suppose $k = 4$ and the following hold:
\begin{enumerate}
    \item\label{it:hy} $\lambda$ is hypercube or almost hypercube, and 
    \item\label{it:bi} $\lambda$ is also binomial or almost binomial.
\end{enumerate}
Then $\lambda = (2^a,1^b)$ with $a \leq 2$ and $b \leq 3$ or $(3,2^a,1^b)$ with $a = 0,2$ and $b = 0,2$.

In particular, if \(|\lambda| \geq 10\), then it cannot satisfy both~\eqref{it:hy} and \eqref{it:bi}.
\end{lem}

\begin{proof}
If $\lambda$ is hypercube, it has the form $(2^a, 1^b)$ with $b \leq 2$. In order for such a shape to be binomial or almost binomial, by Lemma \ref{lem:binom_classification}, we must have $a \leq 2$.

If $\lambda$ is almost hypercube, then by Lemma \ref{lem:almost_hyp_shape}, $\lambda$ has the form $(2^a, 1^3)$ or $(3, 2^a, 1^b)$ with $a$ even and $b = 0, 2$. In either case, in order for $\lambda$ to be binomial or almost binomial, by Lemma \ref{lem:binom_classification}, we must have $a \leq 2$.
\end{proof}

As we have already alluded to, the inductive step requires more care when
one of the shapes is almost binomial. The following lemma shows that, outside of some small cases, an almost binomial shape (or its $k$-conjugate) has at least three $1$'s. This structure will allow us to apply an alternative inductive lemma (Lemma \ref{baseremoval}) in this situation.

\begin{lem} \label{lem:one_works}
Suppose $\lambda$ is almost binomial and neither $\lambda$ nor \(\kconj{\lambda}\) has at least three $1$'s. Then $\lambda$ is contained in $(4,2,1,1)$.  

In particular, if $\lambda$ is almost binomial and \(|\lambda| \geq 9\), then either \(\lambda\) or \(\kconj{\lambda}\) has at least three \(1\)'s.
\end{lem}
\begin{proof}
Since $\lambda$ is almost binomial and has at most two $1$'s it has the form $((k-1)^s, y+1, 2, 1^r)$ with $r \leq 2$. If $k \geq 4$ and $s \neq 0$, then the $k$-conjugate of $\lambda$ has at least three $1$'s. Thus, $\lambda$ has the form $(y+1, 2, 1^r)$ with $r \leq 2$. 
If $y + 1 \geq 5$, then the $k$-conjugate also has at least three $1$'s. The only remaining cases are contained in $(4,2,1,1)$.
\end{proof}

\begin{lem}\label{lem:1s_hyp}
    If \(k=4\) and neither \(\lambda\) nor \(\kconj{\lambda}\) has at least three \(1\)'s, then \(\lambda\) is hypercube.
\end{lem}
\begin{proof}
If $\kconj{\lambda}$ does not have at least three $1$'s, then the largest part of $\lambda$ is $\leq 2$. So if $\lambda$ also does not have at least three $1$'s, then it is of the form $(2^a, 1^b)$ for $b \leq 2$, which is to say it is hypercube.
\end{proof}

If two shapes each have a unique removable box and become equal after removing that box, we would usually expect that the two shapes were equal to begin with. However, this can fail in the following special case, defined below. The lemmas that follow show that this is in fact the only case where this expectation fails.

\begin{definition}
We say that \(3\)-bounded partitions $\lambda^1$ and $\lambda^2$ are \defi{hypercube partners} if $\lambda^1$ and $\lambda^2$ are both hypercube, \(|\lambda^1| = |\lambda^2|\), but $\lambda^1 \neq \lambda^2$.
\end{definition}

\begin{remark}
Note that if $g$ is odd, then there is only one hypercube $3$-bounded partition, namely $(2^{(g-1)/2},1)$, which is not a splitting type. If $g$ is even, then all hypercube $3$-bounded partitions correspond to splitting types.
Thus, hypercube partners are precisely the $3$-bounded partitions associated to the pairs of splitting types listed in \eqref{g1} or \eqref{g2}.
\end{remark}

\begin{lem} \label{lem:partners}
Let $k = 4$.
Let $\lambda$ be a $3$-bounded partition. Suppose that
residues $i-1,i+1$ are removable in $\fc(\lambda)$ and residues $i$ and $i+2$ are addable. Furthermore suppose that when a box is added in either residue $i$ or $i+2$, the result has a unique removable box, i.e. is a splitting type. Then $\lambda = (2,\ldots, 2, 1)$, and $\fp(s_i\fc(\lambda))$ and $\fp(s_{i+2}\fc(\lambda))$ are hypercube partners.
\end{lem}
\begin{proof}
Observe that the boundary of $\mathfrak{c}((2,\ldots, 2, 1))$ is strictly alternating horizontal, vertical, horizontal, vertical, etc.\ and moreover, every $4$-core with strictly alternating boundary is achieved by varying the number of $2$'s. Thus, we aim to show that the boundary of $\mathfrak{c}(\lambda)$ is strictly alternating horizontal, vertical, horizontal, vertical, etc. It is clear that adding boxes in the two possible addable locations results in the shapes $(2,\ldots, 2,2)$ and $(2, \ldots, 2, 1, 1)$, which are hypercube partners.

Suppose for contradiction that the boundary of $\mathfrak{c}(\lambda)$ has two consecutive vertical edges or two consecutive horizontal edges. After replacing $\mathfrak{c}(\lambda)$ with its transpose, we may assume $\fc(\lambda)$ has two consecutive vertical edges. This means we have a segment which goes horizontal, vertical, vertical.
If the next segment were horizontal, then there would be an addable residue two away from a removable residue, which is a contradiction. So the boundary must proceed horizontal, vertical, vertical, vertical, which we abbreviate 
\textbf{h},v,v,v. (We will represent every $4$th edge in bold to help us keep track of the residues.)
Without loss of generality, say the residue of the removable box for this \textbf{h},v corner is in residue $i-1$.

The fact that the residue $i+1$ is removable means that eventually, we see either 
\[\ldots, \text{\textbf{h},{\color{red}v,v},v,\textbf{h},{\color{red} h,h},v,\textbf{h}}, \ldots\]
or
\[\ldots, \text{\textbf{h},{\color{red} v,v},v,\textbf{h},{\color{red} v,h},v,\textbf{h}}, \ldots\]
In the first case residue $i$ (whose edges are highlighted in red) is not addable, which is a contradiction. So we must be in the second case. 
\begin{center}
    \begin{tikzpicture}[scale=0.5]
        \draw[thick] (0,0) -- (1, 0);
        \draw[thick, color=red] (1,0) -- (1, 2);
        \draw[thick] (1,2) -- (1, 3);
        \draw[thick] (1,3) -- (2, 3);
        \draw[thick, color=red] (2, 3) -- (2, 4);
        \draw[thick, color=red] (2, 4) -- (3, 4);
        \draw[thick, color=red, dotted] (2, 3) -- (3, 3);
        \draw[thick, color=red, dotted] (3, 3) -- (3, 4);
        \draw[thick] (3, 4) -- (3, 5);
        \draw[thick] (3, 5) -- (4, 5);
    \end{tikzpicture}
\end{center}
Now consider adding a box in residue $i$. This changes any red {\color{red}v,h} to {\color{red}h,v}, so $s_i\mathfrak{c}(\lambda)$ has a portion of its boundary as follows:
\[\ldots, \text{\textbf{h},{\color{red} v,v},v,\textbf{h},{\color{red} h,v},v,\textbf{h}}, \ldots\]
From this, we see that residue $i$ and residue $i-1$ are both removable in $s_i\mathfrak{c}(\lambda)$, which is a contradiction.
\end{proof}

\begin{lem} \label{lem:hypercube_partners}
Suppose \(A_1 \neq A_2\) and \(A_1 \neq A_2^T\) and $\lambda^1$ and $\lambda^2$
both have a unique removable box. If $A_1 \smallsetminus g = A_2 \smallsetminus g$, then $k = 4$, and $\lambda^1$ and $\lambda^2$ are hypercube partners.
\end{lem}
\begin{proof}
For $m = 1, 2$, let $i_m = A_m[g]$ be the residue of $g$. Note that $i_1 \neq i_2$, as otherwise we would have $A_1 = A_2$.
Since $\lambda^m$ has a unique removable box, the removable boxes of $A_m \smallsetminus g$ are contained in $\{i_m-1,i_m+1\}$ (indeed if some other $\ell \neq i_m-1, i_m+1$ were removable in $A_m \smallsetminus g$, then $\ell$ would also be removable in $A_m$). Thus, the set of removable residues in $A_1 \smallsetminus g = A_2 \smallsetminus g$ is one of the following
\begin{enumerate}
    \item $\{i_1-1,i_1+1\} = \{i_2-1,i_2+1\}$
    \item $i_1 - 1 = i_2-1$
    \item $i_1+1 = i_2+1$ 
    \item $i_1 - 1 = i_2+1$
    \item $i_1 +1 = i_2 - 1$
\end{enumerate} 
If (1) holds and $k = 4$, then $i_1 = i_2 + 2$ and $i_1$ and $i_2$ are both addable. Then Lemma \ref{lem:partners} implies that $\lambda^1$ and $\lambda^2$ are hypercube partners, as desired.
If (1) holds and $k > 4$, then $i_1 = i_2$, which is impossible. Cases
(2) and (3) also imply $i_1 = i_2$ and so are not possible. 
To treat cases (4) and (5), 
assume without loss of generality, that $i_1 + 1 = i_2 - 1$. The fact that $A_1 \smallsetminus g$ has a unique removable box in residue $i_1+1$ implies $\fp(A_1) = (1^g)$ by Lemma \ref{lem:unique_removable}. Similarly, the fact that $A_2 \smallsetminus g$ has a unique removable box in residue $i_2 - 1$ implies $\fp(A_2) =\kconj{(1^g)}$. Now the fact that $A_1 \smallsetminus g = A_2 \smallsetminus g$ implies both are a single box. But then \(A_1 = A_2\) or \(A_1 = A_2^T\).
\end{proof}

\subsection{Moving and blocking corners}
In this section, we prove several lemmas about the existence of fillings for which
\[\tt_g \colonequals\mathsf{B}_{g-2}\mathsf{C}_{g-1}\]
acts trivially or non-trivially.
Note that at most one of 
$\mathsf{B}_{g-2}$ and
$\mathsf{C}_{g-1}$ acts non-trivially on any tableau. 
The operator $\tt_g$ has the effect of switching the residue class of $g$ and $g - 1$ when $g$ can be moved by either a braid or commutation.

\begin{lem} \label{movable}
Suppose $\Gamma$ is a $k$-core
with removable boxes in residues $i$ and $j$. Then, there exists a $k$-core tableau $E$ of shape $\Gamma$ so that
\begin{enumerate}
    \item $E[g] = j$
    \item $E[g-1] = i$
    \item If $j = i\pm 1$, then $E[g-2] = j$.
\end{enumerate}
The first $g-3$ entries of $E$ can be filled in any way. For any such filling, $(\tt_g E)[g] = i$ and $(\tt_gE)[g-1] = j$.
\end{lem}

\begin{proof}
First suppose $j \neq i \pm 1$. 
Since \(i\) and \(j\) are both removable residues in \(\Gamma\), residue $i$ is removable in $s_j \Gamma$.
Applying \cref{lem:backfill} twice, we
can thus construct a filling $E$ such that $E[g] = j$ and $E[g - 1] = i$ and the $g - 2$ subtableau can be filled in any way.
Since $j \neq i \pm 1$, we have that $\mathsf{C}_{g-1}$ acts non-trivially on $E$.

Now suppose $j = i \pm 1$.
Up to replacing \(\Gamma\) with its transpose, we may assume that $j = i+1$. As before, applying \cref{lem:backfill} twice, we can construct a filling \(E\) with $E[g] = j$ and $E[g-1]=i$. We claim that the residue
$j$ is again removable in $s_is_j\Gamma$.
Recall that in a $k$-core, once the boundary segments in a given residue class mod $k$ become horizontal, they remain horizontal.
Since the residue $i$ is removable in $\Gamma$, there exists a box of content $i$ bounded by a horizontal segment and then a vertical segment. We call the last such vertical segment to the right of a box of residue $i$ the $n$th boundary segment, colored in red below.
Since it is the last vertical segment, boundary segment $n+k$ is necessarily horizontal. The box above the $n+k$th segment has residue $i+1$. Since residue $i+1$ is removable, segment $n+1+k$ must be vertical. Hence, segment $n+1$ is also vertical.

\begin{center}
{\footnotesize
    \begin{tikzpicture}[scale=1]
        \draw[dashed] (0-10,1) -- (2-10,-1);
        \draw (2-10,-1) node[below right]{\(i\)};
        \draw[dashed] (0-10,2) -- (2-10,0);
        \draw (2-10,0) node[below right]{\(j\)};
        \draw[dashed] (2-10,6) -- (5-10,3);
        \draw (5-10,3) node[below right]{\(i\)};
        \draw[dashed] (3-10,6) -- (5-10,4);
        \draw (5-10,4) node[below right]{\(j\)};
       \draw[thick, color=green!50!black] (-10,0) -- (1-10,0);
        \draw[thick, color=red] (1-10,0) -- (1-10,1);
        \draw[thick, color=cyan!70!black] (1-10,1) -- (1-10,2);
        \draw[thick] (1-10,2) -- (1-10,3);
        \draw[thick] (1-10,3) -- (2-10,3);
        \draw[thick] (2-10,3) -- (2-10,5);
        \draw[thick, color=green!50!black] (2-10,5) -- (3-10,5);
        \draw[thick, color=red] (3-10,5) -- (4-10,5);
        \draw[thick, color=cyan] (4-10,5) -- (4-10,6);
        \draw (-9.5, 0) node[below]{{\color{green!50!black} \tiny \(n-1\)}};
        \draw (-9, 0.5) node[right]{{\color{red} \tiny \(n\)}};
        \draw (-9, 1.5) node[right]{{\color{cyan!70!black} \tiny \(n+1\)}};
        \draw (-7.5, 5) node[below]{{\color{green!50!black} \tiny \(n-1\)}};
        \draw (-7.5, 4.8) node[below]{{\color{green!50!black} \tiny \(+k\)}};
        \draw (-6.5, 5) node[below]{{\color{red} \tiny \(n+k\)}};
        \draw (-6, 5.5) node[right]{{\color{cyan!70!black} \tiny \(n+1+k\)}};
        \draw (0.5-10, 0.5) node{\(g-1\)};
        \draw (0.5-10, 1.5) node{\(g-2\)};
        \draw (3.5-10, 5.5) node{\(g\)};
        \draw (2.5-10, 5.5) node{\(g-1\)};

        \draw (-2, 3.5) node{\(\mathsf{B}_{g-2}\)};
        \draw[<->] (-3, 3) -- (-1, 3);
    
        \draw[thick, color=green!50!black] (0,0) -- (1,0);
        \draw[thick, color=red] (1,0) -- (1,1);
        \draw[thick, color=cyan!70!black] (1,1) -- (1,2);
        \draw[thick] (1,2) -- (1,3);
        \draw[thick] (1,3) -- (2,3);
        \draw[thick] (2,3) -- (2,5);
        \draw[thick, color=green!50!black] (2,5) -- (3,5);
        \draw[thick, color=red] (3,5) -- (4,5);
        \draw[thick, color=cyan!70!black] (4,5) -- (4,6);
        \draw (0.5, 0.5) node{\(g\)};
        \draw (0.5, 1.5) node{\(g-1\)};
        \draw (3.5, 5.5) node{\(g-1\)};
        \draw (2.5, 5.5) node{\(g-2\)};
        \draw[dashed] (0,1) -- (2,-1);
        \draw (2,-1) node[below right]{\(i\)};
        \draw[dashed] (0,2) -- (2,0);
        \draw (2,0) node[below right]{\(j\)};
        \draw[dashed] (2,6) -- (5,3);
        \draw (5,3) node[below right]{\(i\)};
        \draw[dashed] (3,6) -- (5,4);
        \draw (5,4) node[below right]{\(j\)};
    \end{tikzpicture}
    }
\end{center}

In \(s_is_j\Gamma\), the boundary segment \(n\) is now horizontal and \(n+1\) is still vertical.
Hence, $j$ is removable in $s_is_j\Gamma$.
\end{proof}

We now turn to lemmas about fillings that are fixed by $\tt_g$.

\begin{lem}\label{lem:Tg_fixed_3ones}
If $\lambda$ has at least three $1$'s, then the row filling $R_\lambda$ of $\fc(\lambda)$ is fixed by $\tt_g$.
\end{lem}
\begin{proof}
Recall that by Lemma \ref{rowfill}, $R_\lambda[n]$ is the content of $n$ in the superstandard tableau on $\lambda$. Hence, $R_\lambda[g-1] = R_\lambda[g] + 1$,
so $\mathsf{C}_{g-1}R_\lambda = R_\lambda$. Additionally, since $R_\lambda[g - 2] = R_\lambda[g] + 2 \neq R_\lambda[g]$, we have $\mathsf{B}_{g-2}R_\lambda = R_\lambda$.
\end{proof}

\begin{lem}\label{lem:row_filling_almost_hyp}
    Let \(\lambda = (3, 2^a, 1^b)\) with \(b = 0, 2\) and \(a \geq 2\). Then the row filling \(R_\lambda\) of $\fc(\lambda)$ is fixed by \(\tt_g\).
\end{lem}
\begin{proof}
Recall that by Lemma \ref{rowfill}, $R_\lambda[n] = T_\lambda[n]$, where $T_\lambda$ is the superstandard tableau of shape $\lambda$.
First suppose $b = 0$. Then, $R_\lambda[g-1] = R_\lambda[g] - 1$ so $\mathsf{C}_{g-1}R_\lambda = R_\lambda$. Moreover, $R_\lambda[g - 2] = R_\lambda[g] +1$, so $\mathsf{B}_{g-2}R_\lambda =R_\lambda$. Next suppose $b = 2$. Then $R_\lambda[g-1] = R_\lambda[g] + 1$ so $\mathsf{C}_{g-1}R_\lambda = R_\lambda$. Moreover, $R_\lambda[g-2] = R_\lambda[g] +3 \neq R_\lambda[g]$ since \(k \geq 4\), so $\mathsf{B}_{g-2}R_\lambda =R_\lambda$. 
\end{proof}

\begin{definition}
Suppose $\lambda$ has two removable boxes with residues $i$ and $j$. We say that residue $i$ is \defi{blockable by $j$} if one of the following holds:
\begin{enumerate}
\item $j \neq i \pm 1$ and either the boundary segment preceding some corner of residue $i$ in \(\fc(\lambda)\) is horizontal or the boundary segment after some corner of residue \(i\) in \(\fc(\lambda)\) is vertical.
\item $j = i + 1$ and the two boundary segments after some corner of residue $i$  in \(\fc(\lambda)\) are vertical.
\item $j = i - 1$ and the two boundary segments before some corner of residue $i$ in \(\fc(\lambda)\) are horizontal.
\end{enumerate}
\end{definition}

\begin{lem}\label{lem:blockable_fillings_exist}
Suppose $\lambda$ has removable boxes in residues $i \neq j$ and residue $i$ is blockable by $j$. Then there exists an $E \in \mathcal{T}^k(\lambda)$ such that $E[g] = i$ and
\begin{enumerate}
\item if $j \neq i \pm 1$, then $E[g-1] = i + 1$ or $i - 1$ and \(E[g-2] \neq i\).
\item if $j = i+1$, then $E[g-1] = i+1$ and $E[g-2] = i+2$
\item if $j = i-1$, then $E[g-1] = i-1$ and $E[g-2] = i-2$.
\end{enumerate}
Furthermore, $E\smallsetminus\{g-2, g-1, g\}$ can be filled in any way, and any such filling $E$ is fixed by $\tt_g$. 
\end{lem}
\begin{proof}
The existence of such a filling is guaranteed by the definition of blockable; in the first case, one could set \(E[g-2] = j\). Such a filling is clearly fixed by $\mathsf{C}_{g-1}$ since $E[g] = E[g-1] \pm 1$. It is also fixed by $\mathsf{B}_{g-2}$ because in each case, $E[g-2] \neq E[g]$.
\end{proof}

We now turn to studying which cores admit residues blockable by another.

\begin{lem}\label{lem:2_conseq_boundary}
If $|\lambda| \geq 4$ and $\lambda$ has $2$ or fewer removable boxes, then the boundary of $\mathfrak{c}(\lambda)$ has two consecutive horizontal edges or two consecutive vertical edges or \(\lambda\) is hypercube and \(|\lambda|\) is odd.
\end{lem}
\begin{proof}
We prove the contrapositive. Suppose the boundary of $\mathfrak{c}(\lambda)$ does not have two consecutive horizontal edges or two consecutive vertical edges and $\lambda$ is not hypercube with $|\lambda|$ odd. Then the boundary is made up of alternating horizontal and vertical edges. If this continues for six segments or more (read from the lower left: horizontal, vertical, horizontal, vertical, horizontal, vertical) then $\mathfrak{c}(\lambda)$ has at least three removable boxes. Indeed, if \(k \geq 5\), then these three corners have distinct contents modulo \(k\).
If $k = 4$, then such a shape would correspond to $\lambda$ being hypercube with $|\lambda|$ odd.
If the boundary has fewer alternating segments, then $|\lambda| = 1$ or $3$.
\end{proof}

\begin{lem} \label{lem:blockable_corner_exists}
Assume that \(\lambda\) is not hypercube with \(|\lambda|\) odd and that $|\lambda| \geq 4$.
If $\lambda$ has exactly two removable boxes, then at least one of them is blockable.
\end{lem}
\begin{proof}
Suppose that the removable boxes of $\lambda$ have residues $i$ and $j$.
\cref{lem:2_conseq_boundary} ensures that the boundary of $\mathfrak{c}(\lambda)$ has two consecutive horizontal edges or two consecutive vertical edges.
Thus, at least one of the corners of $\mathfrak{c}(\lambda)$ is preceded by a horizontal edge or succeeded by a vertical edge.  Hence if $j \neq i \pm 1$, then one of \(i\) or \(j\) is blockable by the other.

Now suppose $j = i \pm 1$. 
Without loss of generality, suppose $i$ is the residue of the box in the lower left of $\mathfrak{c}(\lambda)$.
Let $n$ be the last vertical segment occurring as part of a corner in residue $i$. We have that $n-1$ is horizontal. Since $i$ is the residue of the lower left corner, all segments of the boundary of the core in residue $n-1$ are horizontal.
Let the first horizontal boundary segment under a box of residue $j$ be the $m$th boundary segment.
Since \(j = i \pm 1\), we have \(m \equiv n-1 \pm 1\) mod \(k\).
If $j = i - 1$, then $m+1 \equiv n-1$ mod $k$, so the $m+1$st boundary segment is horizontal, contradicting that residue $j$ is removable.
It follows that $j = i + 1$ and so \(m \equiv n\) mod \(k\). 
Since $m$ is the first horizontal boundary segment in its residue class, we have that $m - k$ is the last vertical segment in its residue class, so $n = m - k$.
Finally, we claim that the sequence of $k+1$ boundary segments from $n$ through $m$
must proceed all vertical and then all horizontal, as otherwise $\lambda$ would have a third removable box. Since $k \geq 4$, we have $k+1 \geq 5$, so 
either there are at least three vertical segments in a row
or three horizontal segments in a row. This ensures that at least one of the two corners is blockable.
\end{proof}

\subsection{Inductive lemmas for removing a box}
We will prove transitivity of the $\bk_g$ action on viable pairs using an inductive argument that involves removing the largest symbol from a viable pair. In general, removing the largest symbol from a viable pair need not necessarily yield a smaller viable pair. The following lemmas show that we can move our pair by an element of $\bk_g$ so that removing the largest symbol yields a viable pair.

\begin{lemma} \label{lem:remove_viable}
Let $\lambda^1$ and $\lambda^2$ be $(k-1)$-bounded partitions of size $g\geq 5$ satisfying the following conditions:
\begin{enumerate}
\item at least one of $\lambda^1$ or $\lambda^2$ is not binomial or almost binomial
\item at least one of $\lambda^1$ or $\lambda^2$ is not hypercube or almost hypercube (note this also excludes the possibility of them being hypercube partners)
\end{enumerate}
For \(m=1,2\), let \(A_m\) be a \(k\)-core tableau on \(\fc(\lambda^m)\).  If $(A_1, A_2)$ is a viable pair, then there exists \(\beta \in \bk_g\) such that \((\beta A_1 \smallsetminus g, \beta A_2 \smallsetminus g)\) is viable.
\end{lemma}
\begin{proof}
Since at least one of \(A_1\) or \(A_2\) is not binomial or almost binomial, there is no way to remove a box from both and have both become binomial. Similarly, there is no way to remove a box from both and have both become hypercube. Thus, 
we can take $\beta$ to be the identity unless $A_1 \smallsetminus g = A_2 \smallsetminus g$ or $(A_1 \smallsetminus g)^T = A_2 \smallsetminus g$. 
If $A_1^T \smallsetminus g = (A_1 \smallsetminus g)^T = A_2 \smallsetminus g$, then, since the \(\bk_g\) action commutes with transpose, after replacing $A_1$ with its transpose, 
we can reduce to the case that $A_1 \smallsetminus g = A_2 \smallsetminus g$.

Now assume \(A_1 \smallsetminus g = A_2 \smallsetminus g\). Let $i_m = A_m[g]$ be the content of $g$ in $A_m$. Note that $i_1 \neq i_2$, as otherwise, the fact that $A_1 \smallsetminus g = A_2 \smallsetminus g$ would imply $A_1 = A_2$, contradicting that $(A_1, A_2)$ is viable.
If $A_1$ and $A_2$ both have a unique removable box, then Lemma \ref{lem:hypercube_partners} implies that $\lambda^1$ and $\lambda^2$ are hypercube partners, which is a contradiction. Therefore, we may assume that at least one of $A_1$ or $A_2$ has more than one removable box.

Without loss of generality, we may assume that $A_1$ has at least two removable boxes, in residues $i_1$ and $j_1$. 
By Lemma \ref{movable}, there exists
$E\in \mathcal{T}^k(\lambda^1)$ such that $E[g] = A_1[g] = i_1$ and $E[g-1] = j_1$ and, if $j_1 = i_1 \pm 1$, then $E[g-2] = i_1$. In particular, the shapes of \(A_1 \smallsetminus g\) and \(E \smallsetminus g\) agree.  Hence,
by the transitivity of the $\bk_{g-1}$ action, there exists $\alpha \in \bk_{g-1}$ such that $\alpha A_1 = E$.

We claim that $\beta = \tt_g \alpha$ satisfies the requirements of the lemma.
First, we check that \(\beta A_1 \smallsetminus g \neq (\beta A_2 \smallsetminus g)^T\).  Indeed, since \(\alpha \in \bk_{g-1}\) and \(A_1 \smallsetminus g = A_2 \smallsetminus g\), we must have that \(\beta A_1 \smallsetminus \{g-2, g-1, g\} = \beta A_2 \smallsetminus \{g-2, g-1, g\}\).  Since \(g \geq 5\), it is impossible for \(\beta A_1 \smallsetminus \{g-2, g-1, g\} = (\beta A_1 \smallsetminus \{g-2, g-1, g\})^T\).
Finally, we will show that $\beta A_1 \smallsetminus g$ is not the same shape as $\beta A_2 \smallsetminus g$, and hence the pair is viable.  Note that $j_1 = \beta A_1[g]$ and $i_1 = \beta A_1[g-1]$.

Let $j_2 = \beta A_2[g]$.  Let $c \in \tilde{S}_k$ be the affine symmetric group element corresponding to the shape of $A_1 \smallsetminus g$, which equals the shape of $A_2 \smallsetminus g$. Then the shape of $\beta A_1 \smallsetminus g$ corresponds to 
$s_{j_1} s_{i_1} c$ (take the common shape, add $i_1$ back, then remove $j_1$). Similarly, the shape of $\beta A_2 \smallsetminus g$ corresponds to $s_{j_2} s_{i_2} c$. If $s_{j_1} s_{i_1} \neq s_{j_2} s_{i_2}$, then we are done as $\beta A_1 \smallsetminus g$ and $\beta A_2 \smallsetminus g$ are different shapes. Now suppose for contradiction that $s_{j_1} s_{i_1} = s_{j_2} s_{i_2}$, and so $\beta A_1 \smallsetminus g$ and $\beta A_2 \smallsetminus g$ are the same shape.
Since $i_1 \neq j_1$, this quantity is not the identity, so $i_2 \neq j_2$. Moreover,
since $i_1 \neq i_2$, we must have $j_1 = i_2$ and $j_2 = i_1$ and \(j_m \neq i_m, i_m \pm 1\).

Because \(j_2 \neq i_2, i_2 \pm 1\) and $\beta A_2[g] = j_2$,
we see that $i_2$ is removable in $\beta A_2 \smallsetminus g$. 
Recall that we have assumed that this shape is the same as $\beta A_1 \smallsetminus g$, which we know has an addable box in residue $\beta A_1[g] = j_1$. This contradicts that $i_2 = j_1$.
\end{proof}

Next, we prove inductive lemmas for some viable pairs that are not necessarily covered by \cref{lem:remove_viable}.

\begin{lem}\label{lem:viable_almost_hyp}
  Let $k = 4$.  Suppose that \((A_1, A_2)\) is viable, \(\lambda^1 = (3, 2^a, 1^b)\) with \(a \geq 4\) even and \(b = 0,2\) is almost hypercube, and \(\lambda^2\) is binomial or hypercube or almost hypercube and suppose $A_1 = R_{\lambda^1}$ is the row filling. Then
$(A_1 \smallsetminus g, A_2 \smallsetminus g)$ is viable.
\end{lem}

\begin{proof}
    By our assumption that \(A_1\) is the row filling, the \(3\)-bounded partition of \(A_1 \smallsetminus g\) is \((3, 2^{a'}, 1)\) with \(a' = a-1\) or \(a\), depending on whether \(b=0, 2\).  Since \(a \geq 4\), this shape is not binomial.  It is also not hypercube.
If \(\lambda^2\) is binomial, then \(A_2 \smallsetminus g\) is also binomial, so \(A_1 \smallsetminus g\neq A_2 \smallsetminus g\) and \(A_1 \smallsetminus g\neq (A_2 \smallsetminus g)^T\).
If $\lambda^2$ is hypercube, $A_2 \smallsetminus g$ is also hypercube, so 
\(A_1 \smallsetminus g \neq A_2 \smallsetminus g\) and \(A_1 \smallsetminus g \neq (A_2 \smallsetminus g)^T\).
Finally, assume that \(\lambda^2\) is almost hypercube, and \((A_1 \smallsetminus g, A_2 \smallsetminus g)\) is not viable.  Replacing \(A_2\) by \(A_2^T\), we may assume that \(A_1 \smallsetminus g = A_2 \smallsetminus g\).  This implies that \(\fp(A_2\smallsetminus g) = (3, 2^{a'}, 1)\).  The only almost hypercube partition obtained by adding a box to this is \((3, 2^a, 1^b)\).  Hence \(A_1 = A_2\), which is a contradiction.
\end{proof}

\begin{lem} \label{baseremoval}
Let $(A_1, A_2)$ be a viable pair for $(\lambda^1, \lambda^2)$. 
Suppose that $\lambda^1$ has at least three $1$'s and that one of the following holds:
\begin{enumerate}
    \item\label{it:binom_hyp} \(\lambda^1\) is binomial and $\lambda^2$ is hypercube and $g \geq 11$;
    \item\label{it:not} $\lambda^1$ is neither binomial, hypercube, nor almost hypercube.
\end{enumerate} 
Then,
there exists $\beta \in \bk_g$ such that $\beta A_1$ is the row filling and
$(\beta A_1 \smallsetminus g, \beta A_2 \smallsetminus g)$ is viable.
\end{lem}
\begin{proof}
By transitivity of the $\bk_g$ action, there exists \(\alpha \in \bk_g\) such that $\alpha A_1$ is the row filling (which always has $g$ in the lower left corner).  
First assume that \(\lambda^1\) is binomial and \(\lambda^2\) is hypercube. We claim that $(\alpha A_1 \smallsetminus g, \alpha A_2 \smallsetminus g)$ is viable. Since \(\alpha A_1\) is the row filling, \(\alpha A_1 \smallsetminus g\) is still binomial.  Additionally, \(\alpha A_2 \smallsetminus g\) is hypercube.  Since \(g-1 \geq 10\), the shapes of \(\alpha A_1 \smallsetminus g\) and \(\alpha A_2 \smallsetminus g\) cannot be equal or transpose by Lemma~\ref{lem:binom_and_hyp}.  Hence at most one is binomial and at most one is hypercube and $(\alpha A_1 \smallsetminus g, \alpha A_2 \smallsetminus g)$ is viable.

Next assume that \(\lambda^1\) is not binomial or hypercube or almost hypercube. If $(\alpha A_1 \smallsetminus g, \alpha A_2 \smallsetminus g)$ is viable, then we are done.
Otherwise, because $\alpha A_1$ is nonbinomial and has the row filling and \(\lambda^1\) has at least three $1$'s, $\alpha A_1 \smallsetminus g$ is also nonbinomial. Because \(\lambda^1\) is not almost hypercube, $\alpha A_1 \smallsetminus g$ is nonhypercube.  Hence, it must be the case that 
$\alpha A_1 \smallsetminus g = \alpha A_2 \smallsetminus g$ or $\alpha A_1 \smallsetminus g = (\alpha A_2 \smallsetminus g)^T$. The second case will follow from the first after replacing $\alpha A_2$ by $(\alpha A_2)^T$.

Suppose that $\alpha A_1 \smallsetminus g = \alpha A_2 \smallsetminus g$.
This means $\alpha A_1[g] \neq \alpha A_2[g]$, since \(\alpha A_1 \neq \alpha A_2\).
Our goal is to show that \(\tt_g\alpha A_2 \neq \alpha A_2\), which implies that 
\begin{equation}\label{eq:applybeta}
    \tt_g\alpha A_2 \smallsetminus g \neq \alpha A_2 \smallsetminus g = \alpha A_1 \smallsetminus g = \tt_g \alpha A_1 \smallsetminus g,
\end{equation}
where the last equality is by Lemma~\ref{lem:Tg_fixed_3ones}.  We claim that this shows that we can take $\beta = \tt_g \alpha$.  Indeed, it is still the case that \(\beta A_1 \smallsetminus g\) cannot be binomial or hypercube.  So if \((\beta A_1 \smallsetminus g, \beta A_2 \smallsetminus g)\) is not viable, then either \(\beta A_1 \smallsetminus g = \beta A_2 \smallsetminus g\), or \(\beta A_1 \smallsetminus g = (\beta A_2 \smallsetminus g)^T\).  The first of these is impossible by~\eqref{eq:applybeta}.  The second is impossible since \(\beta A_1 \smallsetminus \{g-2, g-1, g\} = \beta A_2 \smallsetminus \{g-2, g-1, g\}\) and the hypothesis that \(\lambda^1\) is not binomial and has at least three \(1\)s implies that \(g \geq 5\).

If $\alpha A_2[g] \neq \alpha A_2[g - 1] \pm 1$, then positions $g$ and $g - 1$ can commute, so \(\tt_g\) acts nontrivially on \(\alpha A_2\) as desired. 
Now suppose that $\alpha A_2[g] = \alpha A_2[g - 1] \pm 1$.
Since $\alpha A_2[g] \neq \alpha A_1[g]$, and \(\alpha A_1[g] = \alpha A_1[g-1] - 1\) (since \(\alpha A_1\) is the row filling and \(\lambda^1\) has at least three \(1\)'s), we must have $\alpha A_2[g] = \alpha A_2[g - 1] + 1$.
We have \[\alpha A_2[g] = \alpha A_2[g-1] + 1 = \alpha A_1[g - 1] + 1 = \alpha A_1[g-2] = \alpha A_2[g-2],\]
where the third equality is because $\alpha A_1 \smallsetminus g = \alpha A_2 \smallsetminus g$ is the row filling and \(\lambda^1\) has at least three \(1\)'s.
Thus, $g - 2, g -1$ and $g$ can braid in $\alpha A_2$, so again \(\tt_g\) acts nontrivially.
\end{proof}

\subsection{Base cases}

\begin{lem}\label{lem:small_base_case}
    \(\bk_g\) acts transitively on viable pairs when 
    \[|\lambda^1| = |\lambda^2| \leq \begin{cases} 10 & : k=4 \\ 8 & : k \geq 5.\end{cases}\]
\end{lem}
\begin{proof}
    Since a partition \(\lambda\) with at most \(8\) boxes is automatically \((k-1)\)-bounded for \(k \geq 9\) and \(\fc(\lambda) = \lambda\) is independent of \(k\), it suffices to check this for all \(k \leq 9\).
    This is verified in the \href{https://github.com/ivogt161/monodromy}{GitHub Repository}.
\end{proof}

\subsection{\texorpdfstring{Inductive argument for \(2\)-transitivity}{Inductive argument for 2-transitivity}}

\begin{theorem}\label{thm:two_transitive}
The action of \(\bk_g\) on viable pairs of tableaux is transitive.
\end{theorem}
\begin{proof}
If $|\lambda^1| = |\lambda^2| \leq 8$ (or \(10\) if \(k=4\)), 
then this follows from Lemma~\ref{lem:small_base_case}.  We therefore assume that $|\lambda^1| = |\lambda^2| \geq 9$ (or \(11\) if \(k=4\)).

By possibly exchanging \(\lambda^1\) and \(\lambda^2\), we may assume that
\begin{enumerate}
    \item \label{A1} \(\lambda^1\) is not hypercube; 
    \item \label{A2} If \(\lambda^1\) is binomial, then \(\lambda^2\) is hypercube (hence, if \(k \geq 5\), then \(\lambda^1\) is never binomial);
    \item \label{A3} If \(\lambda^1\) is almost hypercube, then \(\lambda^2\) is binomial or hypercube or almost hypercube.
\end{enumerate}

Observe that the $\bk_g$ action commutes with the operation of $k$-conjugation. Moreover viability is preserved by replacing either member of the pair by its transpose. 
Thus, the action of $\bk_g$ on viable pairs for $(\lambda^1, \lambda^2)$ is transitive if and only if it is transitive on the viable pairs for $(\kconj{(\lambda^1)}, \lambda^2)$. 
By possibly replacing  \(\lambda^1\) by \(\kconj{(\lambda^1)}\), we may assume that
\begin{enumerate}
\addtocounter{enumi}{3}
    \item \label{A4} if \(\lambda^1\) is almost hypercube, then \(\lambda^1 = (3, 2^a, 1^b)\) for \(a\) even and \(b = 0, 2\). Note that since \(|\lambda^1| \geq 11\), we have \(a \geq 4\).
    \item \label{A5} if \(\lambda^1\) is not almost hypercube, then either \(\lambda^1\) has at least three \(1\)'s, or neither \(\lambda^1\) nor \(\kconj{(\lambda^1)}\) has at least three \(1\)'s.
\end{enumerate}

Let \((A_1, A_2)\) and \((B_1, B_2)\) be viable pairs of \(k\)-core tableaux corresponding to \((k-1)\)-bounded partitions \((\lambda^1, \lambda^2)\).

First we will apply an element of \(\bk_g\) to assume from the start that both pairs remain viable after removing \(g\), as we now explain. 
The choice of which inductive lemma we use depends on $k$ and the shape of $\lambda^1$:
\begin{enumerate}[label=(\alph*), ref=(\alph*)]
    \item\label{it:three_1s} If $\lambda^1$ has at least three $1$'s, then we claim we can apply Lemma \ref{baseremoval} to find \(\alpha, \beta \in \bk_g \) such that $(\alpha A_1 \smallsetminus g, \alpha A_2 \smallsetminus g) $ 
    and $(\beta B_1 \smallsetminus g, \beta B_2 \smallsetminus g) $
    are viable
    and $\alpha A_1$ and $\beta B_1$ are the row filling.
   Indeed, if $k = 4$ and $\lambda^1$ is binomial, then by \eqref{A2} $\lambda^2$ is hypercube and so Lemma \ref{baseremoval}\eqref{it:binom_hyp} applies.
   Now suppose $k = 4$ and $\lambda^1$ is not binomial. Since a hypercube partition never has at least three \(1\)'s, $\lambda^1$ is also not hypercube. Finally $\lambda^1$ cannot be almost hypercube and have at least three \(1\)'s by \eqref{A4}. Hence, Lemma \ref{baseremoval}\eqref{it:not} applies. Finally, if $k \geq 5$, then by \eqref{A2} $\lambda^1$ is never binomial and so Lemma \ref{baseremoval}\eqref{it:not} applies.
    \item\label{it:al_hyp} If $k = 4$ and $\lambda^1$ does not have three $1$'s, then by transitivity of the \(\bk_g\) action, we can find \(\alpha, \beta \in \bk_g \) such that $\alpha A_1$ and $\beta B_1$ are the row filling.
    We claim that we can apply Lemma \ref{lem:viable_almost_hyp} to guarantee that
    $(\alpha A_1 \smallsetminus g, \alpha A_2 \smallsetminus g) $ 
    and $(\beta B_1 \smallsetminus g, \beta B_2 \smallsetminus g) $
    are viable. Indeed, if $\lambda^1$ is almost hypercube, then the assumptions \eqref{A3} and \eqref{A4} ensure that the lemma applies. 
    If $\lambda^1$ is not almost hypercube and neither $\lambda^1$ nor $\kconj{(\lambda^1)}$ has at least three $1$'s then
    Lemma \ref{lem:1s_hyp} implies that $\lambda^1$ is hypercube, contradicting \eqref{A1}. Therefore, \eqref{A5} implies that $\lambda^1$ has at least three $1$'s.
    \item\label{it:k5} If $k \geq 5$ and $\lambda^1$ does not have three $1$'s, then we claim we can apply Lemma \ref{lem:remove_viable} to find 
\(\alpha, \beta \in \bk_g \) such that $(\alpha A_1 \smallsetminus g, \alpha A_2 \smallsetminus g) $ 
    and $(\beta B_1 \smallsetminus g, \beta B_2 \smallsetminus g) $
    are viable. Indeed, by \eqref{A2}, $\lambda^1$ is not binomial. 
Furthermore, by Lemma \ref{lem:one_works}, the fact that $|\lambda^1| \geq 9$, and \eqref{A5}, $\lambda^1$ is not almost binomial.
\end{enumerate}

To simplify notation in all cases, we will replace \(A_m\) by \(\alpha A_m\) and \(B_m\) by \(\beta B_m\) for \(m=1,2\).
Note that when \(k=4\), the above choices imply that \(A_1 = B_1\) is the row filling.

Suppose first that \(g\) appears in the same position in \( A_1\) and \( B_1\)  and also that \(g\) appears in the same position in \( A_2\) and \(B_2\).  By induction, there exists an element \(\gamma \in \bk_{g-1}\) such that 
\[(\gamma ( A_1 \smallsetminus g), \gamma ( A_2 \smallsetminus g)) = ( B_1 \smallsetminus g,  B_2 \smallsetminus g).\]
Using the inclusion \(\bk_{g-1} \hookrightarrow \bk_g\) (as elements not involving \(g\)), this is the desired element taking \((A_1, A_2)\) to \((B_1, B_2)\).

We now show that we can find elements \(\sigma, \tau \in \bk_{g}\) such that
\begin{enumerate}[label=(\roman*), ref=(\roman*)]
\item \label{t1} \(\sigma A_1\) and \(\tau  B_1\) have \(g\) in the same position and \(\sigma A_2\) and \(\tau B_2\) have \(g\) in the same position, and
\item \label{t2} \((\sigma A_1 \smallsetminus g, \sigma A_2 \smallsetminus g)\) and \((\tau B_1 \smallsetminus g, \tau B_2 \smallsetminus g)\) are both viable.
\end{enumerate}

\textbf{If $\lambda^2$ is hypercube:}
First we find $\sigma, \tau$ satisfying \ref{t1} and \ref{t2} in the case when $\lambda^2$ is hypercube.
In this case, $A_1$ and $B_1$ are both the row filling.
When \(g\) is even, \(\lambda^2\) has a unique removable box, and when \(g\) is odd, it has exactly \(2\) removable boxes.  Furthermore, the two removable boxes \textit{must} be filled with \(g-1\) and \(g\) (removing either one yields the two hypercube partners of size \(g-1\)).
If $g$ is already in the same position in $A_2$ and $B_2$, we take $\sigma = \tau = \mathrm{id}$ and we are done. If $g$ is not in the same position in $A_2$ and $B_2$, we take $\sigma = \mathsf{T}_g$ and $\tau = \mathrm{id}$.
Then $(\mathsf{T}_gA_2)[g] = A_2[g-1] = B_2[g]$. 
Since $\lambda^1$ is not hypercube, Lemma \ref{lem:1s_hyp}, together with \eqref{A4} and \eqref{A5}, implies that either $\lambda^1$ has at least three $1$'s or is almost hypercube.
If $\lambda^1$ has at least three $1$'s, then by Lemma \ref{lem:Tg_fixed_3ones}, we have $\mathsf{T}_g A_1 = A_1$. If $\lambda^1$ is almost hypercube, then Lemma \ref{lem:row_filling_almost_hyp} shows that $\mathsf{T}_g A_1 = A_1$. 
In any case $(\mathsf{T}_gA_1)[g] = A_1[g] = B_1[g]$, so \ref{t1} is satisfied. Next, if $\lambda^1$ is almost hypercube, then \ref{t2} is satisfied by Lemma \ref{lem:viable_almost_hyp}. Finally, if $\lambda^1$ is not almost hypercube, then $\sigma A_1 \smallsetminus g$ is not hypercube. Meanwhile, $\sigma A_2 \smallsetminus g$ is hypercube. Thus, $\sigma A_1 \smallsetminus g$ and $\sigma A_2 \smallsetminus g$ cannot be equal or transpose.
Since $\sigma A_2 \smallsetminus g$ is hypercube and $|\lambda^2| - 1 \geq 10$,  Lemma \ref{lem:binom_and_hyp} implies that $\sigma A_2 \smallsetminus g$ is not binomial.  Hence, $(\sigma A_1 \smallsetminus g, \sigma A_2 \smallsetminus g)$  is viable.

\medskip
\textbf{If $\lambda^2$ is not hypercube:}
In this case, we define intermediate tableaux \(E_1, F_1\in \mathcal{T}^k(\lambda^1)\) and \(E_2, F_2\in \mathcal{T}^k(\lambda^2)\) such that \((\tt_gE_m)[g] = (\tt_gF_m)[g]\).  This depends only on the positions of \(g\), \(g-1\), and possibly \(g-2\).  By \cref{lem:backfill}, the \((g-3)\)-subcores of \(E_m\) and \(F_m\) can be chosen to have arbitrary fillings; we will specify these fillings after specifying the positions of \(g\), \(g-1\) and \(g-2\).  In all of these cases, \(A_m[g] = E_m[g]\) and \(B_m[g] = F_m[g]\) and $(E_1 \smallsetminus g, E_2 \smallsetminus g)$ and $(F_1 \smallsetminus g, F_2 \smallsetminus g)$ are viable.

\medskip
\textit{Roadmap:}
\begin{center}
\begin{tikzcd}
(A_1,A_2) \arrow[d, swap, color=red, "\mu"] \arrow[dd, bend right = 60, swap, "\sigma"] & (B_1, B_2) \arrow[d, color=red, "\nu"] \arrow[dd, bend left = 60, "\tau"] \\
(E_1, E_2)  \arrow{d}[swap]{\tt_g} & (F_1, F_2) \arrow{d}{\tt_g} \\
(\tt_g E_1, \tt_g E_2) \arrow[r, color=red, "\gamma"] & (\tt_g F_1, \tt_g F_2)
\end{tikzcd}
\end{center}
The red arrows will use the inductive hypothesis, so we want to have $g$ in the same place in the source and target and that when $g$ is removed the pairs are viable.

If \(\lambda^1\) either has at least three \(1\)'s or is almost hypercube (cases~\ref{it:three_1s} and~\ref{it:al_hyp}), then both \(A_1\) and \(B_1\) are the row filling and \(A_1[g] = B_1[g]\).  In this case, let \(E_1 =  A_1\) and \(F_1 =  B_1\).  Since we assumed that \(E_1\) and \(F_1\) are the row filling, they are both fixed by \(\tt_g\) (by Lemmas~\ref{lem:Tg_fixed_3ones} and~\ref{lem:row_filling_almost_hyp}).  Otherwise, for \(\lambda^1\) in case~\ref{it:k5} and for \(\lambda^2\) not hypercube, we make the following specifications of the last few entries:

\begin{itemize}
    \item If \(\lambda^m\) has a unique removable box, then we let \(E_m[g] = F_m[g] = A_m[g] = B_m[g]\).  Since the unique removable box must be filled with \(g\), \(E_m\) and \(F_m\) are fixed by \(\tt_{g}\).
    \item If \(\lambda^m\) has exactly \(2\) removable boxes:
    \begin{itemize}
        \item[\(\circ\)] If \(A_m[g] = B_m[g]\) and the corner of \(g\) is blockable in \(\lambda^m\), by \cref{lem:blockable_fillings_exist}, there exist fillings \(E_m\) and \(F_m\) of \(\lambda^m\) such that \(E_m[g] = F_m[g] = A_m[g] = B_m[g]\) and both \(E_m\) and \(F_m\) are fixed by \(\tt_{g}\).
        \item[\(\circ\)]  If \(A_m[g] = B_m[g]\) and the corner of \(g\) is not blockable in \(\lambda^m\), let \(j_m = A_m[g] = B_m[g]\) and let \(i_m\) be the other removable corner which we assume exists.  By \cref{movable}, there exist fillings \(E_m\) and \(F_m\) such that \(E_m[g] = F_m[g] = j_m\), and \(E_m[g-1] = F_m[g-1] = i_m\), and \(E_m[g-2] = F_m[g-2] = j_m\) if \(j_m = i_m \pm 1\).  Then \(\tt_g(E_m)[g] = \tt_g(F_m)[g] = i_m\).
        \item[\(\circ\)] If \(A_m[g] \neq B_m[g]\), then by \cref{lem:blockable_corner_exists},  the corner of \(g\) is blockable in one of \(A_m\) or \(B_m\) since \(\lambda^m\) is not hypercube by assumption. Without loss of generality, assume that it is blockable in \(A_m\).  Then we let \(E_m\) be a filling guaranteed by \cref{lem:blockable_fillings_exist} that is fixed by \(\tt_{g}\).  Let \(F_m\) be a filling of \(\lambda^m\) guaranteed by \cref{movable} with \(F_m[g] = B_m[g]\) and \(F_m[g-1] = A_m[g] = E_m[g]\) (the other removable box) and \(F_m[g-2] = B_m[g]\) if \(B_m[g] \equiv A_m[g] \pm 1\).  Then \((\tt_{g}F_m)[g] = F_m[g-1] = E_m[g] = \tt_g E_m[g]\).
    \end{itemize} 
    
    \item If \(\lambda^m\) has at least \(3\) removable boxes:  Let \(A_m[g] = i_m\) and let \(B_m[g] = j_m\).
    By our assumption that \(\lambda^m\) has at least \(3\) removable boxes, there exists a removable box of \(\lambda^m\) that is not filled by \(g\) in either \(A_m\) or \(B_m\); let \(\ell_m\) be the content of this box in the core \(\mathfrak{c}(\lambda^m)\).
    By \cref{movable} applied to \(\lambda^m\) there is a filling \(E_m\) of \(\fc(\lambda^m)\) with \(E_m[g] = i_m\), \(E_m[g-1] = \ell_m\) and if \(i_m \equiv \ell_m \pm 1\) then \(E_m[g-2] = i_m\).  Similarly, by \cref{movable}, there is a filling \(F_m\) of \(\fc(\lambda^m)\) with \(F_m[g] = j_m\), \(F_m[g-1] = \ell_m\) and if \(j_m \equiv \ell_m \pm 1\) then \(F_m[g-2] = j_m\). 
    Then \(\tt_g(E_m)[g] = \tt_g(F_m)[g] = \ell_m\).
\end{itemize}

Now we must check that \((E_1 \smallsetminus g, E_2 \smallsetminus g)\) and \((\tt_g(E_1) \smallsetminus g, \tt_g(E_2) \smallsetminus g)\) are viable pairs (and similarly for \(E_m\) replaced by \(F_m\)).  First we establish that they are not both binomial or both hypercube.  If \(E_1 \smallsetminus g\) or \(\tt_g(E_1) \smallsetminus g\) is binomial, then \(\lambda^1\) is almost binomial (since by assumption~\eqref{A2} it cannot be binomial since \(\lambda^2\) is not hypercube).  Furthermore, by Lemma~\ref{lem:binom_and_hyp}, it cannot also be almost hypercube since \(|\lambda^1| \geq 11\) when \(k=4\).  Hence it has at least three \(1\)'s by assumption~\eqref{A5} and Lemma~\ref{lem:one_works}.  In this case, we arranged \(E_1\) to be the row filling, so  \(E_1 \smallsetminus g = \tt_g(E_1) \smallsetminus g\) is not binomial.  If \(E_1 \smallsetminus g\) or \(\tt_g(E_1) \smallsetminus g\) is hypercube, then \(\lambda^1\) is almost hypercube.  If \(\lambda^1=(3, 2^a, 1^b)\) is almost hypercube, then by assumption \(E_1\) is the row filling and \(\tt_g(E_1) = E_1\).  Hence \(E_1 \smallsetminus g = \tt_g(E_1) \smallsetminus g\) is not hypercube.
The same argument applies with \(E_m\) replaced by \(F_m\).

To show that $(E_1 \smallsetminus g, E_2 \smallsetminus g)$ and $(\tt_g(E_1) \smallsetminus g, \tt_g(E_2) \smallsetminus g)$ are both viable, it remains to show that the given pairs of fillings are not equal and not transpose.  Similarly with \(E_m\) replaced by \(F_m\).

If \(\lambda^1\) has at least three \(1\)'s, then  \(N(\fp(E_1 \smallsetminus \{g-2, g-1, g\})) \geq 3\) by Lemma~\ref{lem:small_N}, since \(|\lambda^1| \geq 9\) and \((1^{g})\) and $\kconj{(1^g)}$ are both binomial and \(\lambda^1\) is not binomial since \(\lambda^2\) is not hypercube (assumption~\eqref{A2}).  
Similarly \(N(\fp(F_1 \smallsetminus \{g-2, g-1, g\})) \geq 3\).

Otherwise, if \(\lambda^1\) does not have at least three \(1\)'s, then either neither does \(\kconj{(\lambda^1)}\) or \(\lambda^1 = (3, 2^a, 1^b)\) with \(a \geq 4\) even and \(b=0,2\) by assumptions~\eqref{A4} and \eqref{A5}.  In both cases, we have that
  \(N(\fp(E_1 \smallsetminus \{g, g-1, g-2\})) \geq 3\) by \cref{lem:mins_3_boxes} (since \(|\lambda^1| \geq 9\)) and Lemma~\ref{lem:al_hyp_N3}.  Similarly \(N(\fp(F_1 \smallsetminus \{g-2, g-1, g\})) \geq 3\).  

Therefore, in the case \(\fp(E_1 \smallsetminus \{g-2, g-1, g\}) = \fp(E_2 \smallsetminus \{g-2, g-1, g\})\), for any filling of \(\fp(E_1 \smallsetminus \{g-2, g-1, g\})\), there exists a filling of \(\fp(E_2 \smallsetminus \{g-2, g-1, g\})\) which is not equal to it.  Similarly in the case the shapes are transposes. 

By appropriately choosing the filling of the \((g-3)\)-subcores in \(E_2\) and \(F_2\) we may therefore assume that \(E_1 \smallsetminus \{g, g-1, g-2\} \neq E_2 \smallsetminus \{g, g-1, g-2\}\)  and \(E_1 \smallsetminus \{g, g-1, g-2\} \neq (E_2 \smallsetminus \{g, g-1, g-2\})^T\) and \(F_1 \smallsetminus \{g, g-1, g-2\} \neq F_2 \smallsetminus \{g, g-1, g-2\}\)  and \(F_1 \smallsetminus \{g, g-1, g-2\} \neq (F_2 \smallsetminus \{g, g-1, g-2\})^T\). 
Since adding boxes preserves the fact that the fillings are not equal and not transposes, we conclude that $(E_1 \smallsetminus g, E_2 \smallsetminus g)$, \((\tt_g(E_1) \smallsetminus g, \tt_g(E_2) \smallsetminus g)\), $(F_1 \smallsetminus g, F_2 \smallsetminus g)$, and \((\tt_g(F_1) \smallsetminus g, \tt_g(F_2) \smallsetminus g)\) are all viable.

By induction, there exist elements \(\mu, \nu\in \bk_{g-1}\) such that 
\[\mu (A_1 \smallsetminus g) = E_1 \smallsetminus g, \qquad \mu(A_2 \smallsetminus g) = E_2 \smallsetminus g, \qquad \nu(B_1 \smallsetminus g) = F_1 \smallsetminus g, \qquad \nu(B_2 \smallsetminus g) = F_2 \smallsetminus g.\]
Since we also have \(A_m[g] = E_m[g]\) and \(B_m[g] = F_m[g]\), we conclude that (under the inclusion \(\bk_{g-1} \hookrightarrow \bk_g\)):
\(\mu A_1 = E_1\), \(\mu A_2 = E_2\), \(\nu B_1 = F_1\), and \(\nu B_2 = F_2\). 
We claim that
\[\sigma = \tt_g\mu, \qquad \tau = \tt_g\nu\]
satisfy our desired properties \ref{t1} and \ref{t2}. Indeed, \ref{t1} follows from the construction of \(E_m\) and \(F_m\), which guaranteed that \(\tt_gE_m[g] = \tt_gF_m[g]\).  We showed above viability of \((\tt_g(E_1) \smallsetminus g, \tt_g(E_2) \smallsetminus g)\) and \((\tt_g(F_1) \smallsetminus g, \tt_g(F_2) \smallsetminus g)\), which shows \ref{t2}.
\end{proof}

\begin{corollary} \label{cor:c_2transitive}
If \(\lambda\) is not binomial or hypercube, and $\lambda \neq \kconj{\lambda}$, then the image of $\c(\lambda) \subset \m(\lambda) \to S_{N(\lambda)}$ is a $2$-transitive subgroup.
\end{corollary}
\begin{proof}
    Since \(\lambda\) is not binomial or hypercube and $\lambda \neq \kconj{\lambda}$, any pair of distinct \(k\)-core tableaux on \(\fc(\lambda)\) is automatically viable.  The result therefore follows from \cref{thm:two_transitive} in the case \(\lambda^1 = \lambda^2 = \lambda\).
\end{proof}

Now suppose $\lambda = \kconj{\lambda}$. Because $(\alpha A)^T = \alpha(A^T)$ for any $\alpha \in \c(\lambda)$, there is a well-defined group homomorphism $\c(\lambda) \to S_{N(\lambda)/2}$ defined by sending $\alpha$ to the corresponding permutation on the set of transposed pairs of tableaux on $\fc(\lambda)$.

\begin{corollary} \label{cor:pair_2transitive}
Suppose that \(\lambda\) is neither binomial nor hypercube, and that $\lambda = \kconj{\lambda}$. Then
the image of $\c(\lambda) \to S_{N(\lambda)/2}$ is a $2$-transitive subgroup.
\end{corollary}
\begin{proof}
Let $[A]$ denote the equivalence class of $A$ and $A^T$. Given $([A_1], [A_2])$ and $([B_1], [B_2])$ with $[A_1] \neq [A_2]$ and $[B_1] \neq [B_2]$, we must show that there exists $\alpha \in \c(\lambda)$ such that $([\alpha A_1], [\alpha A_2]) = ([B_1], [B_2])$. Since $[A_1] \neq [A_2]$, we have that $A_1 \neq A_2$ and $A_1 \neq A_2^T$. Since we also assume that $\lambda$ is not binomial or hypercube, we have that $(A_1, A_2)$ is a viable pair. Similarly, 
since $[B_1] \neq [B_2]$, we have that $(B_1, B_2)$ is a viable pair. Thus, by \cref{thm:two_transitive}, there exists $\alpha \in \bk_g$ such that $(\alpha A_1, \alpha A_2) = (B_1, B_2)$, which completes the proof.
\end{proof}

\section{Existence of an element moving relatively few tableaux}\label{sec:few}

To prove that monodromy groups are large, we combine the $2$-transitivity results of \cref{sec:2transitivity} with the existence of monodromy elements moving a small but positive fraction of tableaux. This section is devoted to identifying such monodromy elements. The key tool for leveraging these elements is the following structure theorem of Bochert on $2$-transitive permutation groups.

\begin{thm}[Bochert \cite{Bochert}] \label{thm:bochert}
Let $H$ be a $2$-transitive permutation group acting on \(N\) objects. If there is some nonidentity element of $H$ which moves fewer than 
\[
\few(N) \colonequals \frac{N - 2\sqrt{N}}{3}
\]
objects, then $H$ is either the alternating group $A_N$ or the symmetric group $S_N$.
\end{thm}

We now turn to identifying the special monodromy elements that will allow us to apply \cref{thm:bochert}.

\subsection{Inductive strategy}
Given an element \(\pi \in \c_{g}\), we define
\[\moved(\lambda, \pi) \colonequals \#\{T \in \mathcal{T}^k(\lambda) : \pi(T) \neq T\}.\] 
So \(N(\lambda) - \moved(\lambda, \pi)\) is the number of fixed points of \(\pi\) acting on $\mathcal{T}^k(\lambda)$. Let us also define
\begin{align*}
    \few(\lambda) &\colonequals \few(N(\lambda)) \text{ and } \\
        \wfew(\lambda) &\colonequals 2 \cdot \few(N(\lambda) / 2) = \frac{N(\lambda) - 2\sqrt{2N(\lambda)}}{3}.
\end{align*}
Observe that for all \(N \geq 1\), we have \(2 \cdot \few(N/2) < \few(N)\), and hence \(\wfew(\lambda) < \few(\lambda)\) for all \(\lambda\) with \(|\lambda| > 0\).

Here, $\wfew(\lambda)$ is motivated by our desire to apply Bochert's \Cref{thm:bochert} on the set of conjugate pairs of tableaux in the self-dual case.
One readily checks that $2 \cdot \few(N/2)$ is monotonically increasing for $N \geq 2$.

The following result underlies our inductive approach.

\begin{lemma} \label{lem:moved_few_inductive}
    Given an element \(\pi \in \c_{g-1} \subset \c_g\), if for all removable \(\bb \in \lambda\) we have
    \begin{equation}\label{eq:M_inductive} \moved(\lambda - \bb, \pi) < \wfew(\lambda - \bb),
    \end{equation}
    then
    \[\moved(\lambda, \pi) < \wfew(\lambda).\]
\end{lemma}
\begin{proof}
    We have 
    \[N(\lambda)= \sum_{\bb\in \lambda \text{ removable}} N(\lambda - \bb).\]
    Since \(\pi \in \c_{g-1}\), we furthermore have
    \begin{align*}
        \moved(\lambda, \pi) &= \sum_{\bb\in \lambda \text{ removable}} \moved(\lambda - \bb, \pi)\\
        &< \sum_{\bb\in \lambda \text{ removable}} \left( \frac{N(\lambda - \bb) - 2 \sqrt{2N(\lambda - \bb)}}{3} \right) && \text{(by \eqref{eq:M_inductive}).} \\
        \intertext{Since, for \(x_1, \dots, x_n \in \mathbb{R}_{\geq 0}\), we have \(\sqrt{x_1 + \cdots + x_n} \leq \sqrt{x_1} + \cdots + \sqrt{x_n}\): }
        & \leq \frac{N(\lambda) - 2\sqrt{\sum_{\bb\in \lambda \text{ removable}} 2N(\lambda - \bb)}}{3}\\
        & = \frac{N(\lambda) - 2\sqrt{2N(\lambda)}}{3} = \wfew(\lambda). && \qedhere
    \end{align*}
\end{proof}

This lemma allows us to reduce the problem of finding $\pi$ moving few tableaux for all $\lambda$ of size $g$ to finding $\pi$ that moves few tableaux for all \(\lambda^0\) of some fixed small size $g_0$.

\begin{lem}\label{lem:moved_except}
Let $g_0 \geq 3$ and let $\pi \in \c_{g_0}$.
Suppose $\moved(\lambda, \pi) <\wfew(\lambda)$ for all $\lambda$ with $|\lambda| = g_0$ except $\lambda = (1^{g_0}), \kconj{(1^{g_0})}$.
Then we have $\moved(\lambda, \pi) <\wfew(\lambda)$ for all $\lambda$ with $|\lambda| = g \geq g_0$ except $\lambda = (1^g), \kconj{(1^g)}$.
\end{lem}
\begin{proof}
We argue by induction on $g$. The base case is $g = g_0$, which is part of the lemma hypotheses. Suppose $g > g_0$ and the claim has been proved for all $\lambda$ of size $g - 1$. 

First suppose that $\lambda = (2, 1^{g - 2})$. Since $\mathrm{moved}((1^{g-1}),\pi) = 0$, we have
$\moved(\lambda, \pi) = \moved((2,1^{g-3}), \pi)$ (whether or not the box in the first row is removable).
Hence,
\begin{align*}
\moved(\lambda, \pi) &= \moved((2,1^{g-3}), \pi) \\
&< \wfew((2, 1^{g-3})) && \text{(by induction hypothesis)} \\
&\leq \wfew((2, 1^{g-2})) && \text{(since $N(2, 1^{g-2}) \geq N(2,1^{g-3}) \geq 2$)}.
\end{align*}
The case $\lambda = \kconj{(2, 1^{g - 2})}$ is similar.
Now suppose $\lambda \neq (2, 1^{g-2})$ or its $k$-conjugate. Then for any removable box $\mathsf{b}$, we have $\lambda - \mathsf{b} \neq (1^{g-1})$ or its $k$-conjugate. Hence, by induction we have $\moved(\lambda - \bb, \pi) < \wfew(\lambda - \bb)$ for all removable $\bb$. Thus, the lemma follows from \Cref{lem:moved_few_inductive}.
\end{proof}

Part of our induction will also involve avoiding binomial shapes, as enabled by the following lemma.

\begin{lem} \label{lem:not_binom}
Suppose $\lambda \neq (2,2)$. If $\lambda$ is not binomial, then there exists a removable box $\bb \in \lambda$ such that $\lambda - \bb$ is not binomial.
\end{lem}
\begin{proof}
It suffices to treat the case that $\lambda$ is almost binomial, since if $\lambda$ is not almost binomial, there is no way to remove a box that makes $\lambda$ binomial. By \Cref{lem:binom_classification}, $\lambda$ is of the form $\lambda = ((k-1)^s, y + 1, 2, 1^r)$ where $1 \leq y < k-2$ and $r \neq -1 \pmod {k-1}$. If $r > 0$, then we may take $\bb$ to be the last box in the first column. If $r = 0$, and $y > 1$, then we can take $\bb$ to be the box at the end of the second-to-last row. Indeed, since $y + 1 < k-1$, the second-to-last row is not pushed over in the core, and so the content of $\fc(\bb)$ is different from the box at the end of the last row in \(\fc(\lambda)\), making $\bb$ removable. Finally, suppose $r = 0$ and $y = 1$. By our assumption that $\lambda \neq (2,2)$, we have $s > 0$. We claim that we can take $\bb$ to be the box at the end of the third-to-last row. To see that this box is removable, note that this row is pushed over as far as possible in the core, making $\fc(\bb)$ distance $k+1$ from the box at the end of the last row in \(\fc(\lambda)\). 
\end{proof}

\begin{lem}\label{lem:moved_geq_0}
    Let \(g_0 \geq 4\) and let \(\mathscr{C} \subset \c_{g_0}\) be a finite set of elements.
    Suppose
    that for all nonbinomial \(\lambda\) with \(|\lambda| = g_0\), there exists $\pi \in \mathscr{C}$ such that
    \(\moved(\lambda, \pi) > 0\).  Then for all nonbinomial \(\lambda\) with \(|\lambda| \geq g_0\), there exists $\pi \in \mathscr{C}$ such that \(\moved(\lambda, \pi) > 0\).
\end{lem}
\begin{proof}
We will prove this by induction on \(|\lambda|\).  The base case is \(|\lambda| = g_0\), which holds by assumption. Now suppose $|\lambda| = g > g_0$.  
By \Cref{lem:not_binom}, there exists a removable box \(\bb \in \lambda\) such that \(\lambda - \bb\) is not binomial (since \(|\lambda| \geq 5\)). By induction, there exists $\pi \in \mathscr{C}$ such that \(\moved(\lambda - \bb, \pi) > 0\).
It follows that
    \[\moved(\lambda, \pi) = \sum_{\bb \in \lambda, \text{ removable}} \moved(\lambda - \bb, \pi) > 0. \qedhere\]
\end{proof}

\subsection{Fully commutative partitions}
When $k$ is small, our induction will also involve avoiding certain other special shapes, corresponding to fully commutative affine permutations.

\begin{definition}
    An affine permutation $w \in \tilde{S}_k$ is \defi{fully commutative} if all reduced words for $w$ are connected by sequences of commutations.
\end{definition}

We introduce the following definition.

\begin{definition}\label{def:FC_lambda}
Write $\lambda = (a^x, \mu)$ where \(x \geq 1\) and $\mu_1 < a$.
We say $\lambda$ is \defi{fully commutative} if $\ell(\mu) \leq k - a$.
\end{definition}

\Cref{def:FC_lambda} is justified by the following lemma. As we could not find a statement of this lemma in the literature, we include a full proof; however, the lemma is closely related to published results and may be known to experts.

\begin{lem} \label{lem:fc}
    A \((k-1)\)-bounded partition $\lambda$ is fully commutative if and only if the associated $0$-Grassmannian affine permutation is fully commutative.
\end{lem}
\begin{proof}
Fix an affine permutation $w \in \tilde{S}_k$.
Stembridge \cite[Proposition~2.1]{stembridge} showed that $w$ is fully commutative if and only if no reduced word for $w$ admits a braid move. Independently, Lam \cite[Proposition~35]{lam} and Green \cite{green} showed that this latter condition is equivalent to there not existing integers $i_1 < i_2 < i_3 \in \Z$ such that $w(i_1) > w(i_2) > w(i_3)$. That is, $w$ is fully commutative exactly when $w$ \defi{avoids the pattern} $321$.

For $i \in \Z$, let $c_i$ denote the number of $j<i$ such that $w(j) > w(i)$. 
Following \cite{Denton-conference}, we define the \defi{right decreasing code} of $w$ to be the vector $\textrm{RD}(w) \colonequals (c_1, c_2, \dots, c_k)$. We can visualize $\textrm{RD}(w)$ as a \defi{skyline diagram} where we stack $c_i$ boxes on the horizontal axis in column $i$. For example, the affine permutation \(w \in \tilde{S}_4\) with window \([-1, 6, 0, 5]\) has right decreasing code $\textrm{RD}(w) = (2,0,3,1)$, whose skyline diagram is
\begin{center}
\begin{tikzpicture}[scale=0.6, line width=0.6pt]
    \draw (0,0) rectangle (1,1); 
    \draw (0,1) rectangle (1,2); 
    \draw (2,0) rectangle (3,1);
    \draw (2,1) rectangle (3,2);
    \draw (2,2) rectangle (3,3);
    \draw (3,0) rectangle (4,1);
    \draw[very thick] (-0.5,0) -- (4.5,0);
\end{tikzpicture}.
\end{center}

Denton \cite[Proposition~1]{Denton-conference} showed that $321$-avoidance in affine permutations $w$ is equivalent to the following ``shadow'' characterization on the skyline diagram of $\textrm{RD}(w)$. We say a column of the skyline diagram \defi{casts a shadow} on each cell extending down and to the left at a $45^\circ$ angle. The shadows, moreover, wrap around the diagram. For example, the shadows of $(2,0,3,1)$ look like
\begin{center}
\begin{tikzpicture}[scale=0.6, line width=0.6pt]
    \begin{scope}[fill=gray, opacity=0.3]
        \fill[opacity=0.6] (3,0) rectangle (4,1);
        \fill (1,1) rectangle (2,2);
        \fill (0,0) rectangle (1,1);
         \fill (1,0) rectangle (2,1); 
    \end{scope}
    \draw (0,0) rectangle (1,1); 
    \draw (0,1) rectangle (1,2); 
    \draw (2,0) rectangle (3,1);
    \draw (2,1) rectangle (3,2);
    \draw (2,2) rectangle (3,3);
    \draw (3,0) rectangle (4,1);
    \draw[very thick] (-0.5,0) -- (4.5,0);
\end{tikzpicture};
\end{center}
here, the shadow drawn in the darker grey is cast by column $1$ wrapping around, while the shadow drawn in lighter grey is that cast by column $3$. Denton's result is that $w$ is $321$-avoiding exactly when no nonempty column of this diagram is entirely shadowed by another column. In our example, column $4$ is entirely shadowed by column $1$, and so $(2,0,3,1)$ is a code of an affine permutation that is not fully commutative; indeed, \(w\) has a reduced word $s_0s_1s_0s_3s_0s_2$, transparently admitting a braid.

Finally, we restrict to the case that $w$ is $0$-Grassmannian with $(k-1)$-bounded partition $\lambda$. In this case, \cite[Proposition~51]{Denton-paper} tells us that $c_i = \lambda'_i$, the length of the $i$th column of $\lambda$. In particular, $\textrm{RD}(w)$ is weakly decreasing and $c_k = 0$. Hence, there is only one non-trivial shadow condition to verify. The $0$-Grassmannian permutation $w$ is fully commutative, unless the shadow of column $1$ wraps around to entirely shadow the last nonempty column, column $a$. Column $1$ shadows column $a$ exactly when $x + \ell(\mu) - (k-a + 1) \geq x$, or equivalently when $\ell(\mu) > k-a$. The lemma follows.
\end{proof}

\begin{lem} \label{lem:good_stay_good}
Suppose $|\lambda| > k+3$ and $\lambda$ is not fully commutative and not binomial (in particular, \(k \geq 4\)). Then there exists a removable box $\bb$ such that $\lambda - \bb$ is not fully commutative and not binomial.
\end{lem}

\begin{proof}
Let $\bb^\star$ be the bottommost removable box of $\lambda$.
We can take $\bb = \bb^\star$, except if one of the following occurs. In each case, we find an appropriate other box.

\medskip
Case 1: $\lambda - \bb^\star$ is binomial. If $\lambda$ is not binomial but $\lambda - \bb^\star$ is binomial, then $\lambda = (y+1, 2)$ with $y < k-2$ or $((k-1)^s, y+1, 2)$ with $1 \leq y < k-2$. The first case is not possible since we assume $|\lambda| > k + 3$. 
Now suppose $\lambda = ((k-1)^s, y+1, 2)$. Since we assume $|\lambda| > k + 3$, we have $s \geq 1$ (and \(s \geq 2\) if \(y=1\)). If \(y=1\), let $\bb$ be the box in the last row of $(k-1)$'s. Note that $\bb$ is removable because in $\fc(\lambda)$ the last two rows stay in place and the last row of $(k-1)$'s slides over as far as possible, making the content of $\fc(\bb)$ $k+1$ more than the content of $\fc(\bb^\star)$. Finally, since $s - 1 \geq 1$, we see that $\lambda - \bb = ((k-1)^{s-1},k-2, 2^2)$ is neither binomial nor fully commutative. If \(y \geq 2\), then let $\bb$ be the box at the end of the row \(y+1\).  This box is removable because, again, in $\fc(\lambda)$ the last two rows stay in place.  Since \(s \geq 1\) and \(y \geq 2\), the partition \(\lambda - \bb = ((k-1)^s, y, 2)\) is not binomial or fully commutative.

\medskip
Case 2: $\lambda - \bb^\star$ is fully commutative. In this case, since $\lambda$ is not fully commutative, we have that $\lambda = (a^x, \mu, 1)$ with \(x \geq 1\) and $\ell(\mu) = k - a$. Moreover, since $\lambda$ is not binomial, we see that $a \neq k-1, 1$.
We consider two cases.

\smallskip
(i): $\mu = (1^{k-a})$. In this case, $\lambda = (a^x, 1^{k-a+1})$, so since we assume $|\lambda| > k + 3$, we must have $x \geq 2$, and if $x = 2$, then $a \geq 3$. We take $\bb$ to be in the last row of size $a$. This box is removable because in $\fc(\lambda)$, this row slides out by \(1\), making $\fc(\bb)$ have content $k+1$ more than $\fc(\bb^\star)$. Now, $\lambda - \bb = (a^{x-1}, a-1, 1^{k-a+1})$ is not fully commutative since \(x-1 \geq 1\). If $\lambda - \bb$ were binomial, then we would have $a = k - 1$ or \(x=2\) and \(a=2\), which are both impossible.

\smallskip
(ii): $\mu \neq (1^{k-a})$. Now let $\bb$ be any box in $\mu$ so that $\mu' \colonequals \mu - \bb$ has $\ell(\mu') = \ell(\mu) = k-a$. Then $\lambda - \bb = (a^x, \mu', 1)$. Since $\ell((\mu',1)) = k - a + 1$, we see that $\lambda - \bb$ is not fully commutative. Suppose that $\lambda - \bb$ is binomial. Since $a \neq k - 1$ and \(x \geq 1\),
in order for $\lambda - \bb$ to be binomial, we must have $x = 1$ and $\mu' = (1^{k-a})$. But then $|\lambda| = a + k - a + 1 + 1 = k+2 < k+3$, which is a contradiction.
\end{proof}

\subsection{\texorpdfstring{The case $k = 4$}{The case k=4}}
The case $k = 4$ is simpler than the other cases with small $k$, so we illustrate it first.
Notice that when $k = 4$, $\lambda$ is fully commutative if and only if $\lambda$ is hypercube or $\lambda = (1^g), \kconj{(1^g)}$.

\begin{lem} \label{lem:1good_braid_k4}
Suppose $k = 4$, $\lambda \neq (1^g), \kconj{(1^g)}$, and $|\lambda| \geq 14$. Then 
\[
\moved(\lambda, \mathsf{B}_{5}) < \wfew(\lambda).
\]
\end{lem}
\begin{proof}
Inducting on $g$ and using \Cref{lem:moved_except}, it suffices to check the claim for the finitely many $\lambda$ with $|\lambda| = 14$, which is verified in the \href{https://github.com/ivogt161/monodromy}{GitHub Repository}.
\end{proof}

\begin{lem} \label{lem:2good_braid_k4}
Suppose $k= 4$ and $|\lambda| \geq 7$. If $\lambda$ is not hypercube and not binomial, then $\moved(\lambda, \mathsf{B}_{5}) > 0$. If $\lambda$ is moreover self-dual, then $\mathsf{B}_{5}$ moves a nonzero number of conjugate pairs of tableaux. 
\end{lem}
\begin{proof}
Since $k = 4$, the condition of being not hypercube and not binomial is the same as being not fully commutative and not binomial.
If $|\lambda| > 7$, then \Cref{lem:good_stay_good} ensures $\lambda$ has a removable box $\bb$ such that $\lambda - \bb$ is not fully commutative and not binomial. Since \[
\moved(\lambda, \pi) = \sum_{\bb \in \lambda \text{ removable}} \moved(\lambda - \bb, \pi),
\] by induction, it suffices to prove $\moved(\lambda, \mathsf{B}_{5}) > 0$ for $|\lambda| = 7$, which is verified in the \href{https://github.com/ivogt161/monodromy}{GitHub Repository}. If $\lambda$ is self-dual, it suffices to observe that the value $2$ cannot appear on the diagonal and is unaffected by $\mathsf{B}_{5}$, so no tableau is sent to its transpose by $\mathsf{B}_{5}$.
\end{proof}

\begin{lem}\label{lem:4}
Let $k=4$ and suppose that $\lambda$ is not binomial or hypercube. 
\begin{enumerate}
    \item If $\lambda$ is not self-dual,  then $\c(\lambda) \supset A_{N(\lambda)}$.
    \item If $\lambda$ is self-dual, then the image of the natural map $\c(\lambda) \to S_{N(\lambda)/2}$ induced by the action on transpose pairs of tableaux contains $A_{N(\lambda)/2}$.
\end{enumerate}
\end{lem}
\begin{proof}
For the finitely many cases when $g < 14$, we compute $\c(\lambda)$  and verify that it has the desired properties in the \href{https://github.com/ivogt161/monodromy}{GitHub Repository}. If $g \geq 14$, then combining \Cref{lem:1good_braid_k4,lem:2good_braid_k4}, we have $0 < \moved(\lambda, \mathsf{B}_{5}) < \wfew(\lambda) < \few(\lambda)$ for all such $\lambda$. If $\lambda$ is not self-dual, then $\c(\lambda)$ is $2$-transitive by \Cref{thm:two_transitive} and so by \Cref{thm:bochert}, it follows that $\c(\lambda) \supset A_{N(\lambda)}$. If $\lambda$ is self-dual, then we additionally use \Cref{cor:pair_2transitive} and the `moreover' statement of \Cref{lem:2good_braid_k4}.
\end{proof}

\subsection{\texorpdfstring{The cases $k = 5, 6, 7$}{The cases k=5,6,7}}
When $k = 5, 6, 7$, there is no single braid or commutation that simultaneously moves a small positive proportion of \(\mathcal{T}^k(\lambda)\) for all \(\lambda\) of fixed size. Instead, we make use of two braids:
\(\mathsf{B} \colonequals \mathsf{B}_{k}\) and \(\mathsf{B}' \colonequals \mathsf{B}_{k+1}.\)
First, we show that both of these braids move a small (possibly zero) proportion of all sufficiently large tableaux.

\begin{lem} \label{lem:good_braids_567}
Suppose $\lambda, \kconj{\lambda} \neq (1^g)$ and either  
\begin{enumerate}
\item $k = 5$ and $g \geq g_5 \colonequals 13$, or
\item $k = 6$ and $g \geq g_6 \colonequals 14$, or
\item $k = 7$ and $g \geq g_7 \colonequals 13$.
\end{enumerate}
Then $\moved(\lambda, \mathsf{B}) < \wfew(\lambda)$ and
$\moved(\lambda, \mathsf{B}') < \wfew(\lambda)$.
\end{lem}
\begin{proof}
By \Cref{lem:moved_except}, in each case, it suffices to check the finitely many $\lambda$ with $|\lambda| = g_k$, which is verified in the \href{https://github.com/ivogt161/monodromy}{GitHub Repository}.
\end{proof}

\begin{lem} \label{lem:nonspecial_nonzero}
Suppose $k = 5, 6, 7$ and $|\lambda| \geq g_k$. If $\lambda$ is not binomial and not fully commutative, then either $\moved(\lambda, \mathsf{B}) > 0$ or $\moved(\lambda, \mathsf{B}')>0$. 
If $\lambda$ is moreover self-dual, then whichever of $\mathsf{B}, \mathsf{B'}$ moves a positive number of tableaux in fact moves a positive number of conjugate pairs.
\end{lem}
\begin{proof}
For $g = g_k$, the claim that $\moved(\lambda, \mathsf{B}) > 0$ or $\moved(\lambda, \mathsf{B}')>0$ is verified in the \href{https://github.com/ivogt161/monodromy}{GitHub Repository}.  Suppose $g > g_k$.
\Cref{lem:good_stay_good} ensures that if $\lambda$ is not fully commutative and not binomial, then there exists a removable box $\bb$ such that $\lambda - \bb$ is not fully commutative and not binomial. Since $\moved(\lambda, \pi) = \sum_{\bb \in \lambda \text{ removable}} \moved(\lambda - \bb, \pi)$, the claim follows by induction.

If $\lambda$ is self-dual, it again suffices to observe that $2$ cannot appear on the diagonal and is unaffected by both $\mathsf{B}$ and $\mathsf{B'}$, so no tableau that is moved is sent to its transpose.
\end{proof}

The preceding \Cref{lem:good_braids_567,lem:nonspecial_nonzero} are our main tools for handling the not fully commutative cases.
However, in contrast with the case $k = 4$, the fully commutative partitions for $k > 4$ also have large monodromy. 
In this setting, finding an appropriate element $\pi \in \c$ that moves a small, positive proportion is more intricate.
Let us define 
\begin{equation}\label{eq:Ska}
    \mathcal{S}_{k,a} = \{(a^x, \mu) : x \geq 1, \mu_1 < a \text{ and } \ell(\mu) \leq k-a\}
\end{equation}
to be the set of fully commutative $(k-1)$-bounded partitions with maximum part $a$.
First, we cut down the number of cases that need to be considered with the following observation.

\begin{lem} \label{lem:conj_special}
Suppose $\lambda \in \mathcal{S}_{k,a}$. Then $(\kconj{\lambda})_1 = \min(\ell(\lambda), k - a)$. In particular, $\kconj{\lambda} \in \mathcal{S}_{k,a'}$ for some $a' \leq k - a$.
\end{lem}
\begin{proof}
Since $\ell(\mu) \leq k-a$ and $\mu_1 < a$, none of the rows in $\mu$ slide out when forming $\fc(\lambda)$. The rows above $\mu$ all have length $a$, so the first row that slides out is the $(k - a + 1)$st from the bottom, or no rows slide out if $\ell(\lambda) \leq k - a$. The $k$-conjugate of a fully commutative $(k-1)$-bounded partition is again fully commutative by Lemma \ref{lem:fc}.
\end{proof}

Using \cref{lem:conj_special}, after replacing $\lambda$ with its $k$-conjugate, it will suffice to treat the fully commutative families $\mathcal{S}_{k,a}$ with $a \leq k/2$.
For these families, we again use an inductive argument to reduce our proofs to a finite check. 
This induction relies on the
following closedness property of our families.

\begin{lem} \label{lem:S_closed} 
If $\lambda$ is fully commutative, then for any removable box $\bb$, $\lambda - \bb$ is also fully commutative. Moreover, the fully commutative families with fixed maximum part satisfy the following:
\begin{enumerate}
    \item If $|\lambda| > k$ and $\lambda \in \mathcal{S}_{k,2}$, then $\lambda - \bb \in \mathcal{S}_{k,2}$ for all removable boxes $\bb$.    
    \item If $|\lambda| > 2k - 3$ and $\lambda \in \mathcal{S}_{k,3}$, then $\lambda - \bb \in \mathcal{S}_{k,3}$ for all removable boxes $\bb$.
\end{enumerate}
\end{lem}
\begin{proof}
If $\lambda$ is fully commutative, the only way $\lambda - \bb$ could fail to be fully commutative is if $\ell(\mu) = k - a$ and $\bb$ is the box in the last row of $a$'s. Thus, we must show that when $\ell(\mu) = k-a$, the box in the last row of $a$'s is not removable. Indeed, in this case, the last row of $a$'s slides over $\mu_{\ell(\mu)}$ units in $\fc(\lambda)$ and the box at the end of this row has content $k$ more than the bottommost box. Hence, it is not removable.

We now treat the two special cases of \(\mathcal{S}_{k,2}\) and \(\mathcal{S}_{k,3}\). 
\begin{enumerate}
    \item If $\lambda = (2^x, 1^y)$ with $y \leq k - 2$, then $|\lambda| > k$ implies that $x \geq 2$. Hence, the maximum part of $\lambda - \bb$ must be $2$ for any removable box $\bb$.
    \item If $\lambda = (3^x, 2^y, 1^z)$ with $y + z \leq k - 3$, then $2y + z \leq 2(k - 3)$. Thus, if $3x + 2y + z = |\lambda| > 2k - 3$, then $x \geq 2$. Hence, the maximum part of $\lambda - \bb$ must be $3$ for any removable box $\bb$. \qedhere
\end{enumerate}
\end{proof}

\begin{remark}
\Cref{lem:S_closed} generalizes: If $|\lambda| > (a - 1)(k - a) + a$ and $\lambda \in \mathcal{S}_{k,a}$, then $\lambda - \bb \in \mathcal{S}_{k,a}$ for all removable boxes $\bb$. However, we will not need this more general statement.
\end{remark}

Next we specify an integer $g_{k,a}$ and  a ``magic word" $\mathsf{M}_{k,a} \in \c_{g_{k,a}}$ for each $k = 5, 6, 7$ and $2 \leq a \leq k/2$. These elements were identified by computer search; we do not have an explanation for why such elements should be expected to exist or why many of them have an elegant description.

\begin{center}
\begin{tabular}{c|c|c}
   $(k,a)$ & $g_{k,a}$  & $\mathsf{M}_{k,a}$    \\ 
   \hline \hline
 $(5,2)$ & 11 & $\mathsf{C}_{2,2} ((\mathsf{C}_{3,2} \mathsf{C}_{2,2})^2 \mathsf{C}_{3,2}\mathsf{C}_{4,2})^2$\\
 $(6,2)$ & 11 & $(\mathsf{C}_{2,2}\mathsf{C}_{3,3})^3$ \\
 $(6,3)$ & 10 & $(\mathsf{C}_{6,3}\mathsf{C}_{5,2})^3$\\
 $(7,2)$ & 11 & $(\mathsf{C}_{6,3}\mathsf{C}_{7,2})^3$ \\
 $(7,3)$ & 11 & $(\mathsf{C}_{4,3}\mathsf{C}_{5,3})^2$
\end{tabular}
\end{center}

\begin{lem} \label{lem:special_magic_word}
Suppose $k = 5, 6, 7$ and $2 \leq a \leq k/2$.
If $\lambda \in \mathcal{S}_{k,a}$ and $|\lambda| \geq g_{k,a}$, then $0 < \moved(\lambda, \mathsf{M}_{k,a}) < \wfew(\lambda)$. If moreover $\lambda$ is self-dual, then $\mathsf{M}_{k,a}$ moves a nonzero number of conjugate pairs of tableaux. 
\end{lem}
\begin{proof}
Recall that $\moved(\lambda, \mathsf{M}_{k,a}) = \sum_{\bb \in \lambda \text{ removable}} \moved(\lambda - \bb, \mathsf{M}_{k,a})$. Using \Cref{lem:S_closed} and induction, to prove that $\moved(\lambda, \mathsf{M}_{k,a}) > 0$,
it suffices to prove $\moved(\lambda, \mathsf{M}_{k,a}) > 0$ for the finitely many $\lambda$ with $|\lambda| = g_{k,a}$; this is verified in the \href{https://github.com/ivogt161/monodromy}{GitHub Repository}. If $\lambda$ is self-dual,
then we claim that $(k, a) \neq (5, 2)$ or $(6,2)$. Indeed, if $\lambda$ is self-dual, and $\lambda \in \mathcal{S}_{k,a}$, then $\kconj{\lambda} = \lambda \in \mathcal{S}_{k,a}$. Since $(\kconj{\lambda})_1 = \min(\ell(\lambda), k-a)$ by Lemma \ref{lem:conj_special}, we have $\min(\ell(\lambda), k - a) = a$, which if $a < k/2$ implies $\ell(\lambda) = a$. Hence, $|\lambda| \leq \ell(\lambda) \cdot a = a^2$. Thus, if $(k, a) = (5, 2)$ or $(6, 2)$, we have $|\lambda| \leq 4 < g_{k,a}$.
Since the position of \(2\) is not
 affected by the action of $\mathsf{M}_{k,a}$ for \((k,a) \neq (5,2), (6,2)\), none of the tableaux moved by $\mathsf{M}_{k,a}$ are sent to their transpose.

Similarly, using \Cref{lem:S_closed,lem:moved_few_inductive}, to prove that $\moved(\lambda, \mathsf{M}_{k,a}) < \wfew(\lambda)$, it suffices by induction to check that this inequality holds for the finitely many $\lambda \in \mathcal{S}_{k,a}$ with $|\lambda| = g_{k,a}$, which is again verified in the code.
\end{proof}

\begin{lem}\label{lem:567}
Suppose $k = 5, 6, 7$ and $\lambda$ is not binomial. If $\lambda$ is not self-dual, then \[\c(\lambda) \supset A_{N(\lambda)}.\]
If $\lambda$ is self-dual, then the image of the natural map $\c(\lambda) \to S_{N(\lambda)/2}$ induced by the action on transpose pairs of tableaux contains $A_{N(\lambda)/2}$.
\end{lem}
\begin{proof}
We deal with the finitely many cases when $|\lambda| < g_k$ using the  code in the \href{https://github.com/ivogt161/monodromy}{GitHub Repository}. Since there are many cases and computing $\c(\lambda)$ is computationally expensive, we eliminate 
most cases by searching for a generator of $\c(\lambda)$ that
moves a small positive proportion of tableaux. Specifically, in the case that $\lambda$ is not self-dual, we first check if $0 < \moved(\lambda, \pi) < \few(\lambda)$ for some generator $\pi \in \c(\lambda)$, or if $\lambda$ is self-dual, we check if 
 $0 < \moved(\lambda, \pi) < \wfew(\lambda)$ for some generator $\pi \in \c(\lambda)$; if \(\pi = \mathsf{C}_{2, n}\), we additionally confirm that it sends some tableau to a tableau that is not its transpose.  If \(\pi \neq \mathsf{C}_{2,n}\), then the position of \(2\) is fixed by \(\pi\), so it cannot send a tableau to its transpose. If such a $\pi$ exists, then we are done by Theorem~\ref{thm:bochert} and either Corollary~\ref{cor:c_2transitive} or Corollary~\ref{cor:pair_2transitive}. Otherwise,
we proceed with the full computation of $\c(\lambda)$. 

Now suppose $|\lambda| \geq g_k$. 
If $\lambda$ is not self-dual, \Cref{thm:two_transitive} shows that the action of $\c(\lambda)$ is $2$-transitive, while if $\lambda$ is self-dual, \Cref{cor:pair_2transitive} shows that the action is $2$-transitive on the set of transpose pairs of tableaux.
By \Cref{thm:bochert}, it therefore suffices to show
that there exists $\pi \in \c_{|\lambda|}$ such that 
$0< \moved(\lambda, \pi) < \wfew(\lambda) < \few(\lambda)$, where, in the self-dual case $\pi$ also moves a nonzero number of pairs of transpose tableaux. We consider four cases:
\begin{enumerate}
    \item If $\lambda$ is not fully commutative, then
combining \Cref{lem:good_braids_567,lem:nonspecial_nonzero}, 
we may take $\pi$ to be one of $\mathsf{B}$ or $\mathsf{B}'$.
\item If $\lambda = (1^g)$, then there is nothing to prove since \(N(\lambda) = 1\).
\item If $\lambda$ is fully commutative with 
$2 \leq a = \lambda_1 \leq k/2$, then \Cref{lem:special_magic_word}
shows that we can take $\pi = \mathsf{M}_{k,a}$.
\item  If $\lambda$ is fully commutative with $a = \lambda_1 > k/2$, then by \Cref{lem:conj_special}, we have that $(\kconj{\lambda})_1 < k/2$. Thus, either (1), (2) or (3) applies to $\kconj{\lambda}$. As $\moved(\kconj{\lambda}, \pi) = \moved(\lambda, \pi)$ and
$\wfew(\kconj{\lambda}) = \wfew(\lambda)$, we may take $\pi$ to be the element provided by (1) or (3). \qedhere
\end{enumerate}
 \end{proof}

\subsection{\texorpdfstring{The case $k \geq 8$}{The case k at least 8}}

Our strategy for $k \geq 8$ is similar to that for the non-fully commutative case with $k = 5, 6, 7$
in that we make use of up to two generators of $\c$. 
However, we use two commutations instead of two braids and hence avoid treating the fully commutative case separately.
This has another benefit as well: we can write down a single pair of generators in \(\c_{g_0}\) that works for all \(|\lambda| \geq g_0\) and all \(k \geq 11\).  Such a uniform choice would not be possible with a braid, since the first nontrivial braid is $\mathsf{B}_{k-1}$, which does not live in a fixed \(\c_{g_0}\) for \(g_0\) independent of \(k\). In this way, the base cases for the induction become uniform for $k$ sufficiently large. Indeed, when $k > g = |\lambda|$, we have \(\fc(\lambda) = \lambda\) and $\mathcal{T}^k(\lambda)$ is the set of standard tableaux on \(\lambda\). Hence, we are still able to reduce the identification of an element $\pi \in \c$ with $0 < \moved(\lambda, \pi) < \wfew(\lambda)$ to a finite computer calculation.

\begin{lem}\label{lem:special_commutation}
    Let \(k \geq 8\) and let \(g_k \in \Z \) and \(\mathscr{C}_k \subset \c_{g_k}\) be defined as follows:
\begin{center}
    \begin{tabular}{c | c | c}
        \(k\) & \(g_k\) & \(\mathscr{C}_k\) \\\hline
        8 & 15 & \(\mathsf{C}_{5, 4}, \mathsf{C}_{6,4}\) \\\hline
        9 & 14 & \( \mathsf{C}_{6,4}\) \\\hline
        10 & 13 & \( \mathsf{C}_{7,5}\) \\\hline
         \(\geq 11\) & 13 & \(\mathsf{C}_{5, 4}, \mathsf{C}_{6,4}\) \\\hline
    \end{tabular}
\end{center}
Suppose that \(g \geq g_k\) and \(\lambda, \kconj{\lambda} \neq (1^g)\).
\begin{enumerate}
    \item\label{part:forall} For all \(\mathsf{C} \in \mathscr{C}_k\), $\moved(\lambda, \mathsf{C}) < \wfew(\lambda)$.
    \item\label{part:exists} If \(\lambda\) is not binomial, then there exists \(\mathsf{C} \in \mathscr{C}_k\) such that $\moved(\lambda, \mathsf{C}) > 0$.
    \item\label{part:selfdualpairs} If $\lambda$ is self-dual, then any \(\mathsf{C} \in \mathscr{C}_k\) such that $\moved(\lambda, \mathsf{C}) > 0$ in fact moves a nonzero number of pairs of transpose tableaux.
\end{enumerate}
\end{lem}
\begin{proof}
For part \eqref{part:selfdualpairs}, it is sufficient to note that since the position of \(2\) is not affected by the action of \(\mathsf{C} \in \mathscr{C}_k\), no tableau can be sent by $\mathsf{C}$ to its transpose.

Now we turn to establishing the first two parts.
First suppose $8 \leq k \leq 13$. By \Cref{lem:moved_except,lem:moved_geq_0}, in each case, it suffices to check the finitely many $\lambda$ with $|\lambda| = g_k$, which is verified in the \href{https://github.com/ivogt161/monodromy}{GitHub Repository}. 
Now suppose $k \geq 14$. By \Cref{lem:moved_except,lem:moved_geq_0}, it suffices to check the finitely many $\lambda$ with $|\lambda| = 13$. Since $k > |\lambda|$, the $k$-core tableaux associated to such $\lambda$ are simply the standard tableaux of shape $\lambda$. 
Furthermore, the difference in the contents of \(5\) and \(6\) (respectively, \(6\) and \(7\)) is at most \(5\) (respectively, \(6\)) independent of \(k\).  Therefore, for \(k \geq 14\), the action of \(\mathsf{C}_{5,4}\) and \(\mathsf{C}_{6, 4}\) on \(\mathcal{T}^k(\lambda)\) is independent of \(k\).
Thus, there is a finite computer check to be done, which can be checked when $k = 14$, and the result is verified in the \href{https://github.com/ivogt161/monodromy}{GitHub Repository}.
\end{proof}

\begin{thm}\label{thm:the_end}
Suppose $k \geq 4$ and $\lambda$ is neither binomial nor hypercube. If $\lambda$ is not self-dual, then $\c(\lambda) \supset A_{N(\lambda)}$. If $\lambda$ is self-dual, then the image of the natural map $\c(\lambda) \to S_{N(\lambda)/2}$ induced by the action on pairs of transpose tableaux contains $A_{N(\lambda)/2}$.
\end{thm}
\begin{proof}
    The case $k=4$ is \Cref{lem:4}. The cases $5 \leq k \leq 7$ are \Cref{lem:567}.
    Now suppose $k \geq 8$.  
    By \Cref{thm:two_transitive}, \(\c(\lambda)\) is a \(2\)-transitive subgroup of \(S_{N(\lambda)}\) in the non-self dual case, while in the self-dual case \(\c(\lambda)\) is $2$-transitive on pairs of transpose tableaux by \Cref{cor:pair_2transitive}.  Hence, by \Cref{thm:bochert}, it suffices to find an element \(\pi \in \c(\lambda)\) such that \(0 < \moved(\lambda, \pi) < \wfew(\lambda) < \few(\lambda)\), where in the self-dual case \(\pi\) moves a nonzero number of pairs of transposed tableaux.
    The existence of such an element $\pi$ is guaranteed by \Cref{lem:special_commutation} if \(|\lambda| \geq g_k\).  For all \(\lambda\) with $|\lambda| < g_k$, we test each of the generators $\pi \in \c_{|\lambda|}$ to see if they satisfy $0 < \moved(\lambda, \pi) < \few(\lambda)$ or $0 < \moved(\lambda, \pi) < \wfew(\lambda)$ if $\lambda = \kconj{\lambda}$. Additionally, if \(\lambda = \kconj{\lambda}\), we check that this element moves a nonzero number of transpose pairs. If such $\pi$ exists, we are done by Theorem \ref{thm:bochert}. Otherwise, we compute the monodromy group directly and see that it contains $A_{N(\lambda)}$ or, in the case $\lambda = \kconj{\lambda}$, that the image of $\c(\lambda) \to S_{N(\lambda)/2}$ contains $A_{N(\lambda)/2}$. 
    
    Since \(g_k -1  = 12\) for all \(k \geq 11\), once \(k \geq 13\), the sets \(\mathcal{T}^k(\lambda)\) are independent of \(k\) for all \(\lambda\) with \(|\lambda| < g_k\).
    Furthermore, for any nonbinomial \(\lambda\) with \(|\lambda| \leq 12\), the maximum distance between two boxes is \(10\), so \(\mathsf{C}_{i,n}\) acts trivially on \(\mathcal{T}^k(\lambda)\) for \(10 < n \leq \lfloor k/2 \rfloor\).  Moreover, when \(k \geq 20\), 
    there does not exist \(2 \leq m, n \leq 10\) where \(n \neq m\), \(n \equiv -m \pmod{k}\).  Thus
    the action of the commutations \(\mathsf{C}_{i,n}\) on \(\mathcal{T}^k(\lambda)\) is also independent of \(k\) for \(k \geq 20\).
    It therefore suffices to treat \(8 \leq k \leq 20\).  This finite computation is verified in the 
\href{https://github.com/ivogt161/monodromy}{GitHub Repository}. 
\end{proof}

\bibliographystyle{amsalpha} 
\bibliography{monodromy.bib}
\end{document}